\documentclass[letterpaper,10pt, journal]{IEEEtran}  

\usepackage{amsthm}
 \usepackage{amsfonts}       
 
 \usepackage{wrapfig}

 \usepackage{bbm}

\usepackage[usenames, dvipsnames]{color}

\usepackage[hyphens]{url}

\usepackage[pdfa,hidelinks]{hyperref}

 \usepackage{textgreek,upgreek,bm}

\usepackage{optidef}
\usepackage{graphics} 

\usepackage{amsmath} 
\usepackage{amssymb}  
\usepackage{balance}
 
\usepackage{verbatim}

\makeatletter
\newcommand\gobblepars{%
    \@ifnextchar\par%
 {\expandafter\gobblepars\@gobble}%
{}}
\makeatother

\def\whampar#1{\smallbreak\pagebreak[3]%
\noindent\textbf{#1} \gobblepars  \ \
\nopagebreak[4]%
}

\def\whamrm#1{\smallbreak\pagebreak[3]%
\noindent\text{\rm#1}\ \ \gobblepars}

\def\whamit#1{\smallbreak\pagebreak[3]%
\noindent\textit{#1}\ \ \gobblepars}

\def\wham#1{\smallbreak\pagebreak[3]%
\noindent\textbf{#1}\ \ \gobblepars}

\def\whamb{\wham{$\bullet$}}

\newcounter{rmnum}
\newenvironment{romannum}{\begin{list}{{\upshape (\roman{rmnum})}}{\usecounter{rmnum}
\setlength{\leftmargin}{2pt}
\setlength{\rightmargin}{4pt}
\setlength{\itemsep}{1pt}
\setlength{\itemindent}{5pt}
}}{\end{list}}

\newcounter{anum}

\def\tqsaprobe{\hbox{\scriptsize$\upxi$}}
\def\Sigmaqsa{\Sigma_{\tqsaprobe}}

\newif\ifreview
\newcommand{\rev}[1]{#1}
\newcommand{\new}[1]{\ifreview{\color{blue}#1}\else#1\fi}
\newcommand{\cnold}[1]{}

\def\Deltaf{\gamma_f}

\def\Deltabarf{\bar\gamma_f}

\def\state{{\sf X}}

\def\MC{\text{\MC}}

\def\transpose{\intercal}

\def\limsup{\mathop{\rm lim\ sup}}

\def\argmin{\mathop{\rm arg\, min}}

\newcommand{\field}[1]{\mathbb{#1}}

\def\posRe{\field{R}_+}
\def\Re{\field{R}}

\def\bdd#1{B^{\text{\rm\tiny\ref{#1}}}}

\def\varble{\,\cdot\,}

\def\epsy{\varepsilon}

\def\eqdef{\mathbin{:=}}

\def\zsigma{\varsigma}

\def\ind{\mathbbm{1}}  
   
\newtheorem{theorem}{Theorem}
\newtheorem{proposition}{Proposition}
\newtheorem{lemma}{Lemma}[section]
\newtheorem{corollary}[lemma]{Corollary}

\newtheorem{remark}{Remark}

\usepackage{cleveref}

 \def\sbullet{{\scalebox{0.75}{\textbullet}}}

\Crefname{corollary}{Corollary}{Corollaries}
\Crefname{eqnarray}{eq.}{eqs.}
\Crefname{equation}{eq.}{eqs.}

\def\ctr{\text{\tiny{\sf ctr}}}
\def\opt{\text{\tiny\sf opt}}

\Crefname{figure}{Fig.}{Figs.}
\Crefname{tabular}{Tab.}{Tabs.}
\Crefname{table}{Tab.}{Tabs.}
\Crefname{lemma}{Lemma}{Lemmas}

\Crefname{theorem}{Thm.}{Thms.}
\Crefname{definition}{Definition}{Definitions}
\Crefname{section}{Section}{Sections}
\Crefname{proposition}{Prop.}{Propositions}
\Crefname{assumption}{Assumption}{Assumptions}
\Crefname{example}{Example}{Examples}

\def\trace{\hbox{\rm trace\,}}  
\def\bfmW{\bfmath{W}}

\def\tilpi{{\tilde \pi}}

\def\tiltheta{{\tilde \theta}}

\def\tilf{\tilde f}

\DeclareFontFamily{U}{mathx}{\hyphenchar\font45}
\DeclareFontShape{U}{mathx}{m}{n}{<-> mathx10}{}
\DeclareSymbolFont{mathx}{U}{mathx}{m}{n}
\DeclareMathAccent{\widebar}{0}{mathx}{"73}

\def\bfmath#1{{\mathchoice{\mbox{\boldmath$#1$}}%
{\mbox{\boldmath$#1$}}%
{\mbox{\boldmath$\scriptstyle#1$}}%
{\mbox{\boldmath$\scriptscriptstyle#1$}}}}

\def\bfmX{\bfmath{X}}

\def\bfPhi{\bfmath{\Phi}}
\def\bfPsi{\bfmath{\Psi}}

 \def\FRAC#1#2#3{\genfrac{}{}{}{#1}{#2}{#3}}

\def\ddt{{\mathchoice{\FRAC{1}{d}{dt}}%
{\FRAC{1}{d}{dt}}%
{\FRAC{3}{d}{dt}}%
{\FRAC{3}{d}{dt}}}}

\def\half{{\mathchoice{\FRAC{1}{1}{2}}%
{\FRAC{1}{1}{2}}%
{\FRAC{3}{1}{2}}%
{\FRAC{3}{1}{2}}}}

\def\clA{{\cal A}}
\def\clB{{\cal B}}

\def\clE{{\cal E}}
\def\clF{{\cal F}}
\def\clG{{\cal G}}
\def\clH{{\cal H}}

\def\clI{{\cal I}}

\def\clM{{\cal M}}

\def\clQ{{\cal Q}}
\def\clR{{\cal R}}
\def\clS{{\cal S}}
\def\clT{{\cal T}}
\def\clU{{\cal U}}
\def\clV{{\cal V}}
\def\clW{{\cal W}}

\def\cdG{c_{{\text{\lower1pt\hbox{d}}}} }

\usepackage{bbold} 

\RenewEnviron{BaseMiniExclam}[7]{%
\selectConstraintMult{#1}%
\renewcommand{\localOptimalVariable}{#2}%
\begin{subequations}
\ifthenelse{\equal{#7}{b}}{\allowdisplaybreaks}%
#4
\begin{alignat}{5}
\bodyobj{#2}{#3}{#6}{#5}
\BODY
\end{alignat}
\end{subequations}%
\setStandardMini
}

\makeatletter
\def\thanks#1{\protected@xdef\@thanks{\@thanks
\protect\footnotetext{#1}}}
\makeatother
\title{Stabilization and Acceleration of Single-Observation Gradient-Free Optimization via State-Dependent Exploration and Zig-Zag Probing}

\author{Caio Kalil Lauand, \IEEEmembership{Affiliate Member, IEEE}, and Sean Meyn, \IEEEmembership{Fellow, IEEE}
\thanks{Financial support from  
ARO award
 W911NF2410389
  and NSF award  CCF 2306023
   is gratefully acknowledged.  }%
\thanks{This is the complete version of a paper submitted for publication,  with full proofs and further examples.}%
\thanks{C.~Kalil Lauand is with the Division of Systems Engineering, Boston University, Boston, MA, USA (email: cklauand@bu.edu).}
\thanks{S.~Meyn is with the Department of Electrical and Computer Engineering, University of Florida, Gainesville, FL, USA (email: meyn@ece.ufl.edu).}%
}

\IEEEoverridecommandlockouts

\begin{document}

\def\whampar#1{\smallbreak\pagebreak[3]%
\noindent\textbf{#1} \gobblepars  \ \
\nopagebreak[4]%
}

\newcommand*{\QED}{\hfill\ensuremath{\blacksquare}}
\def\qedIEEE{\nobreak\hspace*{\fill}~\QED\par \unskip }

\def\ProofOf#1{\whamit{#1}}

\def\tilnabla{{\widetilde{\nabla}\!}}

\newcommand{\qsaprobe}{{\scalebox{1.1}{$\upxi$}}}  
\newcommand{\bfqsaprobe}{{\scalebox{1.1}{$\bm{\upxi}$}}}  
\newcommand{\qsaprobeTwo}{\qsaprobe^\bullet}  %

\def\SAtime{\uptau}

\def\Lip{L}  
 
\def\Obj{\Upgamma}  
\def\barObj{\bar{\Obj}}
 
\def\Evo{\mathcal{X}}

\def\barell{{\overline {\ell}}}

\def\bara{{\overline {a}}}
\def\barb{{\overline {b}}}
\def\barc{{\overline {c}}}
\def\bare{\bar{e}}

\def\barf{{\widebar{f}}}
\def\barfzap{\bar{f}^{\textup{\textsf{zap}}}}

\def\barg{{\widebar{g}}}

   \def\ubarc{\underline{c}}
   \def\ubarw{\underline{w}}
   \def\ubary{\underline{y}}

\def\barclE{\bar{\clE}}
\def\barcx{{\barc}_{\hbox{\it\tiny X}}}

\def\barcy{{\barc}_{\hbox{\it\tiny Y}}}

\def\bard{{\overline {d}}}

\def\barf{{\widebar{f}}}
\def\barg{{\widebar{g}}}

\def\barh{{\overline {h}}}
\def\bark{{\overline {k}}}
\def\barI{{\overline {l}}}
\def\barm{{\overline {m}}}
\def\barn{{\overline {n}}}

\def\barp{{\overline {p}}}
\def\barq{{\overline {q}}}
\def\barr{{\overline {r}}}
\def\bars{{\overline {s}}}
\def\barv{{\overline {v}}}
\def\barw{{\overline {w}}}
\def\barx{{\overline {x}}}
\def\bary{{\overline {y}}}

\def\barA{{\bar{A}}}
\def\barB{{\bar{B}}}
\def\barC{{\bar{C}}}
\def\barD{{\bar{D}}}
\def\barE{{\bar{E}}}
\def\barF{{\bar{F}}}
\def\barH{{\bar{H}}}
\def\barJ{{\bar{J}}}
\def\barL{{\bar{L}}}
\def\barP{{\bar{P}}}
\def\barQ{{\bar{Q}}}
\def\barR{{\bar{R}}}
\def\barS{{\bar{S}}}
\def\barT{{\bar{T}}}
\def\barU{{\bar{U}}}
\def\barX{{\bar{X}}}
\def\barY{{\bar{Y}}}
\def\barZ{{\bar{Z}}}
 
 \def\bx{{{\cal B}(\state)}}

\def \barzeta{{\overline{\zeta}}}

\def\baratom{{\overline{\atom}}}

\def\bareta{{\overline{\eta}}}
\def\barho{{\overline{\rho}}}
\def\barmu{{\overline{\mu}}}
\def\barnu{{\overline{\nu}}}

\def\bartheta{{\overline{\theta}}}

\def\barTheta{{\overline{\Theta}}}

\def\barpsi{{\bar{\psi}}}

\def\barnabla{\bar{\nabla}}

\def\barlambda{\bar \lambda}

\def\tilh{\tilde{h}}
\def\baralpha{{\bar{\alpha}}}
\def\barbeta{{\bar{\beta}}}

\def\barepsy{{\bar{\epsy}}}
 
\def\barbP{\overline{\bfPhi}}
\def\barPhi{\overline{\Phi}}
 \def\barsigma{\overline{\sigma}}

\def\barSigma{\overline{\Sigma}}
\def\barDelta{\overline{\Delta}}
\def\barGamma{\overline{\Gamma}}
\def\barLambda{\overline{\Lambda}}

\def\bartau{\overline{\tau}}

\def\haPsi{{\widehat{\Psi}}}
\def\haGamma{{\widehat{\Gamma}}}
\def\haSigma{{\widehat{\Sigma}}}
\def\habfPhi{{\widehat{\bfPhi}}}

\def\haPi{{\widehat \Pi}}

\def\haP{{\widehat P}}
\def\haZ{{\widehat Z}}

\def\haf{{\hat f}}
\def\hag{{\hat g}}
\def\hah{{\hat h}}
\def\ham{{\hat m}}
\def\hay{{\widehat y}}
\def\hav{\hat v}
\def\hatheta{{\hat\theta}}
\def\hapsi{{\hat\psi}}
\def\hanu{{\hat\nu}}
\def\hamu{{\hat\mu}}
\def\halpha{{\hat\alpha}}
\def\habeta{{\hat\beta}}
\def\hagamma{{\hat\gamma}}

\def\haphi{\hat{\phi}}

\def\hanabla{\widehat{\nabla}}

\def\halambda{{\hat\lambda}}
\def\haLambda{{\hat\Lambda}}

\def\haA{\widehat A}
\def\haK{\widehat K}

\def\haT{\widehat T}
\def\haX{\widehat X}

\def\barfalpha{\bar{f}_{\!\alpha}}
\def\Aalpha{\derbarf_{\!\alpha}}

\def\Athree{\text{\rm(A3${}^\circ$)}}
\def\AthreeV{\text{\rm(A3${}^\bullet$)}}
\def\derbarf{\bar{A}}

\def\BelErr{\mathcal{B}}
\def\ocp{*}

 \def\Rtheta{R^\tTheta}

\def\REXP{R^\tEXP}

 \def\bEXP{b^\tEXP} 
 \def\btheta{b^\tTheta}

\def\SigmaCLT{\Sigma_{\text{\tiny \sf CLT}}}

\newlength{\noteWidth}
\setlength{\noteWidth}{.75in}
\long\def\notes#1{\ifinner
{\footnotesize #1}
\else 
\marginpar{\parbox[t]{\noteWidth}{\raggedright\tiny#1}}  
\fi\typeout{#1}}

\def\psisub#1{\psi_{(#1)}}
\def\upsisub#1{\underline{\psi}_{(#1)}}
\def\tilpsisub#1{{\widetilde \psi}_{(#1)}}

\def\csub#1{c_{#1}}
\def\tilcsub#1{{\tilde c}_{#1}}

\def\EXPs{N}
\def\EXP{\mathcal{W}}

\def\tEXP{{\text{\tiny$\EXP$}}}

 \def\feeUnique{\mathcal{C}^\tTheta}

 \def\ctheta{c^\tTheta}
\def\cEXP{c^\tEXP}

\def\tERM{{\text{\tiny ERM}}}

\def\density{p}

\def\RateFn{\bar{I}}

\def\diffDPT{D}

\def\Amap{a}

\def\BE{{\cal B}}
\def\maxBE{\overline{\cal B}}

\def\Tdiff{\mathcal{D}}
\def\barTdiff{\bar{\mathcal{D}}}
\def\tilTdiff{\widetilde{\mathcal{D}}}

\def\thetaPR{\theta^{\text{\tiny\sf  PR}}}
\def\tilthetaPR{\tilde{\theta}^{\text{\tiny\sf  PR}}}

\def\lambdamin{\lambda_{\textup{\rm\tiny min}}}
\def\lambdamax{\lambda_{\textup{\rm\tiny max}}}

\def\preODEstate{\Uppsi} 
\def\bfpreODEstate{\bm{\preODEstate}}
\def\barpreODEstate{\bar{\preODEstate}}
\def\tilpreODEstate{\tilde{\preODEstate}}
\def\hatpreODEstate{\widehat{\Upxi}}
\def\bfhatpreODEstate{\hat{\bfpreODEstate}}

\def\ODEstate{\Uptheta} 
\def\bfODEstate{\bm{\Uptheta}}
\def\barODEstate{\widebar{\Uptheta}}
\def\tilODEstate{\widetilde{\Uptheta}}
\def\haODEstate{\widehat{\Uptheta}}
\def\bfhaODEstate{\widehat{\bfODEstate}}

\def\ODEstatePR{\ODEstate^{\text{\tiny\sf PR}}}
\def\ODEstatePRF{\ODEstate^{\text{\tiny\sf PRF}}}
\def\ODEstatePRm{\ODEstate^{\text{\tiny\sf PR$-$}}}

\def\odestate{\upvartheta}
\def\bfodestate{\bm{\upvartheta}}

\def\Nsam{N}

\def\belief{\text{\large$\beta$}}

\def\fee{\upphi}
\def\feex{\widetilde{\fee}}

 \def\feeF{\phi^{\hbox{\tiny \rm F}}}
 \def\feeD{\phi^{\hbox{\tiny \rm D}}}
 
\def\Hor{\mathcal{T}} 
\def\hor{\uptau}   

\def\Qstar{Q^\star}
\def\Hstar{H^\star}

\def\bfpi{\bfmath{\uppi}} 
\def\cpi{\check{\uppi}}
\def\tilpi{{\tilde \uppi}}

\def\piM{\uppi^{\hbox{\tiny \rm M}}}

\def\rglCLT{\rangle_{\text{\tiny \sf CLT}}}
\def\rglLt{\rangle_{L_2}}

\def\prpi{\upmu}

\def\hatDelta{\widehat \Delta}
\def\MD{\clW}
\def\Mart{\clM}

\def\elig{\zeta}
\def\bfelig{\bfmath{\zeta}}

\def\uc{\underline{c}}

\def\uh{\underline{h}}
\def\uq{\underline{q}}

\def\uH{\underline{H}}
\def\uQ{\underline{Q}}
\def\uQstar{\underline{Q}^\star}

\def\utheta{\underline{\theta}}  
  
\def\discRate{\Gamma}
\def\disc{\gamma}

\def\stepf{\beta}

\def\scerrorSymbol{Z}
  
\def\scerror#1#2{\scerrorSymbol_{#1}^{(#2)}}

\def\scerrorpull#1#2{\scerror{#1 \mid \mydash}{#2}}

\def\sclim{X}

\def\cz{\check{z}}
\def\tilz{\tilde{z}}

\def\barfinf{\barf_{\infty}}
\def\SAtime{\uptau}
\def\SAfn{s}

\def\tTheta{{\text{\tiny$\Theta$}}}

\def\SigmaTheta{\Sigma_\tTheta}

\def\thetaPR{\theta^{\text{\tiny\sf  PR}}}
\def\tilthetaPR{\tilde{\theta}^{\text{\tiny\sf  PR}}}
\def\SigmaPR{\Sigma^{\text{\tiny\sf PR}}_\tTheta}

\def\bcbm{b_{\hbox{{\rm\tiny CBM}}}}
 
\def\Gexp{\clG^+(\gamma)}
\def\Gexps{\clG^+(s)}

 \def\head#1{\paragraph{\textit{#1}}}

 \def\bfDelta{\bfmath{\Delta}}

\def\implies{\Rightarrow}

\def\eqdef{\mathbin{:=}}

\def\lebmeas{\mu^{\hbox{\rm \tiny Leb}}}
\def\Prbty{{\cal  M}}
\def\Prob{{\sf P}}
\def\Probsub{{\sf P\! }}
\def\Expect{{\sf E}}

\def\Var{\hbox{\sf Var}}
\def\Cov{\hbox{\sf Cov}}
\def\CV{\hbox{\sf CV}}

\def\lgmath#1{{\mathchoice{\mbox{\large #1}}%
{\mbox{\large #1}}%
{\mbox{\tiny #1}}%
{\mbox{\tiny #1}}}}

\def\One{{\mathchoice{\lgmath{\sf 1}}%
{\mbox{\sf 1}}%
{\mbox{\tiny \sf 1}}%
{\mbox{\tiny \sf 1}}}}

\def\Zero{{\mathchoice{{\sf 0}}
{\mbox{\sf 0}}%
{\mbox{\tiny \sf 0}}%
{\mbox{\tiny \sf 0}}}}

\def\taboo#1{{{}_{#1}P}}

\def\tinybull{\hbox{\tiny$\ddag$}}

\def\bullP{{{}_{\tinybull}P}}

\def\bullX{X_{\tinybull}}
\def\bfmbullX{\bfmX_{\tinybull}}
\def\bullstate{\state_{\tinybull}}
\def\bullx{x^{\tinybull}}
\def\bullh{h_{\tinybull}}
\def\bullc{c_{\tinybull}}
\def\bulltau{\tau_{\tinybull}}

\def\io{{\rm i.o.}}

\def\as{{\rm a.s.}}
\def\Vec{{\rm vec\, }}

 \def\Tol{\text{\rm Tol}}

 \def\epsy{\varepsilon}

\def\varble{\,\cdot\,}

\def\uE{\underline{E}}

\def\barfzap{\bar{f}^{\textup{\textsf{zap}}}}

\def\barfTD{\bar{f}^{\textsf{TD}}}
\def\ATD{A^{\textsf{TD}}}
\def\bTD{b^{\textsf{TD}}}

\def\barfg{\bar{f}^{\textsf{g}}}
\def\Ag{A^{\textsf{g}}}
\def\bg{b^{\textsf{g}}}

\def\barfG#1{\barf^{#1}}

\def\formtmp#1#2{{\vskip12pt\noindent\fboxsep=0pt\colorbox{#1}{\vbox{\vskip3pt\hbox to \textwidth{\hskip3pt\vbox{\raggedright\noindent\textbf{#2\vphantom{Qy}}}\hfill}\vspace*{3pt}}}\par\vskip2pt%
\noindent\kern0pt}}

\newtheorem{example}{Example}

\def\eb{\upepsilon_{\sbullet}}
\def\ebar{\bar{\upepsilon}}

\def\Oops{\Upupsilon}
\def\barOops{\bar{\Upupsilon}}

\providecommand{\norm}[1]{\lVert#1\rVert}
\def\cent#1{#1^{\textsf{c}}}

\def\sigmaPR{\sigma^{\text{\tiny\sf PR}}}

\def\thetaPRw#1#2{\thetaPR_{#1,#2}}

\allowdisplaybreaks[1]

\def\SigmaPR{\Sigma^{\text{\tiny\sf PR}}}
\Crefname{appendix}{Appendix}{Appendices}
\def\barfPR{\barf^{\text{\tiny\sf PR}}}
\def\nabobjPR{\nabla\Obj^{\text{\tiny\sf PR}}}

\newenvironment{revblock}{}{}
\newenvironment{newrevblock}{\ifreview\color{blue}\fi}{}
\def\tame{\mathsf{T}}
\def\nobs{\Obj^{b}}
\def\barnobs{\bar{\Obj}^{b}}
\providecommand{\barF}{\widebar{F}}
\def\odec{\odestate^{\wf}}
\def\res{\mathsf{e}}
\def\amp{\mathsf{s}_*}
\def\Rthree{R^{\scriptscriptstyle(3)}_{+}}
\def\wf{\upeta}
\def\Sxi{S_{\tqsaprobe}}
\def\abias{\upbeta^{\infty}}

\definecolor{skgreen}{rgb}{0,0.45,0.25}

\def\bcurv{\upbeta^{\text{\tiny\sf curv}}}

\maketitle
\thispagestyle{empty}

\begin{abstract}
Simultaneous perturbation stochastic approximation (SPSA) is an approach to gradient-free optimization introduced by Spall.   The single-observation version,  1SPSA,  is the natural choice when each function evaluation is a new experiment on a running system.    Two obstacles limit its use:   existing theory assumes that the estimates are bounded,  and the variance of the estimates grows as the exploration gain $\eb$ is reduced.    This paper removes both.
(i)  \textit{Stabilization:}   with an exploration gain that does not depend on the estimates,  1SPSA may diverge,  even for a quadratic objective,  while a state-dependent exploration gain ensures convergence from every initial condition.
(ii)  \textit{A tradeoff:}   for a general Markovian exploration sequence,  the Polyak--Ruppert covariance and the asymptotic bias are identified to leading order in $\eb$.    Exploration with memory,  such as zig-zag exploration,  reduces the covariance from order $\eb^{-2}$ to order $\eb^{2}$,  but the same memory creates an asymptotic bias of order $\eb^{-2}$.
(iii)  \textit{Acceleration:}   a tamed washout filter,  which subtracts a running estimate of the mean from a normalized observation,  escapes the tradeoff:   with i.i.d.\ exploration the covariance and the asymptotic bias are both of order $\eb^2$.    Finite-$n$ bounds are obtained,  and an application to the tuning of a PI controller illustrates the theory.
\end{abstract}

\begin{IEEEkeywords}
Simultaneous perturbation stochastic approximation, 
gradient-free optimization,  extremum seeking control,  adaptive control,     Polyak--Ruppert averaging,   stochastic approximation.
\end{IEEEkeywords}
\new{\noindent\textit{MSC 2020:}   62L20,  90C56,  93C40,  93E35.}

\section{Introduction}
\label{s:intro}

This article addresses algorithms for estimating the global minimum of an objective function $\Obj: \Re^d \to \Re$, denoted by $\theta^\opt \in \argmin_\theta \Obj(\theta)$. In many practical scenarios, the gradient of $\Obj$ is either unavailable or computationally expensive to obtain. To tackle such challenges, zeroth-order (or derivative-free) optimization methods are available, relying solely on function evaluations rather than gradient information.

\begin{figure*}[t]
\centering
\includegraphics{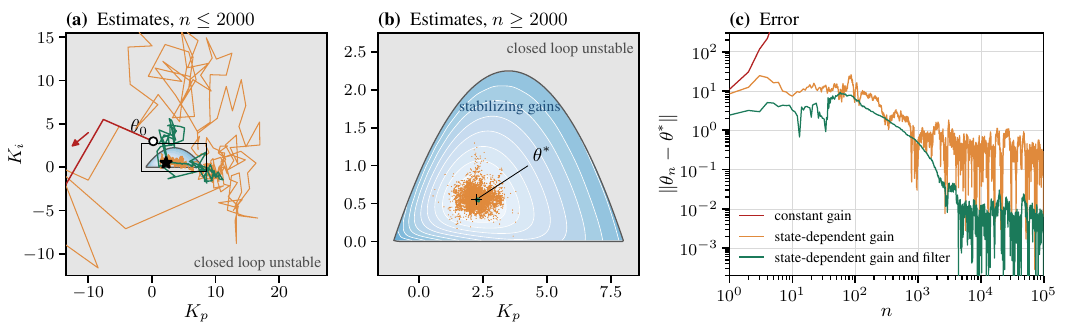}
\caption{\rev{Tuning the gains $\theta=(K_p,K_i)$ of a PI compensator with 1SPSA  (\Cref{s:exp-PI}).     \new{Panels (a) and (b) show} trajectories of the estimates,  with a contour plot of $\Obj$ within the region of stabilizing gains.     (a)  The estimates diverge with a constant exploration gain.     (b)  Convergence to $\theta^*$ is observed with a state-dependent gain satisfying the assumptions of this paper.     (c)  The error for \new{these two runs,  and the impact of filtering}:   divergence with the constant gain,  and the dramatic acceleration obtained with the proposed filter.}}
\label{fig:PIintro}
\end{figure*}

Two special cases of the Simultaneous Perturbation Stochastic Approximation (SPSA) approach introduced by Spall \cite{spa03,spa97,spa92} are expressed as follows:
\begin{subequations}
\begin{align}
\hspace{-0.32cm}
\text{1SPSA:} \  \theta_{n+1}
&=
 \theta_{n} - \alpha_{n+1}   \frac{1}{\epsy_n}  \qsaprobe_{n+1} \Obj^+_n
\label{e:1SPSA}
\\
\hspace{-0.32cm}
\text{2SPSA:}\ \theta_{n+1}
&=
 \theta_{n} - \alpha_{n+1}   \frac{1 }{2 \epsy_n} \qsaprobe_{n+1} [\Obj^+_n - \Obj^-_n]
\label{e:2SPSA}
 \\[.5em]
\Obj^+_n = \Obj(\theta_n & + \epsy_n\qsaprobe_{n+1})  \, ,
\quad
\Obj^-_n =\Obj(\theta_n - \epsy_n\qsaprobe_{n+1})
\end{align}
in which $\{\alpha_{n+1}\}$ is known as the ``step-size'' or ``learning-rate'',
$\{ \epsy_n \}$  is the  \textit{exploration gain}, and   $\{ \qsaprobe_{n+1}   : n\ge 0 \}$
 is the
\textit{exploration sequence}---all
   specified in algorithm design.
\label{e:SPSA_spall}
\end{subequations}
In the SPSA literature the exploration gain is deterministic,  and in particular it does not depend on $\{\theta_n\}$.    We call such a choice \textit{oblivious}.

The 1SPSA recursion requires a single observation at each iteration.   This is valuable whenever the parameter is applied to a running system,  so that each function evaluation means operating the system with a new parameter value:  the two evaluations at $\theta_n\pm\epsy_n\qsaprobe_{n+1}$ required by 2SPSA cannot be obtained under identical conditions.   This is the standard setting of extremum seeking control (ESC) \cite{laumey22d},  and of one-point feedback in machine learning \cite{flaxman2005online,zhazhojizav22,chetangli22}.
We consider exclusively 1SPSA,  and we assume throughout that observations are noise-free.

\Cref{fig:PIintro} shows an example of this kind,  the tuning of the two gains of a PI compensator from closed-loop experiments,  and it previews the two contributions of the paper.     The standard algorithm diverges.     A modification of the exploration gain makes it convergent from every initial condition  (\textit{stabilization}),  and a filter applied to the observations then reduces the error by orders of magnitude  (\textit{acceleration}).
Two obstacles stand in the way of a satisfactory theory for 1SPSA,  and of its application:   stability,  and variance.

\wham{Stability is assumed in prior work:}
It is assumed in \cite{spa92,spa97,spa03} that the entries of $\{  \qsaprobe_{n+1}  \}$ are i.i.d.\  with a symmetric distribution,  and that the sequences $\{\upepsilon_n \}$ and $\{ \alpha_n\}$ are deterministic and vanishing.    Convergence to $\theta^\opt$ and rates of convergence are then established  subject to the \textit{assumption} that the   sequence of estimates $\{ \theta_n \}$ is bounded with probability one.

For 2SPSA this assumption is easily verified \rev{for objective functions satisfying the mild assumptions of this paper,}   using the stability theory of stochastic approximation  \cite{bormey00a,borchedevkonmey25,vid23}, \cite[Ch.~4]{CSRL}.    For 1SPSA it cannot be verified,  because it is false in general:   the update grows quadratically in $\theta$ for a quadratic objective,  which violates the Lipschitz condition imposed in the SA literature.   With an oblivious gain the estimates may then diverge.

\rev{The same is true when the recursion is combined with a \textit{washout filter},  a standard component of ESC \cite{krswan00}:
\begin{equation}
\begin{aligned}
\theta_{n+1} &= \theta_n - \alpha_{n+1}\frac{1}{\epsy_n}\qsaprobe_{n+1}\,\bigl[\Obj^+_n-\wf_n\bigr]\,,
\\
\wf_{n+1} &= \wf_n + \alpha_{n+1}\bigl[\Obj^+_n-\wf_n\bigr]\,.
\end{aligned}
\label{e:washout}
\end{equation}
The sequence $\{\wf_n\}$ is a running average of the observations;   its purpose is explained below.}

\begin{proposition}[Divergence of unmodified 1SPSA]
\label[proposition]{t:diverge}
Consider the 1SPSA recursion \eqref{e:1SPSA} with $d=1$,  $\Obj(\theta)=\theta^2$,
probes $\{\qsaprobe_n\}$ i.i.d.\ and uniform on $\{-1,1\}$,
an oblivious exploration gain $\{\epsy_n\}$ satisfying  $\epsy_{n+1}/\alpha_{n+2}\le 2 \epsy_n/\alpha_{n+1}$ for all $n$,
and step-sizes satisfying $\alpha_n \le 1/2$ for all $n$.
\begin{romannum}
\item  If $|\theta_m| \ge 3\epsy_m/\alpha_{m+1}$ for some $m$,  then  every realization of the algorithm satisfies
\[
|\theta_n| \ge 2^{\,n-m} |\theta_m| \,, \qquad n\ge m\,.
\]
\item Suppose in addition that $\epsy_n\downarrow 0$ and $\sum_n \alpha_{n+1}/\epsy_n=\infty$.  Then,  for every initial condition $\theta_0\in\Re$,
\[
\Prob\bigl( \lim_{n\to\infty} |\theta_n| = \infty \bigr) > 0\,.
\]
\item \textup{(constant gain)}  If $\epsy_n\equiv\eb$,  then the interval $[-\eb,\eb]$ is invariant:   if $|\theta_m|\le\eb$ for some $m$,  then every realization satisfies $|\theta_n|\le\eb$ for all $n\ge m$.
\item \textup{(washout filter)}  Consider instead \rev{the washout filter \eqref{e:washout}},  under the same assumptions.    If $|\theta_m| \ge 12\epsy_m/\alpha_{m+1}$ and $0\le \wf_m\le\theta_m^2/2$ for some $m$,  then every realization satisfies the bound in (i).
\end{romannum}
\end{proposition}

The proof is contained in \Cref{s:AppDiverge}.

The hypotheses of (i) and (ii) hold for the standard choices $\alpha_n = \alpha_0 n^{-\rho}$ and $\epsy_n = \epsy_0 n^{-\gamma}$ with $0<\gamma<\rho<1$,  such as $\rho=0.602$ and $\gamma=0.101$ recommended in \cite[Sec.~7.5]{spa03}.
Part (iii) is the local stability familiar from ESC \cite{krswan00},   while by (i) the estimates diverge from every $|\theta_0|\ge 3\eb/\alpha_1$.
The mechanism is the zero-mean term $-\qsaprobe_{n+1}\Obj(\theta_n)/\epsy_n$ in the update,  which grows quadratically in $\theta_n$:   a single unlucky probe can place the iterate beyond a threshold from which doubling is certain.
\rev{The same mechanism is at work in \new{\Cref{fig:PIintro}~(a)},  where the objective is neither quadratic nor convex:   with a constant gain the error exceeds $10^6$ after eight iterations.}
\Cref{fig:quad}~(a) in \Cref{s:main} shows six runs with a constant gain,  $\epsy_n\equiv\eb =1/2$,  for the quadratic objective of the proposition:   the runs initialized at $|\theta_0|\le \eb$ converge,  and the runs initialized at $|\theta_0| = 2\eb$ diverge.
The threshold $3\epsy_m/\alpha_{m+1}$ in part (i) shows the only remedy available with an oblivious gain:   \textit{the region of convergence is enlarged by reducing the step-size relative to the exploration gain.}

\wham{Stabilization without loss of gain:}
The remedy proposed in this paper is a \textit{state-dependent} exploration gain,
\begin{equation}
\epsy_n = \upepsilon(\theta_n) \,, \qquad  \upepsilon(\theta)=\eb\, b(\theta)\,,
\label{e:activegain}
\end{equation}
in which $\eb>0$ is a constant and $b\colon\Re^d\to[1,\infty)$ is a design function with linear growth,  such as $b(\theta) = \sqrt{1+\|\theta\|^2}$.    The quadratic growth of the update is then reduced to linear growth.
The step-size sequences considered in this paper are of the form
\begin{equation}
\alpha_n = \min\{\alpha_0, n^{-\rho}\}\,,\qquad n\ge1\,,
\label{e:stepsize}
\end{equation}
with $\rho\in(0,1)$ and $\alpha_0\in(0,1]$,  and the estimates converge from every initial condition for every such sequence  (\Cref{t:1SPSAconv}).    \rev{In \Cref{fig:PIintro} the \new{runs} with the state-dependent gain \new{use} the same step-size,  initial condition and exploration sequence as the run with the constant gain,  and \new{they converge}.}

In \cite{spa92,spa97,spa03} the exploration gain vanishes,  so that the error introduced by exploration,  of order $\epsy_n^2$,  vanishes.    Here $\eb$ is fixed during a run:   with i.i.d.\ exploration a vanishing gain inflates the variance,  as explained next.

\wham{Variance and the Polyak--Ruppert covariance:}
Once stability is settled,  the standard measure of performance for a stochastic approximation (SA) algorithm is the covariance of its estimates.    1SPSA is an SA recursion,
\begin{equation}
\theta_{n+1} = \theta_n + \alpha_{n+1} f(\theta_n,\Phi_{n+1})
\label{e:SA_recur}
\end{equation}
in which $\bfPhi = \{\Phi_n\}$ is a Markov chain with unique invariant measure denoted $\uppi$,  and the probes are $\qsaprobe_n=\qsaprobe(\Phi_n)$;   $f$ is defined in \eqref{e:f1SPSA} below.   The goal of SA is to compute a root $\theta^*$ of the mean vector field   $\barf(\theta) = \Expect_\uppi[f(\theta,\Phi)]$.    For 1SPSA,   $\barf = -\Sigmaqsa\nabla\Obj + O(\eb^2)$,  with $\Sigmaqsa$ the covariance of a single probe,   and the \textit{exploration bias} is $\|\theta^*-\theta^\opt\| = O(\eb^2)$.    The estimates of Polyak and Ruppert \cite{rup88,pol90,poljud92} are the averages
$
\thetaPR_N = N^{-1}\sum_{n=0}^{N-1}\theta_n
$,
and under general conditions  \cite{poljud92,borchedevkonmey25}  they satisfy a central limit theorem whose \textit{asymptotic covariance} may be expressed
\begin{equation}
\begin{gathered}
\SigmaPR \eqdef \lim_{N\to\infty} N\Cov(\thetaPR_N) \,,
\\
\rev{\textit{where,}}\quad \SigmaPR = G^*\Sigma_{\Delta^*} G^{*\transpose}\,,
\quad
G^* = -[\partial_\theta\barf\,(\theta^*)]^{-1}\,,
\end{gathered}
\label{e:SigmaPRintro}
\end{equation}
in which $\Sigma_{\Delta^*}$ is the asymptotic covariance of the stationary sequence $\{\Delta^*_n \eqdef f(\theta^*,\Phi_n)\}$,  defined in the same way:    $\Sigma_{\Delta^*}=\lim_{N\to\infty}N\Cov\bigl(N^{-1}\sum_{n=1}^{N}\Delta^*_n\bigr)$.    The matrix $\SigmaPR$ is the benchmark of SA theory:   it is minimal,  in the matrix sense,  among the asymptotic covariances that can be obtained by the introduction of a matrix gain in  \eqref{e:SA_recur} \new{\cite{benmetpri90,CSRL}}.

For 1SPSA with the i.i.d.\ probes of \cite{spa97} this optimal covariance may be massive.    A small exploration gain is required for a small exploration bias,   but $f(\theta^*,\Phi_n)$ contains the zero-mean term $-\qsaprobe_n\Obj(\theta^*)/\upepsilon(\theta^*)$,  \rev{henceforth called} the \textit{dominant disturbance},  so that $\SigmaPR$ grows as $\eb^{-2}$.

\wham{Exploration with memory and the tradeoff:}
In \cite{laumey25b} the asymptotic covariance was reduced through \textit{zig-zag} exploration,
\begin{equation}
\qsaprobe_{n}  =     \zsigma\,[W_n - W_{n-1}]
\label{e:zigzagintro}
\end{equation}
in which $\{W_n\}$ is i.i.d.\ and $\zsigma>0$ is a constant.    Each probe has covariance $\Sigmaqsa>0$,  but the partial sums of $\{\qsaprobe_n\}$ telescope,  so the asymptotic covariance of the exploration sequence is zero.    The dominant disturbance then makes no contribution to $\Sigma_{\Delta^*}$,   and there are constants $B_0,B_1$,  independent of $\eb$,  such that for all $\eb>0$ sufficiently small,
\begin{subequations}
\begin{align}
\trace( \SigmaPR  )
& \ge
 B_0 \frac{1}{\eb^2}  \big[ \Obj\, (\theta^\opt ) \big]^2  &&\text{(i.i.d.)}
\label{e:IID_var}
\\
\trace( \SigmaPR  )
  & \le
    B_1 \eb^2  &&\text{(zig-zag)}
\label{e:ZZ_var}
\end{align}
\label{e:BigSmall}
\end{subequations}
\rev{Numerical experiments surveyed in \cite{laumey25b} confirm these bounds and their refinements.}
\Cref{fig:quad}~(c) shows the outcome of a numerical experiment in which $\eb$ ranges from $0.05$ to $0.1$:   the variance of the PR average is reduced by a factor between $4\times10^4$ and $2\times 10^6$.

The present paper shows that this acceleration has a price.
The \textit{bias} at iteration $n$ is denoted $\upbeta_n \eqdef \Expect[\theta_n]-\theta^*$,  and for vanishing step-size the \textit{asymptotic bias} is $\abias\eqdef\lim_{n\to\infty}\upbeta_n/\alpha_n$.     For the constant step-size algorithm it is defined as the double limit,
\begin{equation}
\abias\eqdef\lim_{\alpha\downarrow0}\, \lim_{n\to\infty} \frac{1}{\alpha}\, \upbeta_n \,.
\label{e:asymbiasdef}
\end{equation}
For zig-zag exploration,  \Cref{t:twoterms} gives $\abias=-G^*\barOops^*+O(\eb^2)$,  with
\begin{equation}
\barOops^*  =   - \frac{\Obj(\theta^*)^2 }{ 2 \eb^2\,  b(\theta^*)^3 } \, \Sigmaqsa \nabla b\, (\theta^*)   + O(1)\,.
\label{e:OopsIntro}
\end{equation}
The asymptotic bias is of order $1/\eb^2$,  unless $\Obj(\theta^*)=0$ or $\nabla b\,(\theta^*)=0$.
This is not special to zig-zag exploration.     \Cref{t:twoterms} treats a general Markovian exploration sequence,  and \Cref{t:tradeoff} shows that $\barOops^*$ is of this order whenever the asymptotic covariance of the exploration sequence is zero.

\wham{The tamed washout filter:}
Subtracting a constant $c$ from the objective does not change any optimizer $\theta^\opt$,  and does not change the root $\theta^*$,  since the probes have zero mean.     This flexibility is valuable because the dominant disturbance is proportional to $\Obj(\theta^*)-c$ after this subtraction.
The optimal offset $c=\Obj(\theta^*)$ may be estimated from the same observations:   \rev{this is the purpose of the sequence $\{\wf_n\}$ in the washout filter \eqref{e:washout}.}
The map from $\{\Obj^+_n\}$ to $\{\Obj^+_n-\wf_n\}$ is a high-pass filter,  the discrete-time counterpart of the washout filter of ESC \cite{krswan00}.
The filter does not stabilize the algorithm:   with an oblivious gain the estimates diverge as before  (\Cref{t:diverge}~(iv)).     With the state-dependent gain \eqref{e:activegain} the update of $\wf_n$ still grows quadratically in $\theta_n$,  so the pair $(\theta_n,\wf_n)$ is not a Lipschitz recursion,   and experiments show transients far larger than without the filter  (\Cref{fig:tamed}).
The \textit{tamed} washout filter of \Cref{s:tamedsec} applies the filter to the normalized observation $\Obj^+_n/b(\theta_n)$.     This restores the Lipschitz property,  leaves the mean flow of 1SPSA unchanged,  and replaces $\Obj(\theta^*)$ in the dominant disturbance by a quantity of order $\eb^2$.     With i.i.d.\ exploration,  the asymptotic covariance and the asymptotic bias are then both of order $\eb^2$.

\wham{Approach to analysis:}
The ODE method for establishing convergence of  \eqref{e:SA_recur} begins with verification of global asymptotic stability of the  \textit{mean flow}  $\ddt \odestate_t  = \barf(\odestate_t)$.
The recursion \eqref{e:SA_recur} is re-written as a ``noisy''  Euler approximation,
$
 \theta_{n+1} = \theta_n + \alpha_{n+1} [\barf(\theta_n) + \Delta_{n+1}]
$,
in which $\Delta_{n+1} = f(\theta_n,\Phi_{n+1}) - \barf(\theta_n)$ is the \textit{disturbance}.
For i.i.d.\ exploration $\{\Delta_{n+1}\}$ is a martingale difference sequence.    For exploration with memory,  the decomposition of  M\'etivier and Priouret \cite{metpri87},  in the form adopted in \cite{laukonmey25a},  writes it as a martingale difference sequence plus a telescoping sequence,  plus a term proportional to the step-size that is responsible for the asymptotic bias;    all three are expressed through Poisson's equation for $\bfPhi$.
In symbols,
\begin{equation}
\Delta_{n+1} =  \MD_{n+1} + \clT_{n+1} - \clT_{n} - \alpha_{n+1}\Oops_{n+1}
\label{e:DeltaDecomp}
\end{equation}
in which $\{\MD_{n+1}\}$ is a martingale difference sequence;   see  \Cref{s:AppPoisson}.
The finite-$n$ bounds of this paper are explicit in $n$,  in the initial condition,  and in $\eb$.

\wham{Contributions:}    The following are obtained subject to \rev{mild assumptions on the objective,  the exploration sequence and the step-size sequence:}   see  (A1)--(A5) in  \Cref{s:setting}.

\whamb  \textit{Stabilization (\Cref{t:diverge} and \Cref{t:1SPSAconv}).}
The algorithm may diverge with an oblivious exploration gain.
With the state-dependent gain \eqref{e:activegain} the algorithm is ultimately bounded,   for every initial condition,
and subject to (A4),  $\theta_n\to\theta^*$ almost surely and in $L_p$,  with
$\| \theta_n - \theta^*\|_{2p} = O(\sqrt{\alpha_n})$,  and  $\|\theta^\opt - \theta^* \| = O(\eb^2)$.

\whamb  \textit{Covariance and bias (\Cref{t:twoterms} and \Cref{t:tradeoff}).}
For a general Markovian exploration sequence,  formulas are obtained for $\SigmaPR$ and for the asymptotic bias $\abias$,  to leading order in $\eb$.     The covariance $\SigmaPR$ is of order $1/\eb^2$,  unless the asymptotic covariance of the exploration sequence is zero.     In that case $\SigmaPR$ is of order $\eb^2$,  and the asymptotic bias is of order $1/\eb^2$,  unless $\Obj(\theta^*)=0$ or $\nabla b\,(\theta^*)=0$.     The formula \eqref{e:OopsIntro} for zig-zag exploration is a special case.

\whamb  \textit{The tamed washout filter (\Cref{t:tamedthm} and \Cref{t:budget-tamed}).}
With i.i.d.\ exploration the algorithm is stable from every initial condition for every $\rho\in(0,1)$,   and finite-$n$ bounds on bias,  mean-square error and covariance are obtained,  with $\trace(\SigmaPR)=O(\eb^2)$ and $\|\abias\|=O(\eb^2)$.     With a prescribed budget of $N$ observations,  a root-mean-square error of order $\log(N)/N$ is attainable.

\whamb  \textit{Experiments.}   The algorithm is tested in optimal tuning of gains in a PI compensator.     It is found that the washout filter removes large transients,  and the state-dependent gain is required for convergence,  with or without the filter.

\wham{Literature Review:}
The algorithms of Spall \cite{spa87,spa92,spa97} follow the seminal work of  Kiefer and Wolfowitz  \cite{kiewol52};  see also \cite{bhaprapra13,bhabor03,gos15,asmgly07}.
In the setting of a vanishing exploration gain with noisy observations,   the best possible convergence rate for the mean-square error is  $O(n^{-(p-1)/p} )$,
 provided the  objective function is $p$-fold differentiable at $\theta^\opt$ \cite{poltsy90};   see \cite{fab68b,dipren97,dip03,spa12,pasgho13,larmenwil19} for more history.
ESC theory has been developed almost exclusively in continuous time.     \rev{The standard conclusion is \textit{semi-global practical} stability \cite{tannesmar06},  in which a large region of attraction is obtained only by reducing the gain.     The state-dependent exploration gain was introduced in \cite{laumey22d} to obtain convergence from every initial condition,  and rates of convergence based on this gain are obtained in \cite{laumey22d,laumey22e,laumey25a}.}
One-point feedback has an independent history in the learning literature, beginning with \cite{flaxman2005online}.   \new{The gradient estimate of \cite{flaxman2005online} is the update of 1SPSA with i.i.d.\ exploration,  uniform on the unit sphere,  applied to online convex optimization on a compact set.}   The residual-feedback oracle of \cite{zhazhojizav22} differences successive observations\new{:   it is the washout filter \eqref{e:washout} with $\alpha_{n+1}$ replaced by one,  so that $\wf_{n+1}=\Obj^+_n$,  with no taming and no state-dependent gain;   the analysis relies instead on a global Lipschitz bound on the objective,  which bounds the difference of successive observations.     Zig-zag exploration} differences successive probes \new{instead.     For noise-free observations,  \cite{yecha25} shows that residual feedback attains a sample complexity linear in the dimension,  as two-point methods do.}     \cite{chetangli22} carries the high-pass and low-pass filters of ESC to one-point zeroth-order optimization\new{,  and contains residual feedback as a special case.}
\new{These works assume a compact domain or an objective that is globally Lipschitz continuous,  and the exploration gain is chosen according to the time horizon or the target accuracy.     \Cref{s:tamedsec} compares their rates with ours.}

We build on the asymptotic theory of SA with Markovian noise in \cite{borchedevkonmey25},  the bias theory of \cite{laukonmey25a},  and the $L_p$ bounds and bias limits of \cite{laumey24a} for step-size exponents $\rho\in(0,1)$.
A preliminary version of the stability theory and of zig-zag exploration appeared in \cite{laumey25b}.

\wham{Organization:}   \Cref{s:setting} contains the assumptions,  \Cref{s:main} the results for 1SPSA with a general exploration sequence,  \Cref{s:tamedsec} the tamed washout filter,  and \Cref{s:SPSA_exp} numerical experiments.
Proofs are contained in the appendices.

\section{Problem Setting and Assumptions}
\label{s:setting}

\subsection{1SPSA as stochastic approximation}
\label{s:setting_SA}

The 1SPSA recursion \eqref{e:1SPSA} with exploration gain $\epsy_n = \upepsilon(\theta_n)$ is expressed as SA  \eqref{e:SA_recur} with
\begin{equation}
f(\theta,\phi) \eqdef -  \frac{ \qsaprobe(\phi) }{ \upepsilon(\theta) }  \, \Obj\bigl(\theta +  \upepsilon(\theta)   \qsaprobe(\phi) \bigr)
\label{e:f1SPSA}
\end{equation}
in which $\qsaprobe_{n} = \qsaprobe(\Phi_{n})$,  and $\bfPhi$ is the Markov chain of assumption (A3) below,  with state space $\state$,  transition kernel $P$ and unique invariant measure $\uppi$.
The joint process $\Psi_n = (\theta_n ; \Phi_n)$ is also Markovian.
The mean vector field is  $\barf(\theta) = \Expect_\uppi[ f(\theta,\Phi)]$,  where the subscript indicates $\Phi\sim\uppi$.

\wham{Notation:}
For a  $d$-dimensional random vector $X$ and $p\ge 1$,
the $L_p$ norm is denoted
$\| X \|_p = ( \Expect[\| X \|^p])^{1/p}$.
Constants $c, C$ are positive, independent of the iteration indices and of the law of $\theta_0$, and may change from line to line;  they may depend on the model (the objective, the gain function $b$, and the law of the exploration sequence) and on $\alpha_0$, $\rho$, $\mu$.    A subscript, as in $C_{\eb}$, indicates possible dependence on $\eb$;  otherwise constants are uniform over $0<\eb\le\ebar$,  with $\ebar$ fixed after the assumptions.
The dependence of bounds on the initial condition is expressed through
\begin{equation}
\iota_p \eqdef 1 + \| \theta_0 - \theta^*\|_p \,, \qquad  \iota \eqdef \iota_8 \,.
\label{e:iota}
\end{equation}

\subsection{Assumptions}
\label{s:assumptions}

 The following  assumptions are in place throughout:

\wham{(A1)}
The step-size sequence is \eqref{e:stepsize},  with $\rho \in (0,1)$ and $\alpha_0\in(0,1]$,  so that $\{\alpha_n\}$ is nonincreasing with $\alpha_1=\alpha_0$.    Denote $\SAtime_n = \sum_{k=1}^n \alpha_k$, with $\SAtime_0=0$.
\textit{Constant step-size} refers to the choice $\alpha_n \equiv \alpha \in (0, \alpha_0]$,  which is adopted only where flagged.

\wham{(A2)}
$\Obj \colon\Re^d \to \Re$ is twice continuously differentiable,  with first and second derivatives globally Lipschitz continuous, and
there is $\delta>0$ such that  $\|\nabla \Obj (\theta)\|  \ge \delta \| \theta\| $ and $\Obj(\theta)\ge\delta\|\theta\|$ for $\|\theta\| \ge \delta^{-1}$.    Moreover,  $\Obj(\theta)\ge0$ for all $\theta$.

Since $\Obj$ is continuous and coercive,  it attains its minimum;   a global minimizer is denoted $\theta^\opt$.

\wham{(A3)}  The exploration sequence is $\qsaprobe_n=\qsaprobe(\Phi_n)$,  in which $\bfPhi$ is a uniformly ergodic Markov chain on a compact metric space $\state$,  with transition kernel $P$ and unique invariant measure $\uppi$,  and $\qsaprobe\colon\state\to\Re^d$ is continuous.     Under $\uppi$ the probes have zero mean and positive definite covariance,
\[
\Expect_\uppi[\qsaprobe(\Phi)]=0\,,
\qquad
\Sigmaqsa\eqdef\Expect_\uppi[\qsaprobe(\Phi)\qsaprobe(\Phi)^\transpose]>0\,,
\]
and third moments vanish:   with $\Phi_0\sim\uppi$,
\begin{equation}
\Expect\bigl[\qsaprobe^i(\Phi_k)\,\qsaprobe^j(\Phi_k)\,\qsaprobe^l(\Phi_0)\bigr]=0\,,\qquad k\ge0\,,
\label{e:third}
\end{equation}
for all $1\le i,j,l\le d$.     The initial condition $(\theta_0,\Phi_0)$ is a random vector with $\Expect[\|\theta_0\|^p]<\infty$ for every $p\ge1$,  and the conditional law of $\Phi_{n+1}$ given $\clF_n\eqdef\sigma(\theta_0,\Phi_0,\dots,\Phi_n)$ is $P(\Phi_n,\,\cdot\,)$.

\wham{(A4)}  The gradient flow ODE $\ddt \odestate_t = - \nabla \Obj(\odestate_t)$ is globally exponentially asymptotically stable, with $\theta^\opt \in\Re^d$ its unique stationary point.
Moreover, $\nabla^2 \Obj\, (\theta^\opt) >0$   (positive definite).

\wham{(A5)}  The exploration gain is $\upepsilon(\theta) = \eb\, b(\theta)$,  in which $\eb>0$ is a constant and  $b\colon\Re^d\to[1,\infty)$ is twice continuously differentiable,  and for constants $0< c_b \le C_b$:

\whamrm{(i)}  \textit{(growth)}  \  $c_b (1+\|\theta\|) \le b(\theta) \le C_b( 1 + \|\theta\|)$  for all $\theta$;

\whamrm{(ii)}  \textit{(smoothness)}  \  $\|\nabla b\,(\theta)\| \le C_b$  and  $\|\nabla^2 b\,(\theta)\| \le C_b / b(\theta)$  for all $\theta$.

\whamrm{(iii)}  \textit{(flatness;   imposed only where stated)}  \  $b(\theta) = 1$ on an open set $\clR\subset\Re^d$ that contains $\theta^\opt$.

\medskip

\wham{Exploration sequences:}
Two matrices describe the exploration sequence.     The first is $\Sigmaqsa$,  the covariance of a single probe.     The second is its \textit{asymptotic covariance},
\begin{equation}
\Sxi\eqdef\lim_{L\to\infty}\frac1L\Cov\Bigl(\sum_{k=1}^L\qsaprobe_k\Bigr)\,,
\label{e:Sxi}
\end{equation}
defined as in \eqref{e:SigmaPRintro},  with $\Phi_0\sim\uppi$.     The two are related through the \new{cross covariances}
\begin{equation}
R(k)\eqdef\Expect_\uppi\bigl[\qsaprobe(\Phi_k)\qsaprobe(\Phi_0)^\transpose\bigr]\,,
\qquad
R_+\eqdef\sum_{k=1}^\infty R(k)\,,
\label{e:lagcov}
\end{equation}
in which the subscript indicates $\Phi_0\sim\uppi$.     Uniform ergodicity implies $\|R(k)\|\le C\varrho^k$ for some $\varrho<1$,  so that $R_+$ is well defined,  and
\begin{equation}
\Sxi=\Sigmaqsa+R_++R_+^\transpose\,.
\label{e:SxiR}
\end{equation}
The matrix $R_+$ measures the memory of the exploration sequence.

Three examples are constructed from an i.i.d.\ sequence $\bfmW \eqdef \{ W_n: n \geq -1 \}$ of zero-mean random vectors,  the \textit{innovations},  evolving on a compact subset of $\Re^d$,  with vanishing third moments and covariance $\Sigma_W>0$,  and independent of $\theta_0$.     For $n\geq1$,

\rev{\begin{subequations}
\begin{align}
\textit{i.i.d.:}&& \qsaprobe_n &= W_n\,,
\label{e:iid}
\\
\textit{zig-zag:}&& \qsaprobe_n &= \zsigma\,[W_n-W_{n-1}]\,,
\label{e:zz}
\\
\textit{antithetic:}&& \qsaprobe_n &= \begin{cases} W_n & n \text{ even,}\\ -\qsaprobe_{n-1} & n \text{ odd,}\end{cases}
\label{e:anti}
\end{align}
with $\zsigma>0$ a constant in \eqref{e:zz},  and with $W_n$ and $-W_n$ equal in law in \eqref{e:anti}.
\label{e:explore}
\end{subequations}}

\whamrm{(i)}   \textit{I.i.d.\ exploration} \rev{\eqref{e:iid}} has no memory:   $R_+=0$ and $\Sxi=\Sigmaqsa=\Sigma_W$.

\whamrm{(ii)}   \textit{Zig-zag exploration} \rev{\eqref{e:zz}}:   $\Sigmaqsa=2\zsigma^2\Sigma_W$,  $R_+=R(1)=-\tfrac12\Sigmaqsa$,  and $\Sxi=0$.

\whamrm{(iii)}   \textit{Antithetic exploration} \rev{\eqref{e:anti}}:   \rev{the probes are generated in pairs $(W_n,-W_n)$,  so that} $\Sigmaqsa=\Sigma_W$,  and again $R_+=R(1)=-\tfrac12\Sigmaqsa$ and $\Sxi=0$.

\noindent
The first two satisfy (A3),  with $\Phi_n=W_n$ and $\Phi_n=(W_{n-1};W_n)$,  respectively.
\rev{Antithetic exploration is periodic,  so that it is not covered by (A3) as stated;   the conclusions of \Cref{t:1SPSAconv}\new{,  of part (i) of \Cref{t:twoterms} and the bound \eqref{e:Oopsgeneral}} hold for this example also\new{,  by} \Cref{t:antithetic}.}
With binary innovations,  zig-zag exploration gives $\qsaprobe_n=0$ with probability one-half,  so that half of the observations are not used.     Antithetic exploration avoids this:   the probes are never zero when the innovations are never zero,  and two successive observations are made at $\theta_{n-1}+\epsy_{n-1}\qsaprobe_n$ and $\theta_n-\epsy_n\qsaprobe_n$,  as in 2SPSA.

(A4) implies that $\theta^\opt$ is unique and that $\odestate_t \to \theta^\opt$ as $t \to \infty$.
The vanishing third moments are what make the exploration bias of order $\eb^2$ rather than $\eb$  (\Cref{t:Lip_qSGD}).

\whamb
\textit{On (A1).}
The restriction $\rho>1/2$,  standard in asymptotic theory  \cite{borchedevkonmey25},  is not imposed:  stability, moment bounds and mean-square error bounds hold for every $\rho\in(0,1)$,   following \cite{laumey24a}.

\whamb
\textit{On (A4).}
Subject to (A2),   assumption (A4) holds \textit{if and only if}  $\theta^\opt$ is the unique stationary point of $\Obj$ and $\nabla^2\Obj\,(\theta^\opt)>0$  (\Cref{t:A4equiv}).
In particular,   \textit{convexity of $\Obj$ is not required}:  the objective used in the experiments of \Cref{s:SPSA_exp} is non-convex and satisfies (A4).

\whamb
\textit{On (A5).}
The assumption implies that $f$ is Lipschitz in $\theta$ with constant $O(1/\eb)$,  which is the basis of all stability theory in this paper.
The quadratic gain of  \cite{laumey25b},
\begin{equation}
\upepsilon(\theta)
=
 \eb\sqrt{1+ \| \theta - \theta^\ctr\|^2 / \upsigma_p^2 }\,,
\label{e:upepsy2}
\end{equation}
in which $\theta^\ctr$ is an a-priori estimate of $\theta^\opt$ and $\upsigma_p$ quantifies uncertainty,  satisfies (A5).

\wham{The range of $\eb$:}
Several steps in the proofs require $\eb$ to be small, with thresholds that depend only on the model. We fix $\ebar\in(0,1]$ no larger than any of these finitely many thresholds, and every result below assumes $0<\eb\le\ebar$.

\subsection{Regularity of the update}
\label{s:regularity}

When convenient, we write $\upepsilon_\theta$ instead of $\upepsilon(\theta)$ to save space.
The first result collects the consequences of (A2), (A3) and (A5):   the update function of 1SPSA is uniformly Lipschitz,  it decomposes into a dominant zero-mean term and a well-behaved remainder,  and the mean vector field is an $O(\eb^2)$ perturbation of the scaled gradient.

\begin{proposition}[Regularity of the 1SPSA update]
\label[proposition]{t:Lip_qSGD}
Suppose that (A2),  (A3) and (A5) hold,  with $0<\eb\le 1$.
Then there is a constant $C$,  independent of $\eb$,  such that:

\whamrm{(i)}   \textup{(Lipschitz bounds)}
$f$ is uniformly Lipschitz continuous:
\begin{equation}
\begin{gathered}
\|f(\theta',\phi) - f(\theta,\phi)   \|  \le \frac{C}{\eb}  \|\theta' - \theta \| \,,
\\
\| f(\theta,\phi)\| \le \frac{C}{\eb} ( 1 + \|\theta\|)
\end{gathered}
\label{e:fLip}
\end{equation}
for all $\theta,\theta'\in\Re^d$ and $\phi\in\state$.

\whamrm{(ii)}  \textup{(decomposition)}   With $\xi = \qsaprobe(\phi)$,
\begin{equation}
\begin{gathered}
f(\theta,\phi) = - \frac{ \Obj(\theta)}{\upepsilon_\theta} \, \xi    + f_1(\theta,\phi)\,,
\\
f_1(\theta,\phi) = - \xi \xi^\transpose \!\! \int_0^1 \!\! \nabla\Obj\bigl(\theta + t \upepsilon_\theta \xi\bigr) dt
\end{gathered}
\label{e:f_decomp}
\end{equation}
in which the first term is the \emph{dominant disturbance},  $\|f_1(\theta,\phi)\| \le C(1+\|\theta\|)$,  and $f_1$ is Lipschitz in $\theta$ with constant $C$,  uniformly in $\phi$ and $\eb$.

\whamrm{(iii)}  \textup{(mean flow)}  The mean vector field satisfies
\begin{equation}
\barf(\theta)  =    -      \Sigmaqsa   \nabla   \Obj\, (\theta )   +  \Deltabarf(\theta)\,,
\qquad
\| \Deltabarf(\theta)\| \le C \min \{  \upepsilon_\theta  ,  \upepsilon_\theta^2 \}\,,
\label{e:meanflow_fTaylor}
\end{equation}
and $\Deltabarf$ is uniformly Lipschitz,  with $\|\partial_\theta \Deltabarf(\theta)\| \le C \upepsilon_\theta$ for all $\theta$.

\whamrm{(iv)}  \textup{(Taylor expansion)}   The Jacobian  $\partial_\theta f_1(\theta,\phi)$ is bounded and Lipschitz in $\theta$,  uniformly in $\phi$ and $\eb$;   the Jacobian of the dominant disturbance is bounded by $C/\eb$ and Lipschitz with constant $C/\eb$.     For all $\theta\in\Re^d$ and $\phi\in\state$,  with $\qsaprobe=\qsaprobe(\phi)$,
\begin{equation}
\begin{aligned}
f(\theta,\phi)  =
 &
 -  \frac{1}{ \upepsilon_\theta}      \qsaprobe\,\Obj(\theta)  -      \qsaprobe \qsaprobe^\transpose   \nabla   \Obj\, (\theta )
\\
&
\, - \half \upepsilon_\theta    \qsaprobe \qsaprobe^\transpose   \nabla^2   \Obj\, (\theta )   \qsaprobe   +  \Deltaf(\theta,\qsaprobe)\,,
\end{aligned}
\label{e:f_Taylor}
\end{equation}
and the error terms in \eqref{e:f_Taylor} and \eqref{e:meanflow_fTaylor} satisfy
\begin{equation}
  \| \Deltabarf(\theta)\| \le  \max_{\phi\in\state}   \| \Deltaf(\theta,\qsaprobe(\phi))\|
   \le \bdd{t:Lip_qSGD} \! \min \{  \upepsilon_\theta  ,  \upepsilon_\theta^2 \}
\label{e:barbf_bdds}
\end{equation}
for a constant  $\bdd{t:Lip_qSGD}$ independent of $\eb$.
\end{proposition}

The representation \eqref{e:meanflow_fTaylor} justifies the interpretation of 1SPSA as a noisy  gradient descent.
The dominant disturbance $-\xi\,\Obj(\theta)/\upepsilon(\theta)$ has zero mean,  and its standard deviation is of order $\Obj(\theta)/\upepsilon(\theta)$.     In general it does not vanish as $\theta_n$ approaches the minimizer:   it is of order $\Obj(\theta^\opt)/\eb$ there.

\begin{lemma}[Root of the mean vector field]
\label[lemma]{t:A*}
Assume (A2)--(A5),  with $0<\eb\le\ebar$.   Then $\barf$ has a unique root $\theta^*$,  satisfying
\begin{equation}
\barf(\theta^*) = 0 \,, \qquad   d_* \eqdef \| \theta^* - \theta^\opt\| \le C \eb^2.
\label{e:root}
\end{equation}
The matrix  $A^* \eqdef \partial_\theta \barf\,(\theta^*)$ is Hurwitz, with
$A^* = -\Sigmaqsa \nabla^2\Obj\,(\theta^\opt) + O(\eb)$,  and  $G^* \eqdef -[A^*]^{-1}$ satisfies $\|G^*\|\le C$.
The remainder   $q(x) \eqdef \barf(\theta^*+x) - A^* x$  satisfies
\begin{equation}
\| q(x) \| \le C\|x\|^2\,, \qquad  \|q(x) - q(y)\| \le C ( \|x\| + \|y\| ) \| x- y\|.
\label{e:qbounds}
\end{equation}
The mean flow  is exponentially asymptotically stable,  with  Lyapunov function
$V_1(\theta) = \Obj(\theta) - \Obj(\theta^*) - \nabla\Obj\,(\theta^*)^\transpose (\theta-\theta^*)$
satisfying  $\nabla V_1(\theta)^\transpose \barf(\theta) \le - c V_1(\theta)$ for all $\theta$   (\Cref{t:pr-lyap}).
\end{lemma}

The proof is based on a contraction argument.
The following notation is used for quantities evaluated at the root:
\begin{equation}
\Obj_*\eqdef\Obj(\theta^*)\,,\quad b_*\eqdef b(\theta^*)\,,\quad \upepsilon_*\eqdef\eb\,b_*\,,\quad H\eqdef\nabla^2\Obj\,(\theta^*)\,.
\label{e:starnotation}
\end{equation}

\section{Main Results}
\label{s:main}

Assumptions (A1)--(A5) are in force throughout this section, with $0<\eb\le\ebar$.

\subsection{Stabilization}
\label{s:stability}

The first result establishes ultimate boundedness,  which holds without assuming asymptotic stability of the gradient flow,  together with convergence and moment bounds.   The proof is contained in  \Cref{s:AppMoments}.

\begin{figure*}[t]
\centering
\includegraphics{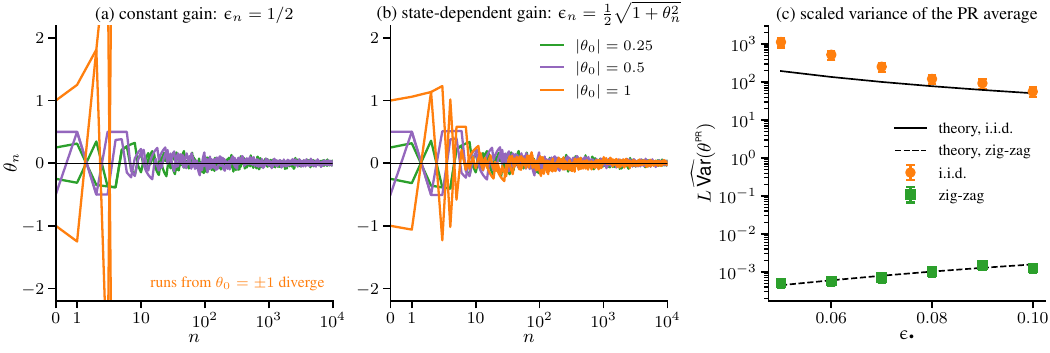}
\caption{Stabilization and acceleration.   (a), (b):  1SPSA for $\Obj(\theta)=\theta^2$ with $\alpha_n = \min\{1/2,n^{-0.6}\}$ and $\eb=1/2$,  from the same six initial conditions and with the same exploration sequences.   With a constant exploration gain the runs from $\theta_0=\pm1$ diverge  (\Cref{t:diverge});   with the state-dependent gain every run converges  (\Cref{t:1SPSAconv}).   (c):  scaled variance $L\,\widehat\Var(\thetaPR)$ of the Polyak--Ruppert average for the non-convex objective of \Cref{s:SPSA_exp},  from $100$ independent runs,  with two-standard-error bars,  and the theoretical value  (lines):   of order $\eb^{-2}$ for i.i.d.\ exploration and $\eb^{2}$ for zig-zag exploration  (\Cref{t:twoterms}).}
\label{fig:quad}
\end{figure*}
\begin{theorem}[Stabilization]
\label[theorem]{t:1SPSAconv}
Suppose (A1)--(A3) and (A5) hold,  with  $0<\eb\le\ebar$.   Then:
\begin{romannum}
\item   \textup{(ultimate boundedness; (A4) not required)}
For each $p\ge1$ there is $\clB_p<\infty$,  depending only on $p$ and the model,  with
$\limsup_{n\to\infty} \|\theta_n\|_p \le \clB_p$.
Moreover there is a deterministic constant  $B_\tTheta<\infty$,  depending only on the model,  such that  for any initial condition $\theta_0\in\Re^d$,
\begin{equation}
\limsup_{n \to \infty}\| \theta_n\|\leq B_\tTheta  \qquad \textit{with probability one.}
\label{e:UltBdd}
\end{equation}

\item  \textup{(convergence and moments)}   If in addition (A4) holds,  then the root $\theta^*$ of  \Cref{t:A*} is the limit of the algorithm:   $\theta_n\to\theta^*$ almost surely and in mean square,  and for $p\in\{1,2,4\}$ and all $n\ge0$,
\begin{equation}
\| \theta_n - \theta^* \|_{2p}  \le C_{\eb}\, \iota_{2p} \sqrt{\alpha_n}
\label{e:mom}
\end{equation}
with $\iota_{2p}$ defined in \eqref{e:iota}.

\item  \textup{(exploration bias)}   If in addition (A4) holds,  then  $\| \barf(\theta^\opt)\| = O(\eb^2)$ and
$\| \theta^* - \theta^\opt \| =  O(\eb^2)$,  and the order bound is sharp.
\end{romannum}
\end{theorem}

The bound \eqref{e:mom} is the standard rate for SA with Markovian noise;  for the range $\rho\in(0,1)$ compare  \cite[Thm.~2.2]{laumey24a},  which however leaves the dependence of its constants on $\theta_0$ unspecified.    Part (i) answers the stability question raised by  \Cref{t:diverge}:   the growth of the exploration gain built into (A5)(i) is precisely what tames the quadratic growth of the dominant disturbance.

\subsection{Covariance and bias}
\label{s:twoterms}

This section identifies the two quantities that determine the error of the estimates once the transient has passed:   the asymptotic covariance $\SigmaPR$ and the asymptotic bias $\abias$.     Both are governed by the dominant disturbance,  and by two matrices that describe the exploration sequence:   its asymptotic covariance $\Sxi$,  and its memory $R_+$,  defined in \eqref{e:Sxi} and \eqref{e:lagcov}.

\wham{Asymptotic covariance:}
For integers $0\le m<n$ and $L \eqdef n-m$,  the  \textit{Polyak--Ruppert (PR) average}  over the window $[m,n)$ is
\begin{equation}
\thetaPR_{m,n} \eqdef \frac1L \sum_{k=m}^{n-1}\theta_k\,.
\label{e:PRwindow}
\end{equation}
Throughout,  $0\le m\le \mu n$ for some $\mu\in[0,1)$,  so that a transient of length proportional to the run may be discarded,  as in the experiments of \Cref{s:SPSA_exp}.
The covariance $\SigmaPR=G^*\Sigma_{\Delta^*}G^{*\transpose}$ in \eqref{e:SigmaPRintro} is determined by the disturbance at the root,  $\Delta^*_k = f(\theta^*,\Phi_k)$.     By \eqref{e:f_decomp} and the notation \eqref{e:starnotation},
\begin{equation}
 \Delta^*_k=-\frac{\Obj_*}{\upepsilon_*}\,\qsaprobe_k+R^*_k\,,
 \qquad
 \|R^*_k\|\le C\eb\,,
 \label{e:root-noise}
\end{equation}
with $R^*_k= f_1(\theta^*, \Phi_k)$.    The first term is the dominant disturbance.     Its asymptotic covariance is $(\Obj_*/\upepsilon_*)^2\,\Sxi$,  which is of order $1/\eb^2$ unless $\Sxi=0$.

\wham{Asymptotic bias:}
The bias theory of \cite{laukonmey25a} is expressed through Poisson's equation for the chain $\bfPhi$.     For each $\theta$,  the function $\haf_\theta=\sum_{k\ge0}P^k[f(\theta,\cdot)-\barf(\theta)]$ solves $\haf_\theta-P\haf_\theta=f(\theta,\cdot)-\barf(\theta)$.     Write $\haf(\theta,\phi)=\haf_\theta(\phi)$,  and
\begin{equation}
\barOops^*  \eqdef - \Expect_\uppi\bigl[  \partial_\theta \haf\,(\theta^*,\Phi_{1})\, f(\theta^*,\Phi_{0})\bigr]\,.
\label{e:barOopsDef}
\end{equation}
This vector is zero for i.i.d.\ exploration,  since then $\haf_\theta=f(\theta,\cdot)-\barf(\theta)$,  $\Phi_1$ is independent of $\Phi_0$,  and $\barf(\theta^*)=0$:   it is created by the memory of the exploration sequence.
It is shown in \cite{laukonmey25a} that the constant step-size algorithm satisfies $\lim_{n\to\infty}\Expect[\barf(\theta_n)]=\alpha\barOops^*+O(\alpha^2)$,  and this is the starting point for part \new{(ii)} of the following theorem.

\begin{theorem}[Covariance and bias]
\label[theorem]{t:twoterms}
Suppose (A1)--(A5) hold,  with $0<\eb\le\ebar$.    There is $C$,  independent of $\eb$,  such that:
\begin{romannum}
\item  \textup{(asymptotic covariance)}
\begin{equation}
\Bigl\|\SigmaPR-\frac{\Obj_*^2}{\upepsilon_*^2}\,G^*\Sxi\, G^{*\transpose}\Bigr\|\le C\bigl(\Obj_*\|\Sxi\|^{1/2}+\eb^2\bigr).
\label{e:SigmaPRgeneral}
\end{equation}
\item  \textup{(asymptotic bias)}   There is $\bar\alpha(\eb)>0$ such that for the constant step-size algorithm with $\alpha \le \bar\alpha(\eb)$ the limit $\bar\theta_\alpha\eqdef\lim_{n\to\infty}\Expect[\theta_n]$ exists.     \rev{The asymptotic bias \eqref{e:asymbiasdef} exists,  and is the sum of two terms,
\begin{equation}
\abias=\lim_{\alpha\downarrow0}\frac1\alpha\bigl(\bar\theta_\alpha-\theta^*\bigr)=-G^*\barOops^*+\bcurv\,,
\label{e:TargetBiasConst-gen}
\end{equation}
in which the second is the \new{\textit{curvature term}},
\begin{equation}
\bcurv\eqdef\half\,G^*\sum_{i,j=1}^d Z_{ij}\,\frac{\partial^2\barf}{\partial\theta_i\partial\theta_j}\,(\theta^*)\,,
\label{e:curv}
\end{equation}
with $Z\ge0$ the solution of the Lyapunov equation $A^*Z+ZA^{*\transpose}+\Sigma_{\Delta^*}=0$.     Moreover,  $\|\bcurv\|\le C\|\SigmaPR\|$,  \new{and
\begin{equation}
\Bigl\|\barOops^*-\frac{\Obj_*^2}{\upepsilon_*^3}\,R_+\nabla\upepsilon\,(\theta^*)\Bigr\|\le C .
\label{e:Oopsgeneral}
\end{equation}}}
\end{romannum}
\end{theorem}

The proof is contained in \Cref{s:AppGeneral}.

Part (i) states that $\SigmaPR$ is determined by the asymptotic covariance of the dominant disturbance,  up to a small error.     \rev{Part \new{(ii)} expresses the asymptotic bias as the sum of a \textit{memory term} $-G^*\barOops^*$ and the curvature term \eqref{e:curv}.     The matrix $\alpha Z$ is the covariance of the estimates in steady state,  to leading order in $\alpha$,  and the curvature term is the bias created when these fluctuations pass through the nonlinear mean vector field $\barf$.}

\wham{The tradeoff:}
The identity \eqref{e:SxiR} ties the two matrices that appear in \Cref{t:twoterms}:   if the asymptotic covariance $\Sxi$ is zero,  then the memory $R_+$ is not.

\begin{corollary}[No free lunch]
\label[corollary]{t:tradeoff}
Suppose that $\Sxi=0$.    Then $\|\SigmaPR\|\le C\eb^2$,  and
\begin{equation}
\|\barOops^*\|\ \ge\ \lambda_{\min}(\Sigmaqsa)\,\frac{\Obj_*^2}{2\,\eb^2\,b_*^3}\,\|\nabla b\,(\theta^*)\| - C\,,
\label{e:tradeoff}
\end{equation}
with $\lambda_{\min}(\Sigmaqsa)>0$ the smallest eigenvalue of $\Sigmaqsa$.
\end{corollary}

\begin{proof}
The bound on $\SigmaPR$ is \eqref{e:SigmaPRgeneral}.     If $\Sxi=0$ then $R_++R_+^\transpose=-\Sigmaqsa$ by \eqref{e:SxiR},  so that $v^\transpose R_+v=-\half v^\transpose\Sigmaqsa v$ for every $v\in\Re^d$.     Apply this with $v=\nabla b\,(\theta^*)$,  using $\nabla\upepsilon=\eb\nabla b$ and $\upepsilon_*=\eb b_*$ in \eqref{e:Oopsgeneral}:
\[
\Bigl|v^\transpose\barOops^*+\frac{\Obj_*^2}{2\,\eb^2\,b_*^3}\,v^\transpose\Sigmaqsa v\Bigr|\le C\|v\|\,.
\]
The bound \eqref{e:tradeoff} follows from $v^\transpose\Sigmaqsa v\ge\lambda_{\min}(\Sigmaqsa)\|v\|^2$ and $|v^\transpose\barOops^*|\le\|v\|\,\|\barOops^*\|$.
\end{proof}

\wham{Examples:}
\Cref{tab:orders} summarizes the conclusions for the exploration sequences of \Cref{s:assumptions}.

\whamrm{(i)}  \textit{I.i.d.\ exploration.}   Here $\Sxi=\Sigmaqsa$ and $R_+=0$.     By \eqref{e:SigmaPRgeneral},  $\SigmaPR=(\Obj_*/\upepsilon_*)^2G^*\Sigmaqsa G^{*\transpose}+O(1)$,  which gives \eqref{e:IID_var} when $\Obj(\theta^\opt)>0$.     There is no memory,  \new{implying} $\barOops^*=0$,  so \new{that} the asymptotic bias is the curvature term \rev{\eqref{e:curv}},  and it inherits the large covariance:   \rev{$\|\bcurv\|$ is of order $1/\eb^2$ in general  (\Cref{t:pr-bias}).}

\whamrm{(ii)}  \textit{Zig-zag exploration \rev{\eqref{e:zz}} and antithetic exploration \rev{\eqref{e:anti}}.}   Here $\Sxi=0$ and $R_+=-\half\Sigmaqsa$.     \Cref{t:tradeoff} gives $\|\SigmaPR\|\le C\eb^2$,  which is \eqref{e:ZZ_var},  and \eqref{e:Oopsgeneral} becomes the formula \eqref{e:OopsIntro} of the Introduction.     The curvature term \rev{\eqref{e:curv}} is now at most $C\eb^2$,  so that $\abias=-G^*\barOops^*+O(\eb^2)$.
In the scalar model $\Obj(\theta)=1+\theta^2/2$ with binary innovations and $b(\theta)=\sqrt{1+(\theta-1)^2}$,  simulations with zig-zag exploration and $\alpha=0.1\eb^2$ agree with the predicted bias $-\alpha G^*\barOops^*$ to within $4\%$  (\Cref{fig:bias}).

\begin{table}[t]
\centering
\caption{Order of the two error terms as functions of $\eb$.     Without the filter:   \Cref{t:twoterms} and \Cref{t:tradeoff}.     With the tamed washout filter of \Cref{s:tamedsec}:   \Cref{t:tamedthm}.}
\label{tab:orders}
\renewcommand{\arraystretch}{1.25}
\setlength{\tabcolsep}{4pt}
\begin{tabular}{@{}llcl@{}}
\hline
Exploration & Filter & $\|\SigmaPR\|$ & $\|\abias\|$ \\
\hline
i.i.d. & none & $\Obj_*^2\,\eb^{-2}$ & $\eb^{-2}$\ \ (curvature) \\
zig-zag,  antithetic & none & $\eb^{2}$ & $\Obj_*^2\|\nabla b\,(\theta^*)\|\,\eb^{-2}$\ \ (memory) \\
i.i.d. & tamed & $\eb^{2}$ & $\eb^{2}$ \\
\hline
\end{tabular}
\end{table}

In summary,  each of the two error terms is of order $1/\eb^2$ for one reason only:   the dominant disturbance.     Exploration with memory removes it from the covariance,  \new{but} not from the bias.     The bias in \eqref{e:tradeoff} can be removed through the design of the gain,  by making $b$ flat near $\theta^\opt$,  which requires prior knowledge of the location of $\theta^\opt$.     The next section takes the direct route:   a filter that removes the dominant disturbance itself.
\subsection{Finite-\texorpdfstring{$n$}{n} bounds for i.i.d.\ and zig-zag exploration}
\label{s:averaging}

The remainder of this section is restricted to i.i.d.\ and zig-zag exploration,  for which the formulas of \Cref{t:twoterms} are complemented by bounds for finite $n$,  for the PR average \eqref{e:PRwindow} over a window with $0\le m\le\mu n$.     The bounds are uniform over this range,  which includes the standard choice $m=0$.

\wham{Frozen disturbance and the Polyak--Ruppert covariance:}
The  disturbance frozen at the root,  its window average,  and its \new{cross covariances} are denoted
\begin{equation}
\begin{gathered}
\Delta^*_k \eqdef f(\theta^*,\Phi_k) \,,
\qquad
\bar\Delta^*_{m,n}\eqdef\frac1L\sum_{k=m}^{n-1}\Delta^*_{k+1}\,,
\\
C_j \eqdef \Expect\bigl[\Delta^*_k (\Delta^*_{k+j})^\transpose\bigr] .
\end{gathered}
\label{e:frozen}
\end{equation}
The sequence $\{\Delta^*_k\}$ is stationary with mean zero,  and $C_j = 0$ for $|j|\ge2$ in both exploration models,  since $\Delta^*_k$ is a function of $\Phi_k$.   Its asymptotic covariance,  the \textit{Polyak--Ruppert covariance}, and the windowed quantities are
\begin{equation}
\begin{gathered}
\Sigma_{\Delta^*} \eqdef C_0 + C_1 + C_1^\transpose\,,
\qquad
\SigmaPR \eqdef G^* \Sigma_{\Delta^*} G^{*\transpose} ,
\\
\SigmaPR_L \eqdef G^* \Cov( \bar\Delta^*_{m,n}) G^{*\transpose},
\qquad
\sigmaPR_L \eqdef \sqrt{ \trace \SigmaPR_L }\,.
\end{gathered}
\label{e:SigmaPRdefs}
\end{equation}
We obtain,  for either exploration model,
\begin{equation}
 L\,\SigmaPR_L=\SigmaPR-\frac1L\,G^*(C_1+C_1^\transpose)G^{*\transpose},
\label{e:frozen-cov}
\end{equation}
so that $L \SigmaPR_L\to\SigmaPR$ as $L\to\infty$,  and  $\sigmaPR_L = \| G^*\bar\Delta^*_{m,n}\|_2$.

The dependence of $\SigmaPR$ on $\eb$ is determined by the decomposition \eqref{e:root-noise} of $\Delta^*_k$,  in which $\Expect[R^*_k]=0$,  and $\upepsilon_*/\eb$ is bounded above and below as $\eb\downarrow0$,  by \eqref{e:root} and (A5)(i).

\begin{theorem}[Finite-$n$ bounds]
\label[theorem]{t:accel}
Let $0<\eb\le\ebar$,  $n\ge1$ and $0\le m\le\mu n$.     In parts \textup{(i)} and \textup{(ii)} the exploration model is either i.i.d.\ exploration or zig-zag exploration,  and the constants $C_{\eb}$ do not depend on the law of $\theta_0$.
\begin{romannum}
\item \textup{(bias and mean-square error)}
\begin{subequations}
\begin{align}
 \norm{\Expect[\thetaPR_{m,n}]-\theta^*}
   &\le C_{\eb}\,\iota^{2}\,\alpha_n, \label{e:bias}\\
 \Expect\bigl[\norm{\thetaPR_{m,n}-\theta^*}^2\bigr]
   &\le C_{\eb}\,\iota_4^{4}\,\bigl(n^{-1}+\alpha_n^2\bigr). \label{e:mse}
\end{align}
\label{e:pr-mse-bounds}
\end{subequations}

\item \textup{(asymptotic covariance)} If $1/3<\rho<1$,  then
\begin{equation}
\bigl\|L\,\Cov(\thetaPR_{m,n})-\SigmaPR\bigr\|\le C_{\eb}\,\iota^6\,n^{-\frac12\min\{1-\rho,\,3\rho-1\}} .
\label{e:covlimit}
\end{equation}

\item \textup{(i.i.d.\ exploration)}  Under i.i.d.\ exploration,  with $C$ independent of $\eb$,
\begin{equation}
 \Bigl\|\SigmaPR-\Bigl(\frac{\Obj_*}{\upepsilon_*}\Bigr)^2G^*\Sigma_WG^{*\transpose}\Bigr\|
   \le C\bigl(|\Obj_*|+\eb^2\bigr).
 \label{e:iid-leading}
\end{equation}
Consequently,  if $\Obj(\theta^\opt)\neq0$ then \eqref{e:IID_var} holds for all $\eb>0$ sufficiently small.

\item \textup{(zig-zag exploration)}  Under zig-zag exploration,  with $C$ independent of $\eb$,
\begin{equation}
 \begin{gathered}
 \Sigma_{\Delta^*}=\Expect[R^*_1(R^*_1)^\transpose]
   +\Expect\bigl[R^*_1(R^*_2)^\transpose+R^*_2(R^*_1)^\transpose\bigr],
 \\
 \trace\SigmaPR\le C\eb^2 .
 \end{gathered}
 \label{e:zz-limit}
\end{equation}
\end{romannum}
\end{theorem}

The proof is contained in \Cref{s:AppAveraging}.   Parts (ii)--(iv) are obtained from finite-$n$ versions:   \Cref{t:pr-cov} bounds $\|\Cov(\thetaPR_{m,n}) - L^{-1}\SigmaPR\|$ for every $\rho\in(0,1)$,  and \Cref{t:pr-scale} bounds the covariance of the window average of $\{\Delta^*_k\}$ for each $L$.
The law of $\theta_0$ enters only through $\iota$,  $\iota_4$.
In \eqref{e:mse} the term $n^{-1}$ is the order of the variance and $\alpha_n^2=n^{-2\rho}$ is the squared bias;   for $1/2\le\rho<1$ the mean-square error is $O_{\eb}(\iota_4^4/n)$,  and the exponent in \eqref{e:covlimit} is $(1-\rho)/2$.
Since $\|\theta^* - \theta^\opt\| \le C\eb^2$,  part (i) gives $\Expect[\norm{\thetaPR_{m,n}-\theta^{\opt}}^2]\to \|\theta^* - \theta^\opt\|^2\le C\eb^4$ as $n\to\infty$.

The mechanism behind (iv) is elementary.    For zig-zag exploration the probes telescope in the window sum,
\begin{equation}
 \sum_{k=m}^{n-1}\qsaprobe_{k+1}=\zsigma(W_n-W_m),
 \label{e:zz-telescope}
\end{equation}
so the dominant term $-(\Obj_*/\upepsilon_*)\qsaprobe_k$ in \eqref{e:root-noise} contributes only
$O(|\Obj_*|/(\eb L))$ to the window average of $\{\Delta^*_k\}$, and only the $O(\eb)$ remainder $R^*_k$
contributes to $\SigmaPR$.
For i.i.d.\ exploration there is no cancellation,  and  $G^*\Sigma_WG^{*\transpose}\ge cI$ in \eqref{e:iid-leading}.

The bound in (iv) cannot be improved in general,  and can be very conservative:   in the following example $\SigmaPR = 0$ for zig-zag exploration,
while in \Cref{t:pr-ternary} it is positive and of exact order $\eb^2$.

\begin{example}[Binary innovations: $\SigmaPR=0$]
\label[example]{t:pr-binary}
Let $d=1$, $\Obj(\theta)=\Obj_0+\theta^2/2$ with $\Obj_0>0$,
$b(\theta)=\sqrt{1+\theta^2}$, $W_k$ uniform on $\{-1,1\}$, and $\zsigma=1/\sqrt2$.
In both exploration models $\Sigmaqsa=1$ and $\barf(\theta)=-\theta$, so
$\theta^*=\theta^{\opt}=0$ and $G^*=1$. At the root
$\Delta^*_k=-(\Obj_0/\eb)\qsaprobe_k-(\eb/2)\qsaprobe_k^3$, with
$\qsaprobe_k^3=\qsaprobe_k$ in the i.i.d.\ case and $\qsaprobe_k^3=2\qsaprobe_k$
in the zig-zag case, where $\qsaprobe_k\in\{0,\pm\sqrt2\}$. Independence of the probes
in the first case and the telescoping identity \eqref{e:zz-telescope} in the second give
\begin{equation}
 \SigmaPR_{L,\mathrm{iid}}=\frac1L\Bigl(\frac{\Obj_0}{\eb}+\frac{\eb}{2}\Bigr)^2,
 \qquad
 \SigmaPR_{L,\mathrm{zz}}=\frac1{L^2}\Bigl(\frac{\Obj_0}{\eb}+\eb\Bigr)^2 .
 \label{e:binary-quadratic}
\end{equation}
For zig-zag exploration $\SigmaPR=0$, and $L\Cov(\thetaPR_{m,n})\to0$ as $n\to\infty$ when
$1/3<\rho<1$, by \Cref{t:pr-cov}~(iv).
\end{example}

\begin{example}[Ternary innovations: $\SigmaPR>0$]
\label[example]{t:pr-ternary}
Keep the setting of \Cref{t:pr-binary} but let $W_k$ be uniform on $\{-1,0,1\}$,
so that $\Sigmaqsa=2/3$, $\barf(\theta)=-2\theta/3$ and $G^*=3/2$. Then
\begin{equation}
 \SigmaPR_{L,\mathrm{iid}}=\frac{3}{2L}\Bigl(\frac{\Obj_0}{\eb}+\frac{\eb}{2}\Bigr)^2,
 \quad
 \SigmaPR_{L,\mathrm{zz}}=\frac{3\eb^2}{16L}
   +\frac{3}{2L^2}\Bigl(\frac{\Obj_0}{\eb}+\frac{3\eb}{4}\Bigr)^2 .
 \label{e:ternary-quadratic}
\end{equation}
For zig-zag exploration $\SigmaPR=3\eb^2/16>0$. As $\eb\downarrow0$ the limiting
covariances are of order $\eb^{-2}$ (i.i.d.) and $\eb^{2}$ (zig-zag).
\end{example}

\wham{Other statistics:}
Two corollaries translate   \Cref{t:accel}  into conclusions for the averaged vector field and the averaged gradient,
\[
\barfPR_{m,n} \eqdef \frac1L \sum_{k=m}^{n-1} \barf(\theta_k) \,,
\qquad
\nabobjPR_{m,n} \eqdef \frac1L\sum_{k=m}^{n-1}\nabla\Obj\,(\theta_k).
\]
The first is related to the PR average by
$\barfPR_{m,n} = A^*(\thetaPR_{m,n}-\theta^*) + \bar q_{m,n}$,
with  $\bar q_{m,n} = L^{-1}\sum_{k=m}^{n-1}q(\theta_k-\theta^*)$ the averaged remainder of  \eqref{e:qbounds}   (\Cref{t:pr-window}).
The first corollary recovers,  with a rate,  the asymptotic statements previously obtained from  \cite[Thms.~4--5]{borchedevkonmey25}.    Proofs are in  \Cref{s:AppAveraging}.

\begin{corollary}[Asymptotic covariance of the averaged vector field]
\label[corollary]{t:Asympt_target}
If $1/3<\rho<1$,  then
\begin{romannum}
\item $\displaystyle \lim_{n \to \infty } L \Cov\big(\thetaPR_{m,n} \big)   =  \SigmaPR = G^*\Sigma_{\Delta^*}G^{*\transpose}$;
\item $\displaystyle \lim_{n \to \infty } L \Cov\big(\barfPR_{m,n}\big) = \Sigma_{\Delta^*}$.
\end{romannum}
\end{corollary}

\begin{corollary}[Averaged gradient]
\label[corollary]{t:gradavg}
For all $n\ge1$ and $0\le m\le\mu n$,
\[
\nabobjPR_{m,n} = \nabla\Obj\,(\theta^*) + \nabla^2\Obj\,(\theta^*)\,\bigl( \thetaPR_{m,n}-\theta^*\bigr)  + \clE_{m,n}
\]
with $\|\clE_{m,n}\|_2 \le C_{\eb} \iota_4^2\, \alpha_n$.   Consequently,  for $1/2<\rho<1$,
\[
\lim_{n\to\infty} L \Cov\bigl( \nabobjPR_{m,n}\bigr)
= \nabla^2\Obj\,(\theta^*)\, \SigmaPR\, \nabla^2\Obj\,(\theta^*) .
\]
\end{corollary}

A computable expression for the covariance of the linear approximation to $\thetaPR_{m,n}$ used in the proofs is given in \Cref{r:proxy},  at the end of \Cref{s:AppAveraging}.

\subsection{The memory term for zig-zag exploration,  and design of the gain}
\label{s:bias}

The acceleration obtained from zig-zag exploration makes the bias of the algorithm the dominant source of error.
The following theorem collects what is known about the vector $\barOops^*$ in \eqref{e:barOopsDef} for the two exploration models,  including the case of vanishing step-size.     It may also be expressed
\[
\barOops^*  =   \Expect_\uppi\bigl[  \partial_\theta \uppsi\,(\theta^*,\Phi_{n+1})\, f(\theta^*,\Phi_{n+1})\bigr]\,,\qquad \uppsi = f - \haf\,,
\]
which is the form used in \cite{laukonmey25a}  (see \Cref{s:AppPoisson};  the equality of the two forms follows on differentiating Poisson's equation in $\theta$ and using $\barf(\theta^*)=0$).
The proof of the following theorem is contained in  \Cref{s:AppBias}.

\begin{theorem}[Memory term for i.i.d.\ and zig-zag exploration]
\label[theorem]{t:bias}
Suppose (A1)--(A4) and (A5)(i)--(ii) hold,  with $0<\eb\le\ebar$.
\begin{romannum}
\item  \textup{(i.i.d.)}  Under i.i.d.\ exploration,   $\barOops^*=0$,  and for the constant step-size algorithm,
$\lim_{n\to\infty} \Expect[ \barf(\theta_n) ] = 0$.

\item  \textup{(zig-zag)}   Under zig-zag exploration,
\begin{equation}
\barOops^*  =   - \frac{\Obj_*^2 }{ 2 \eb^2\,  b_*^3 } \, \Sigmaqsa \nabla b\, (\theta^*)   +  \clE_{\Oops}\,,
\qquad    \| \clE_{\Oops}\| \le C
\label{e:barOopsZZ}
\end{equation}
with $C$ independent of $\eb\in(0,\ebar]$.
For the constant step-size algorithm with  $\alpha \le \bar\alpha(\eb)$,
\begin{equation}
\lim_{n\to\infty} \Expect[ \barf(\theta_n) ]  =   \alpha\, \barOops^*   + O(\alpha^2) .
\label{e:TargetBiasConst}
\end{equation}

\item  \textup{(flat gain)}   If in addition (A5)(iii) holds,  then  $\nabla b\,(\theta^*)=0$ for $\eb$ small,  so  $\|\barOops^*\|\le C$  uniformly in $\eb$,  and the limit in \eqref{e:TargetBiasConst} is $O(\alpha)$ with a coefficient bounded uniformly in $\eb$,  for $\alpha\le\bar\alpha(\eb)$,  with $\bar\alpha(\eb)$ reduced if necessary so that the $O(\alpha^2)$ term is at most $\alpha$.

\item  \textup{(vanishing step-size)}   With $\rho\in(0,2/3)$,
\[
\lim_{n\to\infty}  \frac{1}{\alpha_{n}}\,\Expect\Bigl[ \frac1n\sum_{k=0}^{n-1}\barf(\theta_k) \Bigr]  =  \frac{1}{1-\rho}\,\barOops^* .
\]
\end{romannum}
\end{theorem}

Part (ii) exposes the role of the design function $b$:  the dominant term of the asymptotic bias is proportional to $\Obj_*^2\nabla b\,(\theta^*)$,  with a coefficient of order  $1/\eb^2$,  so it vanishes if $\nabla b\,(\theta^*)=0$ or $\Obj_*=0$.
This is why flatness of $b$ near the optimizer is imposed in  (A5)(iii):   it removes the $\alpha/\eb^2$ term entirely.
\begin{revblock}
The washout filter \eqref{e:washout} aims at the second condition:   it is designed to replace $\Obj(\theta_n)$ by $\Obj(\theta_n)-\Obj(\theta^*)$ in the 1SPSA recursion.
The tamed washout filter of \Cref{s:tamedsec} achieves this without flatness:   for every gain satisfying (A5),  the vector that takes the place of $\barOops^*$ is bounded uniformly in $\eb$  (\Cref{t:tamed-gen}).
\end{revblock}
Parts (i) and (ii) for constant step-size follow from  \cite[Thm.~2.1, Cor.~2.4]{laukonmey25a} once its assumptions are verified for 1SPSA;   part (iv) follows from  \cite[Thm.~2.2(iv)]{laumey24a};    the computation \eqref{e:barOopsZZ} is new.

\begin{remark}[Parameter bias]
\label{r:parameterbias}
Let $\varpi$ denote the stationary law of the constant step-size algorithm.   Writing $\barf(\theta)=A^*(\theta-\theta^*)+q(\theta-\theta^*)$ in \eqref{e:TargetBiasConst} gives
$\Expect_\varpi[\theta] - \theta^* = - \alpha\, G^* \barOops^* + G^*\Expect_\varpi[q(\theta-\theta^*)] + O(\alpha^2)$.
\begin{revblock}
The first term is the memory term of \Cref{t:twoterms}~\new{(ii)}.    The second,  divided by $\alpha$,  converges as $\alpha\downarrow0$ to the curvature term $\bcurv$ defined in \eqref{e:curv}.
For i.i.d.\ exploration the curvature term is the entire asymptotic bias (\Cref{t:pr-bias}(iii)),  and it vanishes when $\barf$ is linear.
For zig-zag exploration,  $\|\bcurv\|\le C\|\SigmaPR\|\le C\eb^2$ by \Cref{t:twoterms}~\new{(ii)} and \Cref{t:tradeoff},  while $\|G^*\barOops^*\|$ is of order $1/\eb^2$ when $\Obj_*\nabla b(\theta^*)\ne0$,  by \eqref{e:barOopsZZ}:   the curvature term is smaller than the memory term by a factor of order $\eb^4$.

A bound is also available for fixed $\alpha$.
\end{revblock}
For zig-zag exploration,   $\|q(x)\|\le C\|x\|^2$ and \Cref{t:pr-uniform} with $\rho=0$ give,  for $\alpha\le c_0\eb^2$,
\[
\begin{aligned}
\|\Expect_\varpi[q(\theta-\theta^*)]\| &\le C\,\Expect_\varpi\bigl[\|\theta-\theta^*\|^2\bigr]
\\
& \le C\eb^2\alpha + C_{\eb}\,\alpha^2\,, \qquad C_{\eb}\le C/\eb^4\,,
\end{aligned}
\]
with $C$ independent of $\eb$.    Relative to $\alpha G^*\barOops^*$,  which is of order $\alpha/\eb^2$ when $\Obj_*\nabla b(\theta^*)\ne0$,   this is of order $\eb^4+\alpha/\eb^2$,  hence negligible when $\alpha\ll\eb^2$.
\end{remark}

\wham{Design of the exploration gain:}
Parts (i)--(ii) of (A5) give the uniform Lipschitz property of  \Cref{t:Lip_qSGD},  and thereby stability from every initial condition, with no knowledge of $\theta^\opt$ required.
Part (iii) removes the dominant  $\alpha/\eb^2$  term of the asymptotic bias.
If the prior assumption $\theta^\opt\in\clR$ fails,  then every result of this paper except \Cref{t:bias}~(iii)  remains valid;   the penalty is a bias coefficient scaling with  $\Obj_*^2\,\|\nabla b(\theta^*)\|/\eb^2$.
For zig-zag exploration the variance term  $\trace\SigmaPR/L = O(\eb^2/L)$ is so small that the squared bias dominates the mean-square error for realistic run lengths,  unless $b$ is flat near $\theta^\opt$.

The quadratic gain \eqref{e:upepsy2} of  \cite{laumey25b},  satisfies (A5)(i)--(ii) but not (iii).    A flat modification satisfying all of (A5) is
\[
b(\theta) = \sqrt{ 1 + g_r\bigl( \| \theta-\theta^\ctr\| \bigr)^2 / \upsigma_p^2 }
\]
where  $g_r\in C^2(\posRe)$ is nondecreasing with  $g_r \equiv 0$ on $[0,r]$,  $g_r'(u) = 1$ for $u\ge r+\upsigma_p$,  and $|g_r''|\le 2/\upsigma_p$  (for example,  $g_r'$ a $C^1$ smoothstep from $0$ to $1$ on $[r,r+\upsigma_p]$).    The gain is then flat on the ball of radius $r$ about $\theta^\ctr$,  so (iii) requires only the prior bound  $\|\theta^\opt - \theta^\ctr\| < r$,   and $r$ may be taken as large as desired.

\whamb
\textit{Objective-based gain.}
The second choice of  \cite{laumey25b} is
\begin{equation}
\upepsilon(\theta)
=
\eb \sqrt{1 + \Obj(\theta) - \Obj^-}
\label{e:upepsy1}
\end{equation}
with $\Obj^-$ a lower bound on $\Obj$.   It satisfies (i)--(ii);  moreover  $\nabla b = \nabla\Obj/(2b)$ vanishes at $\theta^\opt$,  so $\nabla b(\theta^*) = O(\eb^2)$ and the asymptotic bias is already  $O(\alpha)$  even though (iii) fails.
A flat modification:
\[
b(\theta) = \sqrt{ 1 + g\bigl( \Obj(\theta) - \Obj^+ \bigr)}
\]
with $g\in C^2$ nondecreasing,  $g\equiv0$ on $(-\infty,0]$,  and $g(u)=u-\half$ for $u \ge 1$.    The gain is flat on the sublevel set $\{\Obj\le\Obj^+\}$,  which contains $\theta^\opt$ in its interior whenever  $\Obj^+ > \Obj(\theta^\opt)$---for example $\Obj^+ = \Obj(\theta_0)$ for a known reasonable starting point---and the lower bound $\Obj^-$ is no longer needed.

\whamb
\textit{Cost of the objective-based gain.}
Implementing \eqref{e:upepsy1} requires $\Obj(\theta_n)$,  a second function evaluation per iteration,  with which the dominant disturbance could be removed directly.    \textit{The flat quadratic gain is therefore the recommended default.}

\subsection{Small exploration gain and a prescribed budget}
\label{s:uniform}

The bound \eqref{e:root} shows that the exploration bias is $O(\eb^2)$, so $\eb$
must be chosen small to estimate $\theta^{\opt}$ accurately.   The constants in  \Cref{t:accel}~(i)--(ii)  are not explicit in $\eb$,  so they cannot inform this choice.
The following lemma,  the technical core of this subsection,  controls the iterates and the window averages with
constants that do not depend on $\eb$, provided the step-size cap satisfies
$\alpha_0\le c_0\eb^2$. It is stated for a run started at time $0$;   it also applies to
the shifted sequence $(\theta_{r+k},\Phi_{r+k})_{k\ge0}$ for any $r\ge0$, with initial
condition $\theta_r$, which is $\clF_r$-measurable, hence independent of
$\{W_k:k\ge r+1\}$, and has finite moments of every order,  so (A3) holds for the shifted sequence.    This is how
the lemma is used in the proof of \Cref{t:pr-budget}.

For $a\in(0,1]$ set
\begin{equation}
 \psi_{\textup{m}}(a,\eb)\eqdef
 \begin{cases}
   \sqrt a/\eb, &\text{(i.i.d.)},\\[2pt]
   \eb\sqrt a+a/\eb^2, &\text{(zig-zag)}.
 \end{cases}
 \label{e:moment-scale}
\end{equation}

\begin{lemma}[Bounds uniform in $\eb$]
\label[lemma]{t:pr-uniform}
Assume (A2)--(A4) and (A5)(i)--(ii). There are $c_0,c,C>0$, depending only on the model and on
$\rho\in[0,1)$, such that the following hold for every $\eb\in(0,\ebar]$,  for the recursion \eqref{e:1SPSA} run
with the step-sizes of (A1) satisfying $\alpha_0\le c_0\eb^2$   (the case $\rho=0$ is the constant step-size algorithm).   Let
\begin{equation}
 E_k\eqdef e^{-c\SAtime_k}\norm{\theta_0-\theta^*}_4+\psi_{\textup{m}}(\alpha_k,\eb).
 \label{e:uniform-e}
\end{equation}
\begin{romannum}
\item $\norm{\theta_k-\theta^*}_4\le C\,E_k$ for all $k\ge0$.
\item For $0\le m<n$ and $L=n-m$, with $E=E_m$,
\begin{align}
 \norm{\thetaPR_{m,n}-\theta^*}_2
  &\le\sigmaPR_L+C\Bigl(E^2+\frac{E}{L\alpha_n}+\frac{E}{\eb\sqrt L}\Bigr)
  &&\text{(i.i.d.)},\label{e:uniformiid}\\
 \norm{\thetaPR_{m,n}-\theta^*}_2
  &\le\sigmaPR_L+C\Bigl(E^2+\frac{E}{L\alpha_n}+\frac{E}{\sqrt L}\Bigr.\nonumber\\
  &\qquad\quad\Bigl.+\frac{E}{\eb L}
        +\frac{\alpha_{m+1}(1+E)}{\eb^2}\Bigr)
  &&\text{(zig-zag)}.\label{e:uniformzz}
\end{align}
\end{romannum}
The constants $c_0,c,C$ are independent of $\eb$, of $\alpha_0$, of the law of
$\theta_0$, and of $m,n$.
\end{lemma}

In $E_k$ the first term is the initial error,  forgotten exponentially in $\SAtime_k$;   the second is the fluctuation scale at step-size $a=\alpha_k$:  $\sqrt a/\eb$ for a disturbance of order $1/\eb$ in i.i.d.\ exploration,  and $\eb\sqrt a+a/\eb^2$ in zig-zag exploration,  where the Poisson correction of \Cref{s:AppPoisson} removes the $1/\eb$ term.   $E_k$ is nonincreasing in $k$.

\begin{corollary}[Constant step-size]
\label[corollary]{t:pr-constant}
Under the assumptions of \Cref{t:pr-uniform} with $\alpha_k\equiv \alpha\le c_0\eb^2$, for
any sequence $m_n\to\infty$ with $n-m_n\to\infty$:
\begin{romannum}
\item  In either exploration model,
\begin{equation}
 \limsup_{n\to\infty}\norm{\thetaPR_{m_n,n}-\theta^*}_2\le C\,\frac{\alpha}{\eb^2}.
 \label{e:constant}
\end{equation}
\item  \textup{(flat gain)}  Under zig-zag exploration and \textup{(A5)(iii)},  and with $\alpha\le\bar\alpha(\eb)$ as in \Cref{t:bias},
\begin{equation}
 \limsup_{n\to\infty}\norm{\thetaPR_{m_n,n}-\theta^*}_2\le \alpha\,\|G^*\barOops^*\| + C\Bigl(\eb^2\alpha+\frac{\alpha^2}{\eb^4}\Bigr) + C_{\eb}\,\alpha^2 ,
 \label{e:constant-flat}
\end{equation}
in which $\|\barOops^*\|\le C$ by \Cref{t:bias}~(iii).   The coefficient of $\alpha$ is thus bounded uniformly in $\eb$,  while it is of order $1/\eb^2$ in \eqref{e:constant}.
\end{romannum}
\end{corollary}

The bound \eqref{e:constant} holds in both exploration models, with different origins. In i.i.d.\ exploration it is the
term $E^2$ in \eqref{e:uniformiid}, since $\psi_{\textup{m}}(\alpha,\eb)^2=\alpha/\eb^2$. In zig-zag exploration the last term in \eqref{e:uniformzz},  due to the Poisson correction, is of the same order
$\alpha/\eb^2$.
The order $\alpha/\eb^2$ is attained for zig-zag exploration in general,  and  \Cref{t:bias}  identifies its source exactly:   the dominant contribution is the bias   $-\alpha G^*\barOops^*$,  proportional to $\nabla b(\theta^*)/\eb^2$.    Under the flatness assumption (A5)(iii) this term vanishes,  and the asymptotic bias is bounded uniformly in $\eb$ (\Cref{t:bias}(iii));   part (ii) translates this into a bound on the mean-square error.

For a run with a known budget of $N$ evaluations, a single value of $\eb$ chosen from $N$ balances the exploration bias $\|\theta^*-\theta^\opt\|\le C\eb^2$ against the remaining error.

\begin{proposition}[Prescribed evaluation budget]
\label[proposition]{t:pr-budget}
Assume (A2)--(A4) and (A5)(i)--(ii), let $0<\rho<1$,
let
\[
 \gamma=\begin{cases}\rho/4,&\text{(zig-zag)},\\ \min\{\rho/4,1/6\},&\text{(i.i.d.)},\end{cases}
\]
and let $0<\mu_0\le\mu_1<1$. For $N\ge1$, run \eqref{e:1SPSA} with
$\eb=\upepsilon_{\sbullet,0}N^{-\gamma}$, where $\upepsilon_{\sbullet,0}\in(0,\ebar]$, and with the
step-sizes of (A1) with $\alpha_0=c_0\eb^2$,
where $c_0$ is the constant of \Cref{t:pr-uniform}.
 Then for all integers $m$ with $\mu_0N\le m\le\mu_1N$,
\begin{equation}
 \Expect\bigl[\norm{\thetaPR_{m,N}-\theta^{\opt}}^2\bigr]
 \le C_{\theta_0}\times
 \begin{cases}
   N^{-\rho}, &\text{(zig-zag)},\\
   N^{-\min\{\rho,\,2/3\}}, &\text{(i.i.d.)},
 \end{cases}
 \label{e:budget}
\end{equation}
where $C_{\theta_0}=C\bigl(1+\norm{\theta_0-\theta^{\opt}}_4\bigr)^4$, and $C$ depends only on
$\rho,\upepsilon_{\sbullet,0},\mu_0,\mu_1$ and the model.    The same bounds hold for a constant step-size $\alpha\asymp N^{-\rho}$ with $\alpha\le c_0\eb^2$.
\end{proposition}

The bounds in \eqref{e:budget} are of order $\eb^4$,  the square of the exploration bias,  since $\eb=\upepsilon_{\sbullet,0}N^{-\gamma}$ gives $\eb^4\propto N^{-4\gamma}$,  which is $N^{-\rho}$ for zig-zag exploration and $N^{-\min\{\rho,\,2/3\}}$ for i.i.d.\ exploration.
For i.i.d.\ exploration the disturbance has
amplitude of order $1/\eb$,  which is why the analysis requires $\eb$ to decay more slowly
($\gamma\le1/6$),  capping the rate at $N^{-2/3}$.    This is the lower bound of \cite{poltsy90} for objectives with Lipschitz Hessian ($p=3$),  which assumes noisy observations;   the faster zig-zag rate $N^{-\rho}$ does not contradict it,  since observations here are noise-free.
The proof is contained in \Cref{s:AppBudgetSec}.

An analysis that lets $\eb$ and the step-size decay along a single run,  on blocks of doubling length,  is expected to yield the same rates in $n$;   this is left to future work.

\subsection{Sharpness: exploration bias and asymptotic bias}
\label{s:sharpness}

\begin{example}[Both biases are attained]
\label[example]{t:pr-bias}
Let $d=1$, $b(\theta)=\sqrt{1+\theta^2}$, $W_k$ uniform on $\{-1,1\}$, and
\begin{equation}
 \Obj(\theta)=\Obj_0+\theta^2/2+\kappa(\sin\theta-\theta)
 \label{e:asymmetric-objective}
\end{equation}
with $\Obj_0>0$ and $0<|\kappa|<1$.   Then $\Obj''=1-\kappa\sin\theta>0$ and $\Obj'(0)=0$, so $\theta^{\opt}=0$. Write
$\mathsf m_j=\Expect[\qsaprobe_k^{\,j}]$; thus $\mathsf m_2=1$ in both exploration models, and $\mathsf m_4=1$ (i.i.d.), $\mathsf m_4=2$ (zig-zag).
\begin{romannum}
\item \textup{(exploration bias)} In both exploration models, $\theta^*=\tfrac16\kappa\,\mathsf m_4\,\eb^2+O(\eb^4)$.
Hence $d_*^2$ is of order exactly $\eb^4$ in \eqref{e:root}.
\item \textup{(bias of order $\alpha_n$)} For i.i.d.\ exploration and fixed small $\eb$, with $0<\rho<1$,
\begin{equation}
 \frac{\Expect[\theta_n-\theta^*]}{\alpha_n}\ \longrightarrow\
 \frac{\barf''(\theta^*)\,C_0}{4 (A^*)^2}\ne0,\qquad n\to\infty .
 \label{e:example-b-limit}
\end{equation}
Consequently $\norm{\Expect[\thetaPR_{m,n}]-\theta^*}$ is of exact order $\alpha_n$, the squared bias in
\eqref{e:mse} is attained, and $n\,\Expect\|\thetaPR_{m,n}-\theta^*\|^2\to\infty$ when $0<\rho<1/2$.
\item \textup{(constant step)} With $\alpha_k\equiv \alpha$ small,
\begin{equation}
 \limsup_{m,\,n-m\to\infty}\Bigl|\Expect[\thetaPR_{m,n}-\theta^*]-\frac{\barf''(\theta^*)\,C_0}{4(A^*)^2}\,\alpha\Bigr|\le C \alpha^{3/2},
 \label{e:example-c-limit}
\end{equation}
so the mean-square error about $\theta^*$ is of order $\alpha^2$.
\end{romannum}
\end{example}

The proof is contained in \Cref{s:AppExamples}.    Part (ii) shows that the bias bound \eqref{e:bias} cannot be improved,  and part (i) that the exploration bias in  \Cref{t:1SPSAconv}~(iii)  is of exact order $\eb^2$.   The bias in (ii)--(iii) is the curvature term of \Cref{r:parameterbias},  since $\barOops^*=0$ for i.i.d.\ probes.

\section{The Tamed Washout Filter}
\label{s:tamedsec}

The washout filter \eqref{e:washout} is designed to remove the dominant disturbance:   \rev{it is designed to replace $\Obj(\theta_n)$ by $\Obj(\theta_n)-\Obj(\theta^*)$ in the 1SPSA recursion.     However,  it is not covered by the theory of \Cref{s:main},}  because the update of $\wf_n$ grows quadratically in $\theta_n$.     The consequence is seen in \Cref{fig:tamed}:   with i.i.d.\ exploration and initial conditions in $[-10,10]$,  the estimates reach values of order $10^{9}$ before they converge.     The reason is that $\wf_n$ lags behind $\Obj(\theta_n)$ when $\theta_n$ decreases quickly,  and then the term $\wf_n/\epsy_n$ in the update of $\theta_n$ is large.
This section introduces a modification of the filter that restores the Lipschitz property \emph{without changing the mean flow} of 1SPSA.

\subsection{The algorithm}
\label{s:tamed}

The exploration gain is $\epsy_n=\upepsilon(\theta_n)=\eb\,b(\theta_n)$,  as in (A5).    The \textit{normalized observation} is denoted
\begin{equation}
\nobs_n \eqdef \frac{\Obj^+_n}{b(\theta_n)}\,,
\qquad
\Obj^+_n = \Obj(\theta_n+\epsy_n\qsaprobe_{n+1})\,,
\label{e:nobs}
\end{equation}
and the \textit{tamed washout filter} is the recursion
\begin{subequations}
\begin{align}
\theta_{n+1} &= \theta_n - \alpha_{n+1}\frac{1}{\eb}\qsaprobe_{n+1}\,\bigl[\nobs_n-\wf_n\bigr]\,,
\label{e:tameda}
\\
\wf_{n+1} &= \wf_n + \alpha_{n+1}\bigl[\nobs_n-\wf_n\bigr]\,.
\label{e:tamedb}
\end{align}
\label{e:tamed}
\end{subequations}
It is the washout filter \eqref{e:washout} applied to the normalized observation,  with the constant $\eb$ in place of $\epsy_n$.    Two properties motivate the design:

\whamb   Since $\nobs_n/\eb = \Obj^+_n/\epsy_n$,  \rev{the recursion \eqref{e:tameda}} is the 1SPSA recursion \eqref{e:1SPSA} with the additional term $\alpha_{n+1}\qsaprobe_{n+1}\wf_n/\eb$.     The probes have zero mean,  so this term does not change the mean vector field for $\theta$.

\whamb   The observation grows quadratically in $\theta_n$ and $b$ grows linearly,  by (A5)(i),  so $\nobs_n$ grows linearly:   the normalization tames the input to the filter \rev{\eqref{e:tamedb}}.

\smallskip

With $x=(\theta;\wf)$,  the recursion \eqref{e:tamed} is SA with update function
\begin{equation}
\begin{aligned}
F(x,\phi) &\eqdef \begin{pmatrix}  -\dfrac{1}{\eb}\,\qsaprobe(\phi)\bigl[\nobs(\theta,\phi)-\wf\bigr]  \\[.8em]   \nobs(\theta,\phi)-\wf  \end{pmatrix} ,
\\
\nobs(\theta,\phi) &\eqdef \frac{\Obj\bigl(\theta+\upepsilon(\theta)\qsaprobe(\phi)\bigr)}{b(\theta)}\,,
\end{aligned}
\label{e:Ftamed}
\end{equation}
so that $\nobs_n=\nobs(\theta_n,\Phi_{n+1})$,  and the 1SPSA update function \eqref{e:f1SPSA} is $f(\theta,\phi) = -\qsaprobe(\phi)\nobs(\theta,\phi)/\eb$.    Denote $\barnobs(\theta) \eqdef \Expect_\uppi[\nobs(\theta,\Phi)]$.

\wham{The residual:}
The analog of the decomposition \eqref{e:f_decomp} is expressed in terms of the \textit{residual}
\begin{equation}
\res(x) \eqdef \frac{\Obj(\theta)}{b(\theta)} - \wf\,.
\label{e:resdef}
\end{equation}
Since $\Obj(\theta+\upepsilon_\theta\xi)=\Obj(\theta)+\upepsilon_\theta r_1(\theta,\phi)$ with $\xi=\qsaprobe(\phi)$ and $r_1(\theta,\phi)= \xi^\transpose\int_0^1\nabla\Obj(\theta+t\upepsilon_\theta\xi)\,dt$,
\begin{equation}
F(x,\phi) = \res(x)\begin{pmatrix} -\xi/\eb \\ 1\end{pmatrix} + \begin{pmatrix} f_1(\theta,\phi) \\ \eb\, r_1(\theta,\phi)\end{pmatrix} ,
\label{e:Fdecomp}
\end{equation}
with $f_1$ as in \eqref{e:f_decomp}.     The dominant disturbance of 1SPSA is $-\xi\,\Obj(\theta)/\upepsilon(\theta)=-\xi\,[\Obj(\theta)/b(\theta)]/\eb$.     With the filter it is $-\xi\,\res(x)/\eb$:   the residual takes the place of $\Obj(\theta)/b(\theta)$ \rev{appearing in the analysis of covariance and bias in the previous section.}

\begin{lemma}[Regularity and mean flow]
\label[lemma]{t:tamed-lip}
Suppose that (A2),  (A3) and (A5) hold,  with $0<\eb\le1$.    Then there is a constant $C$,  independent of $\eb$,  such that:
\begin{romannum}
\item   $\nobs$,  $\res$ and $F$ are globally Lipschitz continuous:   for all $x,x'\in\Re^{d+1}$ and $\phi\in\state$,
\[
\begin{aligned}
|\nobs(\theta',\phi)-\nobs(\theta,\phi)| &\le C\|\theta'-\theta\|\,,
\\
\|F(x',\phi)-F(x,\phi)\| &\le \frac{C}{\eb}\|x'-x\|\,.
\end{aligned}
\]

\item   The mean vector field $\barF(x)\eqdef\Expect_\uppi[F(x,\Phi)]$ is
\begin{equation}
\barF(\theta,\wf) = \begin{pmatrix}  \barf(\theta)  \\   \barnobs(\theta)-\wf  \end{pmatrix},
\label{e:barFtamed}
\end{equation}
with $\barf$ the mean vector field of 1SPSA.

\item   If in addition (A4) holds and $\eb\le\ebar$,  then $\barF$ has the unique root $x^*=(\theta^*;\wf^*)$,  with $\theta^*$ the root of $\barf$ in \Cref{t:A*} and $\wf^*=\barnobs(\theta^*)$,   and the mean flow $\ddt x_t=\barF(x_t)$,  with $x_t=(\odestate_t;\odec_t)$,  is globally exponentially asymptotically stable.    Moreover,  the residual at the root satisfies
\begin{equation}
\res_*\eqdef\res(x^*) = -\half\eb^2\, b_*\,\trace\bigl(H\Sigmaqsa\bigr) + O(\eb^3)\,.
\label{e:cstar}
\end{equation}
\end{romannum}
\end{lemma}

\begin{proof}
Write $z=\theta+\upepsilon(\theta)\xi$ with $\xi=\qsaprobe(\phi)$.    The probes are bounded and $b(\theta)\ge c_b(1+\|\theta\|)$,  so $1+\|z\|\le Cb(\theta)$,  and then (A2) gives $\|\nabla\Obj\,(z)\|\le Cb(\theta)$ and $|\Obj(z)|\le Cb(\theta)^2$.    Hence the gradient
\[
\nabla_\theta\nobs\,(\theta,\phi) = \frac{1}{b(\theta)}\bigl[I+\eb\nabla b\,(\theta)\xi^\transpose\bigr]\nabla\Obj\,(z) - \frac{\Obj(z)}{b(\theta)^2}\nabla b\,(\theta)
\]
is bounded by a constant independent of $\eb$,  using $\|\nabla b\|\le C_b$.    The same argument with $\xi=0$ applies to $\res$.     This gives (i),  since $F$ is linear in $(\nobs,\wf)$ with coefficients of size at most $C/\eb$.

For (ii),  $\Expect_\uppi[\qsaprobe(\Phi)]=0$ implies $\Expect_\uppi[\qsaprobe(\Phi)\wf]=0$,  and $-\Expect_\uppi[\qsaprobe(\Phi)\nobs(\theta,\Phi)]/\eb = \Expect_\uppi[f(\theta,\Phi)] = \barf(\theta)$.

For (iii),  the first component of the mean flow is the mean flow of 1SPSA,  which does not involve $\wf$.   By \Cref{t:A*} it has the unique equilibrium $\theta^*$,  and its solutions satisfy $\|\odestate_t-\theta^*\|\le Ce^{-\varrho t}\|\odestate_0-\theta^*\|$ for some $\varrho\in(0,1)$.    The second component is a stable linear system with input $\barnobs(\odestate_t)$:
\[
\odec_t-\wf^* = e^{-t}(\odec_0-\wf^*)+\int_0^te^{-(t-s)}\bigl[\barnobs(\odestate_s)-\barnobs(\theta^*)\bigr]\,ds\,.
\]
Since $\barnobs$ is Lipschitz by (i),  the integral is bounded by $C(1-\varrho)^{-1}e^{-\varrho t}\|\odestate_0-\theta^*\|$,  which gives exponential stability of $x^*$,  and uniqueness of the root.    Finally,  $-\res_*=\wf^*-\Obj(\theta^*)/b(\theta^*)=\Expect_\uppi[\Obj(\theta^*+\upepsilon_*\qsaprobe(\Phi))-\Obj(\theta^*)]/b(\theta^*)$ with $\upepsilon_*=\upepsilon(\theta^*)$.     A second-order Taylor expansion gives \eqref{e:cstar}:   the first-order term vanishes because the probes have zero mean,  the second-order term is $\half\upepsilon_*^2\trace(\nabla^2\Obj\,(\theta^*)\Sigmaqsa)$,  and the remainder is at most $C\upepsilon_*^3$ because $\nabla^2\Obj$ is Lipschitz and the probes are bounded.
\end{proof}

By \eqref{e:cstar},  the factor $\Obj(\theta^*)$ in the dominant disturbance of 1SPSA is replaced by a quantity of order $\eb^2$:    $F(x^*,\phi)$ is of order $\eb$,  while $f(\theta^*,\phi)$ is of order $1/\eb$.     This holds for every gain satisfying (A5).

\subsection{Performance with i.i.d.\ exploration}
\label{s:tamedthm}

The dependence of the bounds on the initial condition of the pair is expressed through $\iota^x\eqdef1+\|x_0-x^*\|_8$,  which replaces \eqref{e:iota}.    The PR covariance of the $\theta$-component is $\SigmaPR=G^*\Sigma^\theta_{\Delta^*}G^{*\transpose}$,  with $\Sigma^\theta_{\Delta^*}$ the asymptotic covariance of the $\theta$-component of $\{F(x^*,\Phi_k)\}$;    the matrix $G^*$ is that of 1SPSA because the Jacobian of $\barF$ at $x^*$ is block triangular.

\begin{theorem}[Tamed washout filter]
\label[theorem]{t:tamedthm}
Consider the recursion \eqref{e:tamed} with i.i.d.\ exploration,  $\qsaprobe_n=W_n$,  and with $\wf_0$ a random variable such that $\Expect[|\wf_0|^p]<\infty$ for each $p\ge1$ and $(\theta_0,\wf_0)$ is independent of $\{W_k:k\ge1\}$.     Suppose that (A1),  (A2) and (A5) hold,  with $0<\eb\le\ebar$.    Then:
\begin{romannum}
\item  \textup{(stability; (A4) not required)}    For each $p\ge1$ there is $\clB_p<\infty$,  depending only on $p$ and the model,  with $\limsup_{n\to\infty}\|x_n\|_p\le\clB_p$,  and there is a deterministic constant $B$ with $\limsup_{n\to\infty}\|x_n\|\le B$ with probability one.
\end{romannum}
If in addition (A4) holds,  then:
\begin{romannum}
\setcounter{rmnum}{1}
\item  \textup{(convergence and moments)}   $x_n\to x^*$ almost surely,  and $\|x_n-x^*\|_{8}\le C_{\eb}\,\iota^x\sqrt{\alpha_n}$ for all $n\ge0$.

\item  \textup{(PR average)}    For $n\ge1$ and $0\le m\le\mu n$,
\[
\begin{aligned}
 \norm{\Expect[\thetaPR_{m,n}]-\theta^*}
   &\le C_{\eb}\,(\iota^x)^{2}\,\alpha_n,
 \\
 \Expect\bigl[\norm{\thetaPR_{m,n}-\theta^*}^2\bigr]
   &\le C_{\eb}\,(\iota^x)^{4}\,\bigl(n^{-1}+\alpha_n^2\bigr),
\end{aligned}
\]
and if $1/3<\rho<1$,  then $\bigl\|L\,\Cov(\thetaPR_{m,n})-\SigmaPR\bigr\|\le C_{\eb}\,(\iota^x)^6\,n^{-\frac12\min\{1-\rho,\,3\rho-1\}}$.

\item  \textup{(asymptotic covariance)}   With $\qsaprobe=W_1$,
\begin{equation}
\SigmaPR = \frac{\upepsilon_*^2}{4}\,G^*\,\Expect\Bigl[\bigl(\qsaprobe^\transpose H\qsaprobe-\trace(H\Sigmaqsa)\bigr)^2\qsaprobe\qsaprobe^\transpose\Bigr]G^{*\transpose}+O(\eb^3) .
\label{e:SigIID}
\end{equation}

\item  \textup{(bounds uniform in $\eb$)}   There are $c_\alpha,\varrho,C>0$,  independent of $\eb$,  of $\alpha_0$ and of the law of $x_0$,  such that if $\alpha_0\le c_\alpha\eb^2$,  then for all $k\ge0$,
\begin{equation}
\|x_k-x^*\|_4\le C\bigl(e^{-\varrho\SAtime_k}\|x_0-x^*\|_4+\eb\sqrt{\alpha_k}\bigr)\,.
\label{e:tamed-uniform}
\end{equation}
The case $\rho=0$ in (A1),  the constant step-size algorithm,  is included.

\item  \textup{(asymptotic bias)}   For the constant step-size algorithm with $\alpha\le c_\alpha\eb^2$,
\begin{equation}
\limsup_{n\to\infty}\,\bigl\|\Expect[\thetaPR_{0,n}]-\theta^*\bigr\|\le C\eb^2\alpha\,.
\label{e:tamed-bias}
\end{equation}
\end{romannum}
\end{theorem}

The proof is contained in \Cref{s:AppTamed}.

Compare with \Cref{t:twoterms} for i.i.d.\ exploration,  and with \Cref{tab:orders}.
The leading term $(\Obj_*/\upepsilon_*)^2G^*\Sigmaqsa G^{*\transpose}$ of $\SigmaPR$,  of order $\eb^{-2}$,  is replaced by the term of order $\eb^2$ in \eqref{e:SigIID},  which comes from $f_1$ in \eqref{e:Fdecomp}.     The asymptotic bias,  of order $\eb^{-2}$ without the filter,  is of order $\eb^2$ by \eqref{e:tamed-bias}:   there is no memory term,  and the curvature term \rev{\eqref{e:curv}} is small because the variance of the estimates is small.
In \eqref{e:tamed-uniform} the fluctuation term $\eb\sqrt{\alpha_k}$ replaces $\sqrt{\alpha_k}/\eb$ for 1SPSA  (\Cref{t:pr-uniform}).     In dimension one,  \rev{with $W_k$ a continuous random variable,  uniformly distributed on the interval $[-1,1]$,}  \eqref{e:SigIID} gives $\SigmaPR=\tfrac{11}{105}\upepsilon_*^2$ for every objective,   while zig-zag exploration with $\zsigma=1/\sqrt2$ gives $\SigmaPR=\tfrac{3}{20}\upepsilon_*^2$,  with or without the filter:   in this example i.i.d.\ exploration with the filter has the smaller covariance,  consistent with the experiments of \Cref{s:exp-scalar}.

The restriction $\alpha_0\le c_\alpha\eb^2$ in (v) comes from the Lipschitz constant $C/\eb$ of $F$,  which the filter does not change.     It leads to the following conclusion for a run with a prescribed budget of $N$ observations.

\begin{proposition}[Prescribed budget]
\label[proposition]{t:budget-tamed}
Under the assumptions of \Cref{t:tamedthm} with (A4),  let $0<\mu_0\le\mu_1<1$.   There are $K,C$,  depending only on the model and on $\mu_0$,  such that for every $N\ge3$ with $\eb^2\eqdef K\log(N)/N\le\ebar^2$,  the tamed washout filter with constant step-size $\alpha=c_\alpha\eb^2$ satisfies,  for $\mu_0N\le m\le\mu_1N$,
\[
\|\theta_N-\theta^\opt\|_4+\|\thetaPR_{m,N}-\theta^\opt\|_2 \le C\bigl(1+\|x_0-x^*\|_4\bigr)\frac{\log N}{N}\,.
\]
\end{proposition}

\begin{proof}
By \eqref{e:tamed-uniform} with $\SAtime_k=\alpha k$ and $\alpha=c_\alpha\eb^2$,  for every $k\ge m\ge\mu_0N$,
\[
\begin{aligned}
\|x_k-x^*\|_4&\le C\bigl(e^{-\varrho c_\alpha\mu_0K\log N}\|x_0-x^*\|_4+\sqrt{c_\alpha}\,\eb^2\bigr)
\\
&\le C\bigl(N^{-1}\|x_0-x^*\|_4+\eb^2\bigr)
\end{aligned}
\]
when $K\ge 1/(\varrho c_\alpha\mu_0)$.     Since $\|\theta^*-\theta^\opt\|\le C\eb^2$ by \eqref{e:root},  each $\theta_k$ with $k\ge m$ satisfies $\|\theta_k-\theta^\opt\|_4\le C(1+\|x_0-x^*\|_4)\log(N)/N$.     This is the bound for $\theta_N$,  and the bound for $\thetaPR_{m,N}$ follows from the triangle inequality,  $\|\thetaPR_{m,N}-\theta^\opt\|_2\le\max_{m\le k<N}\|\theta_k-\theta^\opt\|_4$.
\end{proof}

In this regime the error is \rev{dominated by} the exploration bias,  and averaging improves the constant but not the rate.     This is possible because the observations are noise-free and the filter makes the disturbance at the root vanish with $\eb$;    it does not contradict the lower bound of \cite{poltsy90},  which assumes noisy observations.     For 1SPSA without the filter the corresponding rate for the mean-square error is $N^{-\min\{\rho,2/3\}}$ with i.i.d.\ probes  (\Cref{t:pr-budget}).

\begin{revblock}
Single-observation schemes that subtract a function of past observations are analyzed in \cite{zhazhojizav22,chetangli22,yecha25}:   the previous observation in \cite{zhazhojizav22,yecha25},  and the output of a high-pass filter in \cite{chetangli22},  which contains the former as a special case.     For noise-free observations of an objective that is convex and globally Lipschitz continuous,  with Lipschitz gradient,  each paper establishes an optimality gap of order $N^{-2/3}$ for the average of the estimates
\new{,  and in \cite{yecha25} the number of observations required for a given accuracy grows linearly with $d$}
.
Under (A2) and (A4),  \Cref{t:budget-tamed} implies an optimality gap $\Expect[\Obj(\theta_N)]-\Obj(\theta^\opt)$ of order $(\log(N)/N)^2$.
\new{The same order in $N$ is obtained in \cite[Cor.~4]{yecha25} for residual feedback when the objective is in addition strongly convex,  with an exploration gain chosen according to the target accuracy.}

The settings are not directly comparable with the present one:   these results do not require a positive definite Hessian at the minimizer,  and the Lipschitz condition excludes objectives with quadratic growth.
\new{The global Lipschitz bound has a cost that does not appear in these rates.     It implies that the mean vector field is bounded,  so that far from the optimizer the estimates can approach it no faster than linearly in time,  and the initial condition is forgotten at a linear rather than a geometric rate.     The asymptotic statistics of SA,  such as the central limit theorem and the asymptotic covariance used in \Cref{s:main},  rest on exponential asymptotic stability of the mean flow \cite{borchedevkonmey25}.     Under (A2) and (A4) the mean flow of 1SPSA is exponentially asymptotically stable from every initial condition  (\Cref{t:A*}),  and it is the state-dependent exploration gain that ensures stability of the algorithm without a bound on the gradient.}
\end{revblock}

\rev{\wham{Concluding remarks:}
The tradeoff of \Cref{t:tradeoff} disappears once the filter is in place.     For every exploration sequence satisfying (A3),  the analysis behind \Cref{t:twoterms} applies with $\res_*/\eb$ in place of $\Obj_*/\upepsilon_*$,  so that $\|\SigmaPR\|\le C\eb^2$ by \eqref{e:cstar}  (\Cref{t:tamed-gen}).     Exploration with memory then offers no reduction of the covariance,  while a memory term proportional to $\Obj_*\nabla b\,(\theta^*)$ remains in the asymptotic bias:   i.i.d.\ exploration is preferred.}

\section{Numerical Experiments}
\label{s:SPSA_exp}

The experiments illustrate \Cref{t:1SPSAconv},  the two error terms of \Cref{t:twoterms},  and the tamed washout filter of \Cref{t:tamedthm}.
The code used to generate every figure is provided with the paper.

\subsection{Stabilization,  covariance,  and transients}
\label{s:exp-scalar}

\wham{Stabilization:}
Panels (a) and (b) of \Cref{fig:quad}  show 1SPSA for the quadratic objective $\Obj(\theta)=\theta^2$,  $d=1$,  with probes i.i.d.\ and uniform on $\{-1,1\}$.
The step-size is $\alpha_n = \min\{1/2,n^{-0.6}\}$ and $\eb = 1/2$ in both panels,  the initial conditions are $\theta_0 \in\{\pm 1/4,\pm 1/2, \pm 1\}$,  and for each initial condition the same exploration sequence is used in the two panels.
The only difference is the exploration gain:   $\epsy_n \equiv \eb$ in panel (a),  and  $\epsy_n = \eb\sqrt{1+\theta_n^2}$ in panel (b),  which satisfies (A5).
With the constant gain the four runs from $|\theta_0|\le 1/2$ converge,  and the two runs from $|\theta_0|=1$ diverge as described in \Cref{t:diverge}~(i).
With the state-dependent gain all six runs converge,  as predicted by \Cref{t:1SPSAconv},   and the four runs that converge in panel (a) are barely altered:    $|\theta_n|\le 0.025$ at $n=10^4$ in each of them,  in both panels.

\wham{Asymptotic covariance:}
The objective $\Obj(\theta) = \theta^2 - \cos(\theta)  - \sin(5 \theta)/5 + 4$,  $d=1$,  is non-convex and asymmetric about $\theta^\opt$,  and satisfies  (A2) and (A4):
its unique stationary point is  $\theta^\opt \approx 0.1918$,   with  $\Obj(\theta^\opt)\approx 2.891$ and  $\Obj''(\theta^\opt)\approx 7.07$.
I.i.d.\ and zig-zag probes were constructed from a common i.i.d.\ sequence $\{W_n\}$ uniform on $[-1,1]$,  with $\zsigma = 1/\sqrt{2}$,  so that the variance of $\qsaprobe_n$ is the same in the two models.
The step-size was $\alpha_n = n^{-0.6}$ and the exploration gain was \eqref{e:upepsy2} with $\theta^\ctr =0$ and $\upsigma_p =1$.   For each $\eb \in \{0.05, 0.06, \ldots, 0.1\}$,  $M=100$ independent runs of length $N = 5 \times 10^6$ were carried out,  with $\theta_0$ uniform on $[-10,10]$,
and the PR average was computed over the final $L = 3.5\times 10^6$ iterations.     Panel (c) of \Cref{fig:quad} shows $L$ times the sample variance of the $M$ averages,  and the value $L\,\Cov(G^*\bar\Delta^*)$ predicted by the frozen disturbance,  with $\bar\Delta^*$ its window average,  obtained by numerical integration.
For zig-zag exploration the simulated values agree with the predicted values to within sampling error for every $\eb$:   the ratio lies between $0.82$ and $1.20$,   and two standard errors of a sample variance from $M=100$ runs amount to $28\%$.
For i.i.d.\ exploration the ratio is $1.1$ at $\eb = 0.1$ and grows to $5.8$ at $\eb = 0.05$,   a finite-$n$ effect consistent with the slow rate of convergence of the covariance established in \Cref{t:accel}~(ii).
The gap between the two exploration models is therefore wider than the comparison \eqref{e:BigSmall} of the limits suggests:   the ratio of the two simulated variances ranges from $4\times 10^4$ at $\eb=0.1$ to $2\times 10^6$ at $\eb = 0.05$.

\begin{figure*}[t]
\centering
\includegraphics{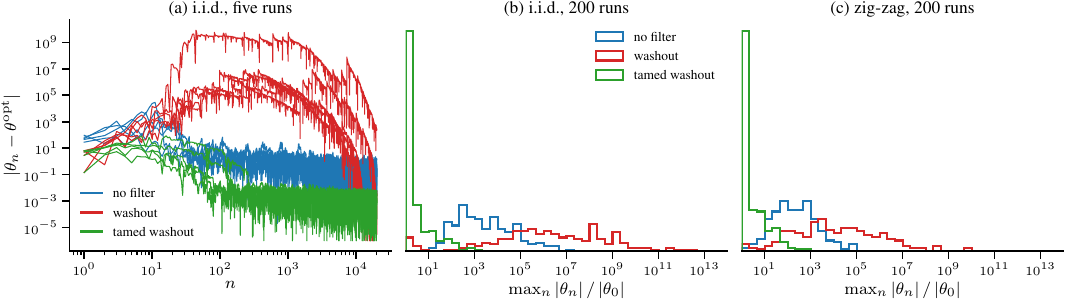}
\caption{1SPSA with no filter,  the washout filter \eqref{e:washout},  and the tamed washout filter \eqref{e:tamed},  for the objective of \Cref{s:exp-scalar} with $\eb=0.1$.    (a):  $|\theta_n-\theta^\opt|$ for five runs with i.i.d.\ exploration,  with the same probes and initial conditions for the three algorithms.   (b), (c):  histograms of $\max_n|\theta_n|/|\theta_0|$ over $200$ independent runs of length $10^5$ for each algorithm,  with $\theta_0$ uniform on $[-10,10]$.}
\label{fig:tamed}
\end{figure*}

\wham{Transients and the filter:}
The three algorithms of \Cref{fig:tamed} were compared in the same setting,  with the filters initialized at $\wf_0=\Obj(\theta_0)$ and $\wf_0=\Obj(\theta_0)/b(\theta_0)$,  respectively.
With the washout filter the estimates reach values of order $10^{9}$ before they converge.    With the tamed washout filter there is no large transient in panel (a),  and in panels (b) and (c) the median of $\max_n|\theta_n|/|\theta_0|$ is $1.4$;    it is $1.7\times10^3$ (i.i.d.) and $2.0\times10^2$ (zig-zag) for 1SPSA with no filter,  whose transients are due to the large initial values of $\alpha_n/\eb$.

\Cref{tab:tamed} summarizes $100$ independent runs of length $N=5\times10^5$ for each algorithm,  with the PR average over the final $L=3.5\times10^5$ iterations.     Either filter reduces $L$ times the sample variance of the PR average for i.i.d.\ exploration by a factor of more than $10^{5}$,  to the value obtained with zig-zag exploration,   as predicted by \Cref{t:tamedthm}~(iv):   the predicted values are $1.09\times10^{-3}$ for i.i.d.\ exploration with the tamed filter and $1.55\times10^{-3}$ for zig-zag exploration.     The PR averages of all runs with a filter lie within $0.05$ of $\theta^\opt$,  with mean error of the order of the exploration bias $\theta^*-\theta^\opt$.    Without a filter,  only $19$ of the $100$ runs with i.i.d.\ exploration ended within $0.05$ of $\theta^\opt$.
At $\eb=0.05$ the PR average was within $0.05$ of $\theta^\opt$ in $2\%$ of the i.i.d.\ runs without a filter,  in $56\%$ with the washout filter,  and in every run with the tamed washout filter.

\begin{table}[t]
\centering
\caption{1SPSA with $\eb=0.1$ in the setting of \Cref{fig:tamed}:   median over $100$ runs of $\max_n|\theta_n|$,  and $L$ times the sample variance of the PR average.}
\label{tab:tamed}
\begin{tabular}{llcc}
\hline
probe & algorithm & median $\max_n|\theta_n|$ & $L\,\widehat\Var(\thetaPR)$ \\
\hline
i.i.d. & no filter & $5.6\times10^{3}$ & $263$ \\
       & washout & $4.5\times10^{6}$ & $1.1\times10^{-3}$ \\
       & tamed washout & $5.8$ & $0.9\times10^{-3}$ \\
\hline
zig-zag & no filter & $6.3\times10^{2}$ & $1.5\times10^{-3}$ \\
        & washout & $1.1\times10^{5}$ & $1.5\times10^{-3}$ \\
        & tamed washout & $6.5$ & $1.3\times10^{-3}$ \\
\hline
\end{tabular}
\end{table}

\wham{The memory term and the value of a flat gain:}
A further experiment tests the formula \eqref{e:barOopsZZ} in the scalar model of \Cref{t:pr-binary}:   $\Obj(\theta) = 1 + \theta^2/2$,  zig-zag exploration with binary innovations,  constant step-size  $\alpha = 0.1\,\eb^2$,  and  $\eb\in\{0.1, 0.15, 0.2, 0.3, 0.4\}$.
Three designs of the gain were compared:
the quadratic gain centered at  $\theta^\ctr=1$  (deliberately mis-centered,  so that  $\nabla b\,(\theta^*) \neq 0$);
its flat modification,  flat on $\{|\theta - 1| \le 2\}$,  a region containing $\theta^\opt = 0$;
and the centered quadratic gain  $\theta^\ctr = 0$.
For each configuration the stationary mean  $\Expect_\varpi[\theta]$  was estimated by averaging over the last three quarters of a run of length $4\times10^5$ from $\theta_0=0$,  across $64$ independent chains.

\begin{figure}[h]
\centering
	\includegraphics{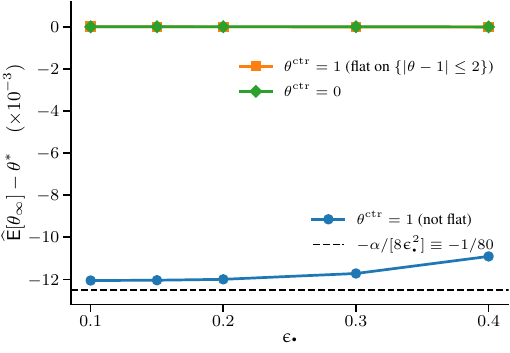}
	\caption{Stationary bias $\Expect_\varpi[\theta]-\theta^*$ for zig-zag exploration with constant step-size $\alpha = 0.1\eb^2$,  for three designs of the gain.   The mis-centered gain tracks the leading prediction  $-\alpha/(8\eb^2) = -1/80$ of  \Cref{t:bias}  (dashed line),  which is independent of $\eb$ by the choice of $\alpha$;   the flat and centered designs show bias smaller by orders of magnitude.}
	\label{fig:bias}
\end{figure}

\Cref{fig:bias} shows the outcome.
The mis-centered gain exhibits bias within $4\%$ of $-\alpha G^*\barOops^*$ (computed exactly for this model),  and within $13\%$ of the leading value $-0.0125$ of \Cref{r:parameterbias};   the remaining gap is the $O(\alpha^2)$ term of \eqref{e:TargetBiasConst}.
For the flat and centered designs $\barOops^*=0$ in this model,  so their bias,  smaller by orders of magnitude,  is the $O(\alpha^2)$ term.

\subsection{Tuning a PI compensator}
\label{s:exp-PI}

A celebrated application of ESC is the tuning of a controller from a sequence of closed-loop step-response experiments \cite{kildrs06}.
The plant has transfer function $1/(s+1)^3$ and is controlled by the PI compensator $u(t) = K_p e(t) + K_i\int_0^t e(\tau)\, d\tau$,   with $e = r - y$,   $r(t)\equiv 1$,  and the plant initially at rest.
The parameter is $\theta = (K_p,K_i)$,   and each observation of the objective is the outcome of one experiment of duration $T=30$:
\[
\Obj(\theta) = \log\Bigl(1 + \int_0^T e(t)^2\, dt\Bigr) + 0.01\|\theta\|^2 .
\]
The logarithm moderates the growth of the integrated squared error when the closed loop is unstable,  and the penalty makes $\Obj$ coercive.
Its minimizer is $\theta^\opt \approx (2.218,\, 0.511)$,  with $\Obj(\theta^\opt)=0.910$.

The innovations were uniform on the circle of radius $\sqrt2$ in $\Re^2$,  so that $\Sigma_W=I$,  and the three exploration sequences of \eqref{e:explore} were tested:   \rev{i.i.d.\ \eqref{e:iid},  zig-zag \eqref{e:zz} with $\zsigma=1/\sqrt2$,  and antithetic \eqref{e:anti}},  so that $\Sigmaqsa=I$ in each case.
The step-size was $\alpha_n = \min\{\alpha_0, n^{-0.6}\}$,  and $\eb = 0.2$.     The exploration gain was either constant,  $\epsy_n \equiv \eb$,   or the state-dependent gain \eqref{e:upepsy2} with $\theta^\ctr = (1,0.2)$ and $\upsigma_p=3$.     This gain is not flat:   $\nabla b\,(\theta^\opt)\neq0$.
Five initial conditions were used,  $\theta_0 \in \{(1,0.2),\, (2,0.4),\, (6,2),\, (0.2,3),\, (8,0.1)\}$;   the closed loop is unstable for the last three.
Each algorithm was run four times from each initial condition,  with the same innovations for all algorithms,  for $N = 10^5$ iterations,  and the PR average was taken over the final $2N/3$ iterations.     The tamed washout filter was initialized at $\wf_0=\Obj(\theta_0)/b(\theta_0)$.

\begin{table}[t]
\centering
\caption{PI tuning,  $\eb=0.2$:   number of the $20$ runs that converge,   and,  over the convergent runs,  the standard deviation of the PR average of $K_p$ and the mean of its error $K_p^{\text{\tiny\sf PR}}-K_p^*$,  with its standard error.}
\label{tab:PI}
\renewcommand{\arraystretch}{1.12}
\setlength{\tabcolsep}{3.2pt}
\begin{tabular}{@{}lllccc@{}}
\hline
Exploration & Gain & Filter & Conv. & Std.\ dev. & Mean error \\
            &      &        &       & $\times10^{3}$ & $\times10^{3}$ \\
\hline
i.i.d. & constant & none   & $0$  & --- & --- \\
i.i.d. & constant & tamed  & $15$ & $2.2$ & $-0.1\pm0.6$ \\
i.i.d. & state-dep. & none  & $20$ & $131$ & $48\pm29$ \\
i.i.d. & state-dep. & tamed & $20$ & $2.5$ & $-0.3\pm0.6$ \\
zig-zag & state-dep. & none  & $20$ & $4.3$ & $12.4\pm1.0$ \\
zig-zag & state-dep. & tamed & $20$ & $4.2$ & $-1.2\pm0.9$ \\
antithetic & state-dep. & none  & $20$ & $1.0$ & $13.0\pm0.2$ \\
antithetic & state-dep. & tamed & $20$ & $1.0$ & $-0.2\pm0.2$ \\
\hline
\end{tabular}
\end{table}

\Cref{tab:PI} summarizes the results for $\alpha_0=0.1$,  and \Cref{fig:PIintro} shows one run of three of the algorithms from $\theta_0=(0.2,3)$.     The root $\theta^*$ was computed by numerical integration:   $\theta^*\approx(2.251,\,0.556)$ for i.i.d.\ and antithetic exploration with the state-dependent gain.     \rev{The exploration bias is small relative to the optimizer:   $\|\theta^*-\theta^\opt\|\le\delta\,\|\theta^\opt\|$ with $\delta=0.025$ for i.i.d.\ and antithetic exploration,  and $\delta=0.039$ for zig-zag exploration.}

\wham{Stabilization:}
Every run with the constant gain and no filter diverges,  while every run with the state-dependent gain converges,  with or without the filter.
The filter does not replace the state-dependent gain:    with the constant gain and the filter,  $5$ of the $20$ runs diverge,  four of them from $(0.2,3)$.
\Cref{fig:PIintro}~(a) shows how divergence happens.    With the constant gain the first steps are large,  because the observation $\Obj(\theta_n+\eb\qsaprobe_{n+1})$ is large,  and the estimates leave the region of stable closed loops;   far from it $\Obj$ grows through the penalty $0.01\|\theta\|^2$,  the step grows with it,  and the doubling mechanism of \Cref{t:diverge} takes over.
With the state-dependent gain the same innovations produce a path that wanders while the gain is large,  and returns.
With the smaller step-size $\alpha_0=0.02$,  the constant gain without the filter loses $2$ of the $20$ runs,  and none with the filter.

\wham{The two error terms:}
The last two columns of \Cref{tab:PI} follow the pattern of \Cref{tab:orders}.
\begin{revblock}
\new{The standard error of a mean error is the sample standard deviation divided by the square root of the number of runs;   a mean error larger in magnitude than two standard errors indicates a bias.}

\textit{I.i.d.\ exploration without the filter:}   the standard deviation of the PR average of $K_p$ is $53$ times its value with the filter.     The mean error of $K_p$ cannot be distinguished from zero at this level of noise,  but the mean error of $K_i$ can:   it is $(18.7\pm2.3)\times10^{-3}$,  \new{eight times its standard error},  and $(0.10\pm0.06)\times10^{-3}$ with the filter.     Since $R_+=0$,  this bias is the curvature term \eqref{e:curv}.

\textit{Exploration with memory,  without the filter:}   compared with i.i.d.\ exploration,  the standard deviation is smaller by a factor of $30$ with zig-zag exploration \eqref{e:zz},  and by a factor of $125$ with antithetic exploration \eqref{e:anti}.     The price is a bias:   the mean error of $K_p$ is $12.4\times10^{-3}$ for zig-zag exploration \new{and $13.0\times10^{-3}$ for antithetic exploration,  which are $13$ and more than $50$ times their standard errors}.     This is the memory term $-G^*\barOops^*$ of \eqref{e:TargetBiasConst-gen},  which is present because $\nabla b\,(\theta^*)\neq0$ (\Cref{t:tradeoff}).

\textit{The tamed washout filter:}   in each of the three rows of \Cref{tab:PI} with the state-dependent gain and the filter,  the mean error of $K_p$ is smaller in magnitude than two standard errors,  so that no bias is detected.     For zig-zag and antithetic exploration the filter reduces the mean error by a factor of ten or more,  and leaves the standard deviation unchanged.
\end{revblock}
\Cref{fig:PIintro}~(b) and (c) show the effect of the filter for i.i.d.\ exploration in a single run.

\section{Conclusions}
\label{s:conclusions}

\begin{newrevblock}
It may not be widely recognized that the estimates obtained from 1SPSA are in general divergent.     The SA research community may also not be aware of the benefits of the washout filter in terms of acceleration,  nor of its potential downfall:   the lack of stability guarantees.     This paper has demonstrated that there is indeed a free lunch:   the combination of a state-dependent exploration gain and a novel version of the washout filter results in global stability and a vanishingly small error,  with Polyak--Ruppert covariance and asymptotic bias both of order $\eb^2$.
\end{newrevblock}

Several directions remain open.
\begin{romannum}
\item \textit{The step-size cap.}    The bounds uniform in $\eb$ require $\alpha_0\le c_\alpha\eb^2$,  for 1SPSA and for the filter alike,  because the Lipschitz constant of the update is of order $1/\eb$.    A gain that is flat near the optimizer may allow a local relaxation.

\item \textit{Deterministic exploration.}    1SPSA with deterministic  (quasi-stochastic)  probing is ESC in its simplest form \cite{laumey22d},  and the washout filter originates there.     Extension of the present theory to that setting is the subject of a companion paper.

\item \textit{Tracking} a time-varying optimizer,  as in many applications of ESC,  requires a step-size that does not vanish;   the stability theory and the bounds for constant step-size make 1SPSA with the filter a natural candidate.

\item \textit{Noisy observations},  for which the one-point structure of the algorithm is designed.

\item \textit{Non-convex objectives} for which the mean flow is not globally asymptotically stable.    Global optimization of such objectives is the subject of \cite{konmey26a}.     For 1SPSA a theory is \rev{needed for rates of convergence of the running minimum}.
\end{romannum}

\appendices
\crefalias{section}{appendix}\crefalias{subsection}{appendix}\crefalias{subsubsection}{appendix}

\section{Preliminaries}
\label{s:AppPrelim}

\wham{Proof map:}
\Cref{s:AppPrelim} contains preliminaries,  and the proofs of \Cref{t:diverge,t:Lip_qSGD} and \Cref{t:A*}.
\Cref{s:AppPoisson} solves Poisson's equation,  and \Cref{s:AppCorrected} verifies the assumptions of the results cited from \cite{laukonmey25a,laumey24a}.
\Cref{t:1SPSAconv} is proved in \Cref{s:AppMoments},  \Cref{t:accel} in \Cref{s:AppAveraging},  and \Cref{t:bias} in \Cref{s:AppBudgetSec},  which also contains the proofs for \Cref{s:uniform}.
\Cref{s:AppExamples} contains the proofs for the examples.

Throughout the appendices, $\eb\in(0,\ebar]$,  constants $c,C$ are as specified in \Cref{s:setting_SA}  (independent of $\eb$ unless subscripted),   and
$\xi=\qsaprobe(\phi)$ denotes the probe attached to the chain state $\phi$.
Write $\tiltheta_k = \theta_k - \theta^*$.

\subsection{Step-size estimates}
\label{s:AppSteps}

\begin{lemma}[Step-sizes]
\label[lemma]{t:pr-steps}
Assume (A1) with $\alpha_0\in(0,1]$ and $\rho\in[0,1)$. Then:
\begin{romannum}
\item $1\le\alpha_k/\alpha_{k+1}\le2^\rho$, and
$\alpha_k/\alpha_{k+1}-1\le\min\{\rho/k,\,2\rho\alpha_{k+1}\}$. In particular
$0\le\alpha_k-\alpha_{k+1}\le2\rho\,\alpha_{k+1}^2$.
\item For every $\gamma>0$ there is $C_\gamma$, independent of $\alpha_0$, such that
\begin{equation}
 \frac{\alpha_j}{\alpha_k}\le C_\gamma\,e^{\gamma(\SAtime_k-\SAtime_j)},\qquad 1\le j\le k.
 \label{e:step-ratio}
\end{equation}
\item For every $c>0$ and $p\ge0$ there is $C$, independent of $\alpha_0$, such that for $k\ge1$
\begin{equation}
 \sum_{j=1}^k e^{-c(\SAtime_k-\SAtime_j)}\alpha_j^{1+p}\le C\alpha_k^p,
 \qquad
 \sum_{j=k}^\infty e^{-c(\SAtime_j-\SAtime_k)}\le \frac C{\alpha_k}.
 \label{e:conv}
\end{equation}
\item With constants depending on $\alpha_0$ and $\rho$: $\sum_{k=1}^n\alpha_k\le C n\alpha_n$,
$\ \sum_{k=1}^n\alpha_k^{3/2}\le C\bigl(\sqrt{n\alpha_n}+n\alpha_n^{3/2}\bigr)$,
$\ 1+\log(n+1)\le C\sqrt{n\alpha_n}$, and $\SAtime_k\ge c\,k^{1-\rho}$.
\end{romannum}
\end{lemma}

\begin{proof}
The lemma collects elementary consequences of  \eqref{e:stepsize};  each part is proved in turn.

\whamrm{(i)} If $\alpha_{k+1}=\alpha_k$ there is nothing to prove. Otherwise
$\alpha_{k+1}=(k+1)^{-\rho}$ and $\alpha_k\le k^{-\rho}$, so
$\alpha_k/\alpha_{k+1}\le(1+1/k)^\rho$. This is at most $2^\rho$, and at most $1+\rho/k$ by
Bernoulli's inequality, $(1+x)^r\le1+rx$ for $x\ge-1$ and $0\le r\le1$. Also
$1/k\le2/(k+1)\le2(k+1)^{-\rho}=2\alpha_{k+1}$.

\whamrm{(ii)} A decrease at $i$ has $\log(\alpha_i/\alpha_{i+1})\le\rho/i=\rho\alpha_{i+1}(i+1)^\rho/i\le\rho2^\rho i^{\rho-1}\alpha_{i+1}$.
Since $\rho<1$ there is $i_\gamma$, depending only on $(\gamma,\rho)$, with $\rho2^\rho i^{\rho-1}\le\gamma$ for $i\ge i_\gamma$. Summing
over $i=j,\dots,k-1$, the terms with $i\ge i_\gamma$ contribute at most $\gamma\sum\alpha_{i+1}=\gamma(\SAtime_k-\SAtime_j)$ and the terms with $i<i_\gamma$ at most $\rho\sum_{i<i_\gamma}1/i$.

\whamrm{(iii)} Factor out $\alpha_k^p$ and use \eqref{e:step-ratio} with $p\gamma=c/2$:
the first sum is at most $C\alpha_k^p\sum_{j\le k}\alpha_je^{-(c/2)(\SAtime_k-\SAtime_j)}$. As
$\SAtime_j-\SAtime_{j-1}=\alpha_j\le1$, this sum is at most
$e^{c/2}\int_0^{\SAtime_k}e^{-(c/2)(\SAtime_k-t)}dt\le 2e^{c/2}/c$. For the second sum write
$1=\alpha_j\cdot\alpha_j^{-1}$ and use
\eqref{e:step-ratio} with $\gamma=c/2$ for $\alpha_k/\alpha_j$ ($j\ge k$); the resulting sum
$\sum_{j\ge k}\alpha_je^{-(c/2)(\SAtime_j-\SAtime_k)}$ is at most $1+\int_{\SAtime_k}^\infty e^{-(c/2)(t-\SAtime_k)}dt$.

\whamrm{(iv)} Since $\alpha_0\le 1$, $\alpha_n\ge\alpha_0n^{-\rho}$, so $n\alpha_n\ge\alpha_0n^{1-\rho}$ and
$\sum_{k\le n}k^{-\rho}\le n^{1-\rho}/(1-\rho)$ gives the first bound. The sum of $k^{-3\rho/2}$ is
$O(n^{1-3\rho/2})$ if $3\rho/2<1$, $O(1+\log n)$ if $3\rho/2=1$, and bounded otherwise; each of these is at most $C(\sqrt{n\alpha_n}+n\alpha_n^{3/2})$ because $\sqrt{n\alpha_n}\ge\sqrt{\alpha_0}\,n^{(1-\rho)/2}$ grows polynomially.
Finally $\SAtime_k=\sum_{j\le k}\alpha_j\ge\alpha_0 k^{1-\rho}$.
\end{proof}

\subsection{Probe moments}

\begin{lemma}[Probe moments]
\label[lemma]{t:probe-moments}
The two exploration models i.i.d.\ exploration and zig-zag exploration satisfy the moment conditions of (A3):   in both models $\Expect[\qsaprobe_k]=0$,
$\Expect[\qsaprobe_k\qsaprobe_k^\transpose]=\Sigmaqsa$, and all third moments of
$\qsaprobe_k$ vanish: $\Expect[\qsaprobe_{k,i}\qsaprobe_{k,j}\qsaprobe_{k,l}]=0$ for
$1\le i,j,l\le d$. Consequently,  for every exploration sequence satisfying (A3) and $\Phi\sim\uppi$,
$\Expect[\qsaprobe(\Phi)\qsaprobe(\Phi)^\transpose M\qsaprobe(\Phi)]=0$ for every $d\times d$ matrix $M$.
\end{lemma}

\begin{proof}
In i.i.d.\ exploration, $\qsaprobe_k=W_k$ and the claims are the moment conditions imposed on the innovations. In
zig-zag exploration, $\qsaprobe_k=\zsigma(W_k-W_{k-1})$ with $W_k,W_{k-1}$ i.i.d., so
$\qsaprobe_k$ and $-\qsaprobe_k$ have the same law and every odd moment vanishes; the covariance
is $2\zsigma^2\Sigma_W$. The $i$-th entry of $\qsaprobe_k\qsaprobe_k^\transpose M\qsaprobe_k$ is
$\sum_{j,l}M_{jl}\qsaprobe_{k,i}\qsaprobe_{k,j}\qsaprobe_{k,l}$, a linear combination of third
moments.
\end{proof}

In zig-zag exploration the third-moment condition on $W_k$ is therefore not needed for this lemma;   it is used in the proof of \Cref{t:bias}.

\subsection{Proof of  \texorpdfstring{\Cref{t:Lip_qSGD}}{the regularity proposition}}
\label{s:AppReg}

Let $L_{\Obj}$ and $L_H$ be Lipschitz constants of $\nabla\Obj$ and $\nabla^2\Obj$.
One growth bound is recorded first,  for use in the stability proofs:   with
\begin{equation}
U(\theta) \eqdef 1+\Obj(\theta)-\Obj(\theta^{\opt}),
\label{e:Udef}
\end{equation}
there are constants with
\begin{equation}
c(1+\norm{\theta}^2)\le U(\theta)\le C(1+\norm{\theta}^2)\,,
\
\norm{\nabla U(\theta)}\le C\sqrt{U(\theta)} \,.
\label{e:Ubounds}
\end{equation}
Indeed,  since $\nabla\Obj$ is $L_{\Obj}$-Lipschitz,
$\Obj(\theta')\le\Obj(\theta)+\nabla\Obj(\theta)^\transpose(\theta'-\theta)+\tfrac{L_{\Obj}}2\norm{\theta'-\theta}^2$
for all $\theta,\theta'$. With $\theta'=\theta-L_{\Obj}^{-1}\nabla\Obj(\theta)$ and $\Obj(\theta')\ge\Obj(\theta^{\opt})$ (as $\theta^\opt$ is a global minimizer by (A2)),
this gives $\norm{\nabla\Obj(\theta)}^2/(2L_{\Obj})\le\Obj(\theta)-\Obj(\theta^{\opt})$;  with $\theta^{\opt}$ in place
of $\theta$ and $\theta$ in place of $\theta'$, and $\nabla\Obj(\theta^{\opt})=0$, it gives
$\Obj(\theta)-\Obj(\theta^{\opt})\le\tfrac{L_{\Obj}}2\norm{\theta-\theta^{\opt}}^2$. The coercivity bound in (A2) then gives $U(\theta)\ge1+\delta^2\norm{\theta}^2/(2L_{\Obj})$ for $\norm{\theta}\ge\delta^{-1}$,  and \eqref{e:Ubounds} follows.
Note also,  from (A5)(i) and \eqref{e:Ubounds},
\begin{equation}
|\Obj(\theta)| \le C\, b(\theta)^2\,, \qquad \norm{\nabla\Obj(\theta)}\le C\, b(\theta) \,.
\label{e:Objb}
\end{equation}

\begin{proof}[Proof of \Cref{t:Lip_qSGD}]
The proposition is proved by exhibiting the decomposition (ii) first,  and reading off (i) and (iii) from it.

\whamrm{Step 1:  the decomposition (ii).}
Adding and subtracting $\Obj(\theta)$ in \eqref{e:f1SPSA} and using
$\Obj(\theta+\upepsilon_\theta\xi)-\Obj(\theta)=\upepsilon_\theta\xi^\transpose\int_0^1\nabla\Obj(T_t(\theta))\,dt$,
with $T_t(\theta)\eqdef\theta+t\,\upepsilon_\theta\xi$,
gives \eqref{e:f_decomp}.
Since $\upepsilon_\theta=\eb\,b(\theta)\le C(1+\norm{\theta})$ by (A5)(i) with $\eb\le1$,  and the probes are bounded, $\norm{T_t(\theta)}\le C(1+\norm{\theta})$, so $\norm{f_1(\theta,\phi)}\le C(1+\norm{\theta})$ by \eqref{e:Objb}. The Jacobian of the integrand defining $f_1$ is $\nabla^2\Obj(T_t(\theta))[I+t\xi\nabla\upepsilon(\theta)^\transpose]$ with $\norm{\nabla\upepsilon(\theta)}=\eb\norm{\nabla b(\theta)}\le C_b$ by (A5)(ii); both factors are bounded and Lipschitz in $\theta$ (using (A2) and $\norm{\nabla^2b}\le C_b$), which gives the statements on $f_1$.
The first term of the decomposition equals $-\xi\,\Obj(\theta)/(\eb\,b(\theta))$. By \eqref{e:Objb} and (A5)(ii), the gradient and the Hessian of $\Obj/b$ are bounded by $C$ and $C/b\le C$, respectively, which gives the claims on the first term,   and thereby the bounds \eqref{e:fLip} of (i).

\whamrm{Step 2: the Taylor expansions (iii).}
The identities \eqref{e:f_Taylor} and \eqref{e:meanflow_fTaylor} follow from two applications of the fundamental theorem of calculus:  for $\theta\in\Re^d$,
\begin{align}
\Obj(\theta+\upepsilon_\theta\qsaprobe)
&=
\Obj(\theta) + \upepsilon_\theta \int^1_0 \qsaprobe^\transpose \nabla \Obj(\theta+\upepsilon_\theta\qsaprobe t)  \, dt
\label{e:first_mvt}
\\
\!\!\!
\nabla \Obj(\theta+\upepsilon_\theta\qsaprobe t)
&=
\nabla \Obj(\theta) + t \upepsilon_\theta  \int^1_0 \nabla^2
 \Obj(\theta+\upepsilon_\theta \qsaprobe t r) \qsaprobe \, dr
\label{e:second_mvt}
\end{align}
Upon substituting \eqref{e:second_mvt} into \eqref{e:first_mvt} and adding and subtracting $\half \upepsilon_\theta^2 \qsaprobe^\transpose \nabla^2 \Obj(\theta) \qsaprobe$,  we obtain \eqref{e:f_Taylor} with
\[
\Deltaf(\theta,\qsaprobe)
=
-\qsaprobe \upepsilon_\theta \iint    \qsaprobe^\transpose [\nabla^2 \Obj(\theta+\upepsilon_\theta\qsaprobe t r) - \nabla^2 \Obj(\theta)] \qsaprobe\,  t  \, dr \, dt
\]
and \eqref{e:meanflow_fTaylor} follows on taking expectations of \eqref{e:f_Taylor}:  the first term has zero mean,  and the third vanishes by \Cref{t:probe-moments} with $M = \nabla^2\Obj\,(\theta)$.
The bounds \eqref{e:barbf_bdds} follow from the representation for $\Deltaf$,  the Lipschitz assumption on $\nabla^2 \Obj$ (which gives the factor $\upepsilon_\theta^2$),  and boundedness of $\nabla^2\Obj$ (which gives the factor $\upepsilon_\theta$).

\whamrm{Step 3:  the Jacobian bound for $\Deltabarf$.}
Taking expectations in \eqref{e:f_decomp} and using \Cref{t:probe-moments},
$\Deltabarf(\theta)=-\Expect_\uppi\bigl[\xi\xi^\transpose\int_0^1[\nabla\Obj(T_t(\theta))-\nabla\Obj(\theta)]dt\bigr]$.
Differentiating,
\[
 \begin{aligned}
 \partial_\theta \Deltabarf(\theta)=-\Expect_\uppi\Bigl[\xi\xi^\transpose\!\!\int_0^1\bigl[&\nabla^2\Obj(T_t(\theta))-\nabla^2\Obj(\theta)\\
 &+t\nabla^2\Obj(T_t(\theta))\xi\nabla\upepsilon(\theta)^\transpose\bigr]dt\Bigr].
 \end{aligned}
\]
The Hessian difference is at most $L_Ht\upepsilon_\theta\norm{\xi}$ and $\norm{\nabla\upepsilon(\theta)}\le C\eb$, so $\norm{\partial_\theta \Deltabarf(\theta)}\le C(\upepsilon_\theta+\eb)\le 2C\upepsilon_\theta$ for all $\theta$,  since $b\ge1$.
\end{proof}

\subsection{Proof of  \texorpdfstring{\Cref{t:A*}}{the root lemma}}
\label{s:AppRoot}

The gradient lower bound established first is used repeatedly:
\begin{equation}
 \begin{gathered}
 \norm{\nabla\Obj(\theta)}\ge c\norm{\theta-\theta^{\opt}}\quad(\theta\in\Re^d),
 \\
 c\norm{\theta-\theta^{\opt}}^2\le\Obj(\theta)-\Obj(\theta^{\opt})\le C\norm{\theta-\theta^{\opt}}^2 .
 \end{gathered}
 \label{e:gradient-lower}
\end{equation}
Near $\theta^{\opt}$ the Hessian is uniformly positive definite by (A4); integrating it along the segment from $\theta^{\opt}$ gives the first bound there. For $\norm{\theta}\ge\max\{\delta^{-1},\norm{\theta^{\opt}}\}$, (A2) gives it with $c=\delta/2$ since $\norm{\theta-\theta^{\opt}}\le2\norm{\theta}$. On the compact region between, the continuous ratio $\norm{\nabla\Obj}/\norm{\theta-\theta^{\opt}}$ has a positive minimum because by (A4) $\theta^{\opt}$ is the only stationary point. The quadratic bounds follow from the first bound and the inequalities established before \eqref{e:Ubounds}.

\begin{proof}[Proof of \Cref{t:A*}]
The proof constructs the root by a contraction argument,  then verifies the properties of the linearization and of the Lyapunov function.

\whamrm{Step 1: a root near $\theta^{\opt}$.} Let $H_0=\nabla^2\Obj(\theta^{\opt})>0$, $M=\Sigmaqsa H_0$, and $\clT_{\textup{fix}}(\theta)=\theta+M^{-1}\barf(\theta)$. By \Cref{t:Lip_qSGD},
\[
 \begin{gathered}
 \partial_\theta\clT_{\textup{fix}}(\theta)=M^{-1}\bigl[-\Sigmaqsa(\nabla^2\Obj(\theta)-H_0)+\partial_\theta \Deltabarf(\theta)\bigr],
 \\
 \norm{\clT_{\textup{fix}}(\theta^{\opt})-\theta^{\opt}}=\norm{M^{-1}\Deltabarf(\theta^{\opt})}\le C\eb^2 ,
 \end{gathered}
\]
since $\nabla\Obj(\theta^{\opt})=0$ and $\upepsilon(\theta^\opt)\le C\eb$. On the closed ball $\mathcal N=\{\theta:\norm{\theta-\theta^{\opt}}\le r\}$, with $r>0$ chosen so small that the first term of the Jacobian has norm at most $1/4$ by continuity of $\nabla^2\Obj$, and the second at most $1/4$ for $\eb$ small. Take $\eb$ so small that $C\eb^2\le r/2$. Then $\clT_{\textup{fix}}$ maps $\mathcal N$ into itself and is a contraction with constant $1/2$; its fixed point $\theta^*$ is a root of $\barf$, and $d_*\le\norm{\clT_{\textup{fix}}(\theta^*)-\clT_{\textup{fix}}(\theta^{\opt})}+\norm{\clT_{\textup{fix}}(\theta^{\opt})-\theta^{\opt}}\le\tfrac12d_*+C\eb^2$, which gives \eqref{e:root}.

\whamrm{Step 2: the Jacobian.} By \Cref{t:Lip_qSGD}, $A^*=-\Sigmaqsa\nabla^2\Obj(\theta^*)+\partial_\theta \Deltabarf(\theta^*)=-\Sigmaqsa H_0+O(d_*)+O(\eb)=-\Sigmaqsa H_0+O(\eb)$. The matrix $-\Sigmaqsa H_0$ is similar to the symmetric negative definite matrix $-\Sigmaqsa^{1/2}H_0\Sigmaqsa^{1/2}$, so $A^*$ is Hurwitz and $\norm{G^*}\le C$ for $\eb$ small.

\whamrm{Step 3: remainder bounds and uniqueness.} The root $\theta^*$ is bounded uniformly in $\eb$. Uniqueness is proved with the Lyapunov function of \Cref{t:pr-lyap} below: by \eqref{e:V1drift}, any root satisfies $V_1=0$ and hence equals $\theta^*$. Finally, $q(0)=0$ and $\partial_xq(0)=0$, and the Jacobian of $\barf$ is globally Lipschitz with a constant independent of $\eb$:   the dominant term of \eqref{e:f_decomp} has $\uppi$-mean zero for every $\theta$,  so $\barf=\Expect_\uppi[f_1(\cdot,\Phi)]$ and $\partial_\theta\barf=\Expect_\uppi[\partial_\theta f_1(\cdot,\Phi)]$,  which is Lipschitz uniformly in $\eb$ by \Cref{t:Lip_qSGD}(ii).  Hence $\norm{\partial_xq(x)}\le C\norm{x}$; integrating along segments gives \eqref{e:qbounds}.
Exponential asymptotic stability of the mean flow is immediate from \Cref{t:pr-lyap}.
\end{proof}

\begin{lemma}[Lyapunov function about the root]
\label[lemma]{t:pr-lyap}
Assume (A2)--(A4), (A5)(i)--(ii) and let $\eb\le\ebar$. Let
\begin{equation}
 V_1(\theta)=\Obj(\theta)-\Obj(\theta^*)-\nabla\Obj(\theta^*)^\transpose(\theta-\theta^*),\qquad u=\norm{\theta-\theta^*}.
 \label{e:V1def}
\end{equation}
There are $c_V,C_V>0$ independent of $\eb$ such that
\begin{equation}
 c_Vu^2\le V_1(\theta)\le C_Vu^2,\qquad c_Vu\le\norm{\nabla V_1(\theta)}\le C_Vu,
 \label{e:V1bounds}
\end{equation}
and, with $c>0$ independent of $\eb$,
\begin{equation}
 \nabla V_1(\theta)^\transpose\barf(\theta)\le-cV_1(\theta)\qquad(\theta\in\Re^d).
 \label{e:V1drift}
\end{equation}
\end{lemma}

\begin{proof}
The function $V_1$ corrects $\Obj$ for the mismatch between $\theta^*$ and $\theta^\opt$;   both halves of the proof quantify that correction.

\whamrm{Step 1: the bounds \eqref{e:V1bounds}.}
Near $\theta^*$ the Hessian of $\Obj$ is uniformly positive definite by (A4) and \eqref{e:root}; integrating it along the segment from $\theta^*$ to $\theta$ (where $V_1$ and $\nabla V_1$ vanish at $\theta^*$) gives both lower bounds in a ball of fixed radius $r_0$, and the upper bounds hold everywhere because $\nabla\Obj$ is Lipschitz. For $u\ge r_0$ take $\eb$ so small that $d_*/u\le d_*/r_0$ is small. By \eqref{e:gradient-lower} and $\norm{\nabla\Obj(\theta^*)}\le L_{\Obj} d_*$,
\[
 \begin{gathered}
 V_1(\theta)\ge c(u-d_*)^2-Cd_*^2-L_{\Obj} d_*u,
 \\
 \norm{\nabla V_1(\theta)}\ge c(u-d_*)-L_{\Obj} d_*,
 \end{gathered}
\]
and dividing by $u^2$ and $u$ gives positive lower bounds, which proves \eqref{e:V1bounds}.

\whamrm{Step 2: the drift \eqref{e:V1drift}.}
Subtracting the identity \eqref{e:meanflow_fTaylor} at $\theta^*$ from the same identity at $\theta$, and using $\barf(\theta^*)=0$,
$\barf(\theta)=-\Sigmaqsa\nabla V_1(\theta)+\Deltabarf(\theta)-\Deltabarf(\theta^*)$. On a fixed ball about $\theta^*$, $\norm{\Deltabarf(\theta)-\Deltabarf(\theta^*)}\le C\eb u$ by the Jacobian bound of \Cref{t:Lip_qSGD}; outside it, \eqref{e:barbf_bdds} with (A5)(i) gives $\norm{\Deltabarf(\theta)}\le C\eb(1+\norm{\theta})\le C\eb u$ and likewise for $\theta^*$. Hence, by \eqref{e:V1bounds},
\[
 \nabla V_1^\transpose\barf\le-\bigl(\lambdamin(\Sigmaqsa)-C\eb\bigr)\norm{\nabla V_1}^2\le-cV_1
\]
for $\eb$ small. In particular a root of $\barf$ must satisfy $V_1=0$, that is $\theta=\theta^*$.
\end{proof}

\subsection{Geometric ergodicity}
\label{s:AppErgodic}

The citations to \cite{laukonmey25a,borchedevkonmey25} require that $\bfPhi$ be a geometrically ergodic Markov chain satisfying the drift condition \textbf{(DV3)}:
for  functions $V\colon\state\to\Re_+$,  $ W\colon\state\to [1, \infty)$,
a small set $C$, $b>0$ and all $x\in\state$,
\begin{equation}
\Expect\bigl[  \exp\bigr(  V(\Phi_{k+1})      \bigr) \mid \Phi_k=x \bigr]
\le  \exp\bigr(  V(x)  - W(x) +  b \ind_C(x)  \bigl)
\label{e:DV3}
\end{equation}
The situation here is as simple as possible:

\begin{lemma}
\label[lemma]{t:smallset}    Suppose that (A3) holds.   Then the chain $\bfPhi$ is $\psi$-irreducible and aperiodic,  every measurable subset of $\state$ is small,  and \eqref{e:DV3} holds with  $V\equiv0$, $W\equiv1$, $C=\state$ and $b=1$.    The two exploration models satisfy (A3):    $P=\uppi$ under i.i.d.\ exploration,  and $P^2 = \uppi$ under zig-zag exploration  (each row of the two-step kernel is the invariant measure).
\end{lemma}

\begin{proof}
Under i.i.d.\ exploration,  $\Phi_{n+1}=W_{n+1}$ is independent of $\Phi_n$ with law $\uppi_W$,  so $P(x,\cdot)=\uppi_W=\uppi$.
Under zig-zag exploration,  $\Phi_n = (W_{n-1};W_n)$ and $\Phi_{n+2}=(W_{n+1};W_{n+2})$ is independent of $\Phi_n$ with law $\uppi_W\otimes\uppi_W=\uppi$,  so $P^2(x,\cdot)=\uppi$.
Either identity is far stronger than uniform ergodicity.   For a general chain satisfying (A3),  the bound \eqref{e:unif-erg} states that $P^k(\phi,\,\cdot\,)$ converges to $\uppi$ in total variation,  uniformly in $\phi$;   this implies $\uppi$-irreducibility and aperiodicity,  and it is equivalent to the state space $\state$ being small  \cite[Thm.~16.0.2]{MT},  so that every measurable subset is small.   With $V\equiv0$, $W\equiv1$, $C=\state$, $b=1$,  both sides of \eqref{e:DV3} equal $1\le \exp(0-1+1)$.
\end{proof}

\begin{lemma}
\label[lemma]{t:DV3holds}
Suppose that the assumptions of \Cref{t:Lip_qSGD} hold.   Then the assumptions of  \cite[Sec.~2]{laukonmey25a}  on the pair $(f,\bfPhi)$ hold for each fixed $\eb\in(0,\ebar]$:
the chain satisfies (DV3) as in \Cref{t:smallset};
$f(\cdot,x)$ is Lipschitz with constant $\ell(x)\equiv C/\eb$ independent of $x$,  so the ratio condition  $\lim_{r\to\infty}\sup_x \ell(x)/\max\{r,W(x)\}=0$ holds trivially;
and $\partial_\theta f(\cdot,x)$ is Lipschitz by \Cref{t:Lip_qSGD}.
Consequently the function $v_+$ of \cite[Eq.~(35)]{laukonmey25a} is constant,  and the Lyapunov function $\clV(\theta,x)$ used there reduces,  up to constant factors,  to
$\clV(\theta) = 1+\norm{\theta}^4$.
\end{lemma}

\begin{proof}
Each assertion was established above:  (DV3) in \Cref{t:smallset},  the Lipschitz bounds in \Cref{t:Lip_qSGD}.
With $V\equiv0$ and $W\equiv1$,  $v_+(x) = \Expect[\exp(V(\Phi_{k+1})+\epsy_0W(\Phi_k))\mid\Phi_k=x] = e^{\epsy_0}$,  a constant.
\end{proof}

\subsection{The equivalent form of (A4)}

\begin{lemma}
\label[lemma]{t:A4equiv}
Suppose (A2) holds.   Then (A4) holds if and only if  $\theta^\opt$ is the unique stationary point of $\Obj$ and $\nabla^2\Obj\,(\theta^\opt)>0$.
\end{lemma}

\begin{proof}
Necessity is immediate:  global asymptotic stability of the gradient flow rules out any second stationary point,  and positive definiteness of the Hessian is part of (A4).

For sufficiency,  suppose $\theta^\opt$ is the unique stationary point and $\nabla^2\Obj(\theta^\opt)>0$.    By (A2) $\Obj$ has a global minimizer,  which is a stationary point and hence equal to $\theta^\opt$;  so $\Obj(\theta')\ge\Obj(\theta^\opt)$ for all $\theta'$,  which is the inequality used to derive \eqref{e:Ubounds}.
The proof of \eqref{e:gradient-lower} used (A4) only through these properties,  so \eqref{e:gradient-lower} is available.    Combining its two parts yields the Polyak--{\L}ojasiewicz inequality
$\norm{\nabla\Obj(\theta)}^2 \ge c\,[\Obj(\theta)-\Obj(\theta^\opt)]$.
Along any solution of the gradient flow,
$\ddt\,[\Obj(\odestate_t)-\Obj(\theta^\opt)] = -\norm{\nabla\Obj(\odestate_t)}^2 \le -c\,[\Obj(\odestate_t)-\Obj(\theta^\opt)]$,
so $\Obj(\odestate_t)-\Obj(\theta^\opt)$ decays exponentially.    The two-sided quadratic bounds in \eqref{e:gradient-lower} convert this into
$\norm{\odestate_t-\theta^\opt}\le Ce^{-ct/2}\norm{\odestate_0-\theta^\opt}$,
which is global exponential asymptotic stability.
\end{proof}

\subsection{Proof of  \texorpdfstring{\Cref{t:diverge}}{the divergence proposition}}
\label{s:AppDiverge}

With $\Obj(\theta)=\theta^2$ and $\qsaprobe_{n+1}^2=1$,
\[
\qsaprobe_{n+1}\,\Obj(\theta_n+\epsy_n\qsaprobe_{n+1})/\epsy_n
= \qsaprobe_{n+1}\theta_n^2/\epsy_n + 2\theta_n + \epsy_n\qsaprobe_{n+1}\,,
\]
so the recursion \eqref{e:1SPSA} reads
\begin{equation}
\theta_{n+1} = (1-2\alpha_{n+1})\,\theta_n - \alpha_{n+1}\,\qsaprobe_{n+1}\Bigl( \frac{\theta_n^2}{\epsy_n} + \epsy_n \Bigr).
\label{e:quadrecursion}
\end{equation}

\whamrm{(i)}
The claim is proved by induction:   if  $|\theta_n|\ge 3\epsy_n/\alpha_{n+1}$,  then  $|\theta_{n+1}|\ge2|\theta_n|$ and  $|\theta_{n+1}|\ge 3\epsy_{n+1}/\alpha_{n+2}$.
From \eqref{e:quadrecursion},  $|1-2\alpha_{n+1}|\le1$ and $\qsaprobe_{n+1}^2=1$,
\[
\begin{aligned}
|\theta_{n+1}| &\ge \alpha_{n+1}\Bigl(\frac{\theta_n^2}{\epsy_n}+\epsy_n\Bigr) - |\theta_n|
\\
&\ge |\theta_n|\Bigl( \frac{\alpha_{n+1}|\theta_n|}{\epsy_n} - 1 \Bigr)
\;\ge\; 2|\theta_n|\,,
\end{aligned}
\]
regardless of the sign of $\qsaprobe_{n+1}$.    Moreover
$|\theta_{n+1}|\ge 2|\theta_n| \ge 6\epsy_n/\alpha_{n+1} \ge 3\epsy_{n+1}/\alpha_{n+2}$
by the ratio hypothesis,  completing the induction.

\whamrm{(ii)}
The scheme of the proof:   on the event that finitely many probes take prescribed signs,  the magnitude $|\theta_k|$ obeys a deterministic recursion with quadratic growth,  which reaches the doubling threshold of part (i) in finitely many steps.

\whamrm{Step 1: the forced-sign dynamics.}
Fix $m$ (determined in Step 3) and consider the event  $\clA_m$  on which  $\qsaprobe_{k+1} = -\mathrm{sign}(\theta_k)$ for $k=0,1,\dots,m-1$,  with the convention  $\mathrm{sign}(0)=1$.
Each constraint has probability $1/2$ and the probes are i.i.d.,  so $\Prob(\clA_m) = 2^{-m}>0$.
On $\clA_m$,  for  $\theta_k\ge0$   (the case $\theta_k<0$ is symmetric),
\[
\begin{aligned}
\theta_{k+1} &= \theta_k - 2\alpha_{k+1}\theta_k + \alpha_{k+1}\Bigl(\frac{\theta_k^2}{\epsy_k}+\epsy_k\Bigr)
\\
&= \theta_k + \frac{\alpha_{k+1}}{\epsy_k}\,\bigl(\theta_k - \epsy_k\bigr)^2 \;\ge\;\theta_k \ge 0 .
\end{aligned}
\]
Thus  $u_k \eqdef |\theta_k|$ is nondecreasing,  with
$u_{k+1} = u_k + (\alpha_{k+1}/\epsy_k)(u_k-\epsy_k)^2$,
a deterministic recursion given $u_0 = |\theta_0|$.

\whamrm{Step 2:  the iterates enter the quadratic-growth regime.}
If $u_0=0$ then $u_1 = \alpha_1\epsy_0>0$,  so $u_k\ge u_1>0$ for all $k\ge1$ in every case.    Since $\epsy_k\downarrow0$,  there is $k_0$ with $\epsy_k\le u_1/2 \le u_k/2$ for $k\ge k_0$,  whence
$u_{k+1}\ge u_k + \tfrac14(\alpha_{k+1}/\epsy_k)\,u_1^2$ for $k\ge k_0$;   by the hypothesis $\sum_k\alpha_{k+1}/\epsy_k=\infty$,   $u_k$ exceeds $\max\{1, u_1\}$ at some finite $k_1\ge k_0$,  and then $\epsy_k\le u_k/2$ and $u_k\ge1$ persist by monotonicity,  giving
\begin{equation}
u_{k+1} \;\ge\; u_k\bigl( 1 + c_k u_k \bigr) \,, \qquad c_k \eqdef \frac{\alpha_{k+1}}{4\epsy_k}\,,\qquad k\ge k_1 .
\label{e:quadregime}
\end{equation}

\whamrm{Step 3:  the threshold is reached.}
We claim there is a finite $m\ge k_1$ with  $u_m \ge 4\epsy_m/\alpha_{m+1} > 3\epsy_m/\alpha_{m+1}$.
Let $v_k = 1/u_k$;   by \eqref{e:quadregime},  $v_{k+1}\le v_k^2/(v_k+c_k)$,  so
\[
v_k - v_{k+1} \;\ge\; \frac{ v_k c_k}{v_k + c_k}
\;\ge\; \frac{c_k}{2} \qquad \textit{whenever } c_k \le v_k .
\]
If  $c_k \le v_k$ held for every $k\ge k_1$,  then  $v_n \le v_{k_1} - \tfrac12\sum_{k=k_1}^{n-1}c_k \to -\infty$   as $n\to\infty$,   which is impossible since $v_n>0$.
Hence  $c_m > v_m$ for some finite $m$,   that is  $u_m > 1/c_m = 4\epsy_m/\alpha_{m+1}$,  proving the claim.

\whamrm{Step 4: conclusion.}
The time $m$ of Step 3 is determined by the recursion of Step 1,  hence nonrandom given $u_0=|\theta_0|$.    If $\theta_0$ is random,  use the event $\{\theta_0=0\}$ if it has positive probability (by Step 2);   otherwise pick $r>0$ with $\Prob(|\theta_0|\ge r)>0$.    Since $u_k$ is nondecreasing,  $u_1\ge\max\{r,\;\ind\{u_0=0\}\alpha_1\epsy_0\}$,  and inspection of Steps 2--3 shows that $k_0$, $k_1$ and $m$ admit deterministic upper bounds that depend on $u_0$ only through this lower bound on $u_1$:   $k_0$ is the first $k$ with $2\epsy_k$ below the bound,  $k_1$ is bounded through the divergent sum in Step 2,  and $m$ is at most the first $n$ with $\sum_{k_1}^{n}c_k\ge2$,  using $v_{k_1}\le1$.    So one $m$ serves on the event $\{|\theta_0|\ge r\}$.
On $\clA_m$,  part (i) applies from time $m$,   so  $|\theta_n|\ge2^{\,n-m}|\theta_m|\to\infty$.
Therefore  $\Prob\bigl(\lim_n|\theta_n|=\infty\bigr)\ge 2^{-m}\,\Prob(|\theta_0|\ge r)>0$.

\whamrm{(iii)}
With $\epsy_n\equiv\eb$ and $x_n\eqdef\theta_n/\eb$,  \eqref{e:quadrecursion} reads $x_{n+1} = x_n - \alpha_{n+1}\qsaprobe_{n+1}(x_n+\qsaprobe_{n+1})^2$.
Suppose $|x_n|\le1$.    If $\qsaprobe_{n+1}=1$,  then $x_{n+1}\le x_n\le 1$ and
$x_{n+1}+1 = (x_n+1)\bigl(1-\alpha_{n+1}(x_n+1)\bigr)\ge0$,
since $0\le\alpha_{n+1}(x_n+1)\le 2\alpha_{n+1}\le1$.    The case $\qsaprobe_{n+1}=-1$ follows by symmetry,  so $|x_{n+1}|\le1$.

\whamrm{(iv)}
Write $r_n\eqdef\epsy_n/\alpha_{n+1}$,  so that the ratio hypothesis is $r_{n+1}\le2r_n$.     The claim is proved by induction:   if $|\theta_n|\ge12r_n$ and $0\le\wf_n\le\theta_n^2/2$,  then $|\theta_{n+1}|\ge2|\theta_n|$,  $|\theta_{n+1}|\ge12r_{n+1}$ and $0\le\wf_{n+1}\le\theta_{n+1}^2/2$.
Since $\alpha_{n+1}\le\half$,  the first hypothesis gives $\epsy_n\le|\theta_n|/24$,  so the observation $\Obj^+_n=(\theta_n+\epsy_n\qsaprobe_{n+1})^2$ satisfies
\[
\begin{gathered}
\bigl(\tfrac{23}{24}\bigr)^2\theta_n^2\le\Obj^+_n\le\bigl(\tfrac{25}{24}\bigr)^2\theta_n^2\,,
\\
\Obj^+_n-\wf_n\ge\bigl[\bigl(\tfrac{23}{24}\bigr)^2-\half\bigr]\theta_n^2\ge\tfrac{2}{5}\theta_n^2\,.
\end{gathered}
\]
The first recursion in \eqref{e:washout} then gives,  regardless of the sign of $\qsaprobe_{n+1}$,
\[
\begin{aligned}
|\theta_{n+1}|&\ge\frac{\alpha_{n+1}}{\epsy_n}\bigl[\Obj^+_n-\wf_n\bigr]-|\theta_n|
\\
&\ge|\theta_n|\Bigl(\frac{2|\theta_n|}{5r_n}-1\Bigr)\ge2|\theta_n|\,,
\end{aligned}
\]
and $|\theta_{n+1}|\ge24r_n\ge12r_{n+1}$.     The second recursion expresses $\wf_{n+1}$ as a convex combination of $\wf_n$ and $\Obj^+_n$,  so that $0\le\wf_{n+1}\le\max\{\wf_n,\Obj^+_n\}\le\bigl(\tfrac{25}{24}\bigr)^2\theta_n^2\le2\theta_n^2\le\theta_{n+1}^2/2$,  which completes the induction.  \qed

\section{Poisson's Equation}
\label{s:AppPoisson}

Throughout, $\eb\in(0,\ebar]$  and constants $c,C$ are as in \Cref{s:setting_SA}.

This appendix makes the decomposition \eqref{e:DeltaDecomp} explicit for 1SPSA.
The construction follows  \cite[Lemma~2.3]{laukonmey25a},  where the decomposition is written with the opposite sign for $\clT$ and with $\alpha_n$ in place of $\alpha_{n+1}$:   for each fixed $\theta$,  Poisson's equation with forcing function $f$ is
\begin{equation}
\Expect\bigl[ \haf(\theta,\Phi_{n+1}) - \haf(\theta,\Phi_n)\mid \clF_n\bigr] = - f(\theta,\Phi_n) + \barf(\theta),
\label{e:fishMP}
\end{equation}
where $\clF_n = \sigma(\theta_0,\Phi_0,\dots,\Phi_n)$.
Denote  $\uppsi(\theta,x) \eqdef f(\theta,x) - \haf(\theta,x)$,
and define
\begin{subequations}
\begin{align}
\MD_{n+1} &\eqdef \haf(\theta_n,\Phi_{n+1}) - \Expect\bigl[ \haf(\theta_n,\Phi_{n+1})\mid\clF_n\bigr]
\label{e:MDdef}
\\
\clT_{n+1} & \eqdef \uppsi(\theta_{n+1},\Phi_{n+1})
\label{e:Tdef}
\\
\Oops_{n+1} & \eqdef \frac{1}{\alpha_{n+1}}\bigl[ \uppsi(\theta_{n+1},\Phi_{n+1}) - \uppsi(\theta_n,\Phi_{n+1})\bigr]
\label{e:Oopsdef}
\end{align}
\label{e:decomp-pieces}
\end{subequations}
With these definitions  the decomposition  \eqref{e:DeltaDecomp} is an identity:   writing $\tilf_\theta = f(\theta,\cdot)-\barf(\theta)$,
\[
\begin{aligned}
\clT_{n+1} - \clT_n - \alpha_{n+1}\Oops_{n+1} &= \uppsi(\theta_n,\Phi_{n+1}) - \uppsi(\theta_n,\Phi_n)
\\
&= h_{\theta_n}(\Phi_n) - h_{\theta_n}(\Phi_{n+1})
\end{aligned}
\]
where  $h_\theta \eqdef \haf(\theta,\cdot) - \tilf_\theta$,  so that  $\uppsi(\theta,x) = \barf(\theta) - h_\theta(x)$;
adding $\MD_{n+1}$ and using \eqref{e:fishMP} recovers $\Delta_{n+1} = \tilf_{\theta_n}(\Phi_{n+1})$.
In summary,
\begin{equation}
\Delta_{n+1} = \MD_{n+1} + h_{\theta_n}(\Phi_n) - h_{\theta_n}(\Phi_{n+1})\,.
\label{e:DeltaPoisson}
\end{equation}
We also write  $\MD_{n+1}(\theta) \eqdef \haf(\theta,\Phi_{n+1}) - \Expect[\haf(\theta,\Phi_{n+1})\mid\clF_n]$ for the martingale difference frozen at a (possibly random, $\clF_n$-measurable) parameter value $\theta$,  so that  $\MD_{n+1} = \MD_{n+1}(\theta_n)$,  and
\begin{equation}
\MD^*_{n+1} \eqdef \MD_{n+1}(\theta^*)\,.
\label{e:MDstar}
\end{equation}

\subsection{General probing}
\label{s:AppPoissonGen}

The construction is carried out first under (A3).    The function $h_\theta$ and the martingale differences $\MD_{k+1}(\theta)$ in \eqref{e:hW-gen} below coincide with those defined above.

\wham{Poisson's equation under (A3):}
Uniform ergodicity in (A3) means that there are $C_\Phi<\infty$ and $\varrho_\Phi\in(0,1)$ such that,  for every bounded measurable $g\colon\state\to\Re^m$ and every $k\ge0$,
\begin{equation}
\sup_{\phi\in\state}\bigl\|P^kg\,(\phi)-\uppi(g)\bigr\|\le C_\Phi\,\varrho_\Phi^k\,\|g\|_\infty\,,
\label{e:unif-erg}
\end{equation}
with $\uppi(g)=\Expect_\uppi[g(\Phi)]$ and $\|g\|_\infty=\sup_\phi\|g(\phi)\|$.    Consequently the sum
\begin{equation}
\hat g\eqdef\sum_{k=0}^\infty P^k\bigl[g-\uppi(g)\bigr]
\label{e:hatg}
\end{equation}
converges uniformly,  it solves Poisson's equation $\hat g-P\hat g=g-\uppi(g)$,  and
\begin{equation}
\begin{gathered}
\|\hat g\|_\infty\le K_\Phi\|g\|_\infty\,,
\\
\bigl\|\Expect_\uppi\bigl[g_1(\Phi_k)\,g_2(\Phi_0)^\transpose\bigr]\bigr\|\le C_\Phi\,\varrho_\Phi^k\,\|g_1\|_\infty\|g_2\|_\infty
\end{gathered}
\label{e:hatg-bdd}
\end{equation}
with $K_\Phi=C_\Phi/(1-\varrho_\Phi)$,  where the second bound requires $\uppi(g_1)=0$.     The map $g\mapsto\hat g$ is linear,  so the first bound in \eqref{e:hatg-bdd} transfers a Lipschitz bound for a family $\{g_\theta\}$ to $\{\hat g_\theta\}$,  with constant multiplied by $K_\Phi$.

The solution of Poisson's equation with forcing function $f(\theta,\cdot)$ is denoted $\haf_\theta=\haf(\theta,\cdot)$:   this is \eqref{e:hatg} with $g=f(\theta,\cdot)$,  so that $\haf_\theta-P\haf_\theta=\tilf_\theta$ with $\tilf_\theta\eqdef f(\theta,\cdot)-\barf(\theta)$.    Denote
\begin{equation}
h_\theta\eqdef P\haf_\theta\,,
\qquad
\MD_{k+1}(\theta)\eqdef\haf_\theta(\Phi_{k+1})-P\haf_\theta\,(\Phi_k)\,.
\label{e:hW-gen}
\end{equation}
Since $\tilf_\theta=\haf_\theta-h_\theta$,  the disturbance $\Delta_{k+1}=\tilf_{\theta_k}(\Phi_{k+1})$ in \eqref{e:SA_recur} is
\begin{equation}
\Delta_{k+1}=\MD_{k+1}(\theta_k)+h_{\theta_k}(\Phi_k)-h_{\theta_k}(\Phi_{k+1})\,,
\label{e:DeltaPoisson-gen}
\end{equation}
and $\Expect[\MD_{k+1}(\theta)\mid\clF_k]=0$ for every $\clF_k$-measurable $\theta$,  by (A3).

\begin{lemma}[Poisson's equation for general probing]
\label[lemma]{t:poisson-gen}
Assume (A2),  (A3) and (A5),  with $0<\eb\le1$,  and let $\hat\qsaprobe$ be defined by \eqref{e:hatg} with $g=\qsaprobe$.     Then,  with $f_1$ defined in \eqref{e:f_decomp} and
\begin{equation}
\chi(\theta)\eqdef\frac{\Obj(\theta)}{\upepsilon(\theta)}\,,
\label{e:chidef}
\end{equation}
the coefficient of the dominant disturbance:
\begin{romannum}
\item   $\haf_\theta=-\chi(\theta)\,\hat\qsaprobe+\haf_{1,\theta}$,  in which $\haf_{1,\theta}$ is \eqref{e:hatg} with $g=f_1(\theta,\cdot)$.     The function $\haf_1(\theta,\phi)=\haf_{1,\theta}(\phi)$ satisfies $\|\haf_1(\theta,\phi)\|\le C(1+\|\theta\|)$,  it is continuously differentiable in $\theta$,  and $\|\partial_\theta\haf_1(\theta,\phi)\|\le C$.

\item   There is $C_h$ such that for all $\theta,\theta'\in\Re^d$ and $\phi\in\state$,
\begin{equation}
 \begin{gathered}
 \norm{h_\theta(\phi)}\le C_h\,\frac{1+\norm{\theta}}{\eb},
 \\
 \norm{h_\theta(\phi)-h_{\theta'}(\phi)}\le \frac{C}{\eb}\norm{\theta-\theta'}.
 \end{gathered}
 \label{e:h-bounds}
\end{equation}

\item   For all $\theta,\theta'\in\Re^d$ and $k\ge0$,
\begin{equation}
 \begin{gathered}
 \norm{\MD_{k+1}(\theta)}\le \frac{C}{\eb}(1+\norm{\theta}),
 \\
 \norm{\MD_{k+1}(\theta)-\MD_{k+1}(\theta')}\le \frac{C}{\eb}\norm{\theta-\theta'}.
 \end{gathered}
 \label{e:D-gen}
\end{equation}
\end{romannum}
\end{lemma}
\begin{proof}
The probes have zero mean under $\uppi$,  so \eqref{e:f_decomp} gives $\tilf_\theta=-\chi(\theta)\qsaprobe+[f_1(\theta,\cdot)-\barf(\theta)]$,  and the representation in (i) follows from the linearity of \eqref{e:hatg}.    By \Cref{t:Lip_qSGD}(ii) and \eqref{e:hatg-bdd},  $\haf_1$ has linear growth and is Lipschitz in $\theta$ with constant $C$.     The Jacobian $\partial_\theta f_1(\theta,\phi)$ is continuous and bounded by $C$,  so the series \eqref{e:hatg} may be differentiated term by term:   the differentiated series converges uniformly by \eqref{e:unif-erg}.

By (A2) and (A5),  $|\Obj(\theta)|\le Cb(\theta)^2$ and $\|\nabla\Obj\,(\theta)\|\le Cb(\theta)$,  so that
\[
\begin{gathered}
|\chi(\theta)|\le\frac{C}{\eb}(1+\|\theta\|)\,,
\\
\|\nabla\chi\,(\theta)\|=\Bigl\|\frac{\nabla\Obj\,(\theta)}{\eb\, b(\theta)}-\frac{\Obj(\theta)\nabla b\,(\theta)}{\eb\, b(\theta)^2}\Bigr\|\le\frac{C}{\eb}\,.
\end{gathered}
\]
With $\|\hat\qsaprobe\|_\infty\le K_\Phi\|\qsaprobe\|_\infty$ this shows that $\haf(\theta,\phi)$ is bounded by $(C/\eb)(1+\|\theta\|)$ and is Lipschitz in $\theta$ with constant $C/\eb$,  uniformly in $\phi$.     The same bounds hold for $h_\theta=P\haf_\theta$,  which is (ii),  and for $\MD_{k+1}(\theta)$,  a difference of two such terms,  which is (iii).
\end{proof}

\subsection{Explicit solution for the two exploration models}

For the two exploration models the sum \eqref{e:hatg} terminates,  and the bounds of \Cref{t:poisson-gen} can be refined.    In this subsection $\chi_\zsigma\eqdef-\zsigma\,\chi$,  with $\chi$ defined in \eqref{e:chidef}.

\begin{lemma}[Poisson's equation for 1SPSA]
\label[lemma]{t:pr-poisson}
Assume (A2), (A3), (A5)(i)--(ii) and $0<\eb\le1$.    Then  $\haf_\theta \eqdef \tilf_\theta + P\tilf_\theta$ solves \eqref{e:fishMP},   with  $h_\theta = P\tilf_\theta$,  and:

\whamrm{(i)}  In i.i.d.\ exploration,  $h_\theta= 0$,   $\uppsi(\theta,\cdot)\equiv\barf(\theta)$,  so  $\clT_{n+1}-\clT_n-\alpha_{n+1}\Oops_{n+1}\equiv0$ and $\Delta_{n+1}=\MD_{n+1}$:   the disturbance is itself a martingale difference sequence.

\whamrm{(ii)}  In zig-zag exploration,  at the state $\phi=(w';w)$,
\begin{equation}
\begin{gathered}
h_\theta(w',w) = -\chi_\zsigma(\theta)\, w + \Expect\bigl[ f_1(\theta,(w;W))\bigr] - \barf(\theta)\,,
\\
\chi_\zsigma(\theta) = -\zsigma\,\frac{\Obj(\theta)}{\upepsilon(\theta)}\,,
\end{gathered}
\label{e:hExplicit}
\end{equation}
with $W\sim\uppi_W$ and $f_1$ as in \eqref{e:f_decomp}.    The bounds \eqref{e:h-bounds} hold,
and $\partial_\theta h_\theta(\phi)$ is bounded by $C/\eb$ and Lipschitz in $\theta$ with constant $C/\eb$.

\whamrm{(iii)}  In both exploration models,
\begin{equation}
 \norm{\MD_{k+1}(\theta)-\MD_{k+1}(\theta')}\le
 \begin{cases}(C/\eb)\norm{\theta-\theta'},&\text{(i.i.d.)},\\ C\norm{\theta-\theta'},&\text{(zig-zag)}.\end{cases}
 \label{e:D-lip}
\end{equation}
Moreover $\norm{\MD_{k+1}(\theta)}\le C(1+\norm\theta)$ in zig-zag exploration and $\norm{\MD_{k+1}(\theta)}\le (C/\eb)(1+\norm\theta)$ in i.i.d.\ exploration.
Under (A4),  in zig-zag exploration,   $\norm{\MD^*_{k+1}}\le C\eb$ almost surely.
\end{lemma}

\begin{proof}
The proof solves \eqref{e:fishMP} directly from the structure of the chain,  and then isolates the dominant term.

\whamrm{Step 1:  the solution.}
In i.i.d.\ exploration, $\Phi_{k+1}$ is independent of $\clF_k$ with law $\uppi$, so $P\tilf_\theta=\Expect_\uppi[\tilf_\theta(\Phi)]=0$; hence $\haf_\theta=\tilf_\theta$, $h_\theta=0$ and $\MD_{k+1}(\theta)=\tilf_\theta(\Phi_{k+1})$,  and \eqref{e:D-lip} is \eqref{e:fLip}. In zig-zag exploration, given $\Phi_k=(w';w)$ the state two steps later is $(W_{k+1};W_{k+2})$, independent of $\clF_k$ with law $\uppi$; hence $P^2\tilf_\theta=0$. In both models, therefore, $(I-P)\haf_\theta=\tilf_\theta-P^2\tilf_\theta=\tilf_\theta$,  which is \eqref{e:fishMP},  and $h_\theta=P\tilf_\theta+P^2\tilf_\theta=P\tilf_\theta$. Since the conditional law of $\Phi_{k+1}$ given $\clF_k$ is $P(\Phi_k,\cdot)$, $\Expect[\MD_{k+1}(\theta)\mid\clF_k]=0$ for each $\clF_k$-measurable $\theta$.

\whamrm{Step 2: the explicit form \eqref{e:hExplicit} and the cancellation.}
In zig-zag exploration,  the first term of the decomposition \eqref{e:f_decomp} equals $\chi_\zsigma(\theta)(w-w')$ at state $\phi=(w';w)$;  it has mean zero under $\uppi$. Given $\Phi_k=(w';w)$, $\Phi_{k+1}=(w;W)$ with $W\sim\uppi_W$, so $P[\chi_\zsigma(\theta)(\cdot_2-\cdot_1)](w',w)=\chi_\zsigma(\theta)\Expect[W-w]=-\chi_\zsigma(\theta)w$. Adding the contribution of $f_1$ gives \eqref{e:hExplicit}.
The contributions of the dominant term to $h_\theta(\Phi_k)$ and to $\haf_\theta(\Phi_{k+1}) = \tilf_\theta(\Phi_{k+1}) + h_\theta(\Phi_{k+1})$ conspire to cancel in $\MD_{k+1}(\theta) = \haf_\theta(\Phi_{k+1}) - h_\theta(\Phi_k)$:
with $\Phi_{k+1}=(W_k;W_{k+1})$ and $\Phi_k=(W_{k-1};W_k)$,  the dominant parts are
$\chi_\zsigma(\theta)(W_{k+1}-W_k) - \chi_\zsigma(\theta)W_{k+1}=-\chi_\zsigma(\theta)W_k$ and $-\chi_\zsigma(\theta)W_k$ respectively,  and they subtract to zero.
Hence only $f_1$ contributes to $\MD_{k+1}(\theta)$,  which gives \eqref{e:D-lip} by \Cref{t:Lip_qSGD}(ii),  and the linear growth bound since $\norm{f_1(\theta,\phi)}\le C(1+\norm\theta)$,  and
$\norm{\MD^*_{k+1}}\le C\sup_\phi\norm{f_1(\theta^*,\phi)}\le C\eb$,  because $\nabla\Obj(\theta^{\opt})=0$ gives $\norm{\nabla\Obj(\theta^*+t\upepsilon_*\xi)}\le L_{\Obj}(d_*+\upepsilon_*\norm\xi)\le C\eb$.

\whamrm{Step 3: the bounds \eqref{e:h-bounds}.}
The dominant term contributes $-\chi_\zsigma(\theta)w$ to $h_\theta$, of size at most $C|\Obj(\theta)|/\upepsilon(\theta)\le C(1+\norm\theta)/\eb$ by \eqref{e:Objb}, and $f_1$ contributes $Pf_1(\theta,\cdot)-\barf(\theta)$, of size at most $C(1+\norm\theta)$; this is the first bound in \eqref{e:h-bounds},  already obtained in \Cref{t:poisson-gen}. The Lipschitz constants $C/\eb$ for $h_\theta$ and its Jacobian follow from the final statement of \Cref{t:Lip_qSGD}(ii).
\end{proof}

The cancellation in Step 2 is the mathematical expression of the value of zig-zag exploration:
\textit{the martingale difference that drives the fluctuation of the algorithm does not contain the dominant disturbance}.
The price is the pair $\clT$, $\Oops$ in \eqref{e:DeltaDecomp}:   the dominant term,  of size $\norm{\theta_n}/\eb$,  sits in the telescoping sequence  $\{\clT_n\}$ and averages out at rate $1/L$,   while  $\Oops$ produces the asymptotic bias quantified in \Cref{t:bias}.

\section{The Corrected Iterate and the Cited Results}
\label{s:AppCorrected}

Poisson's equation \eqref{e:fishMP},  the functions $h_\theta$ and the martingale differences $\MD_{k+1}(\theta)$ are as in \Cref{s:AppPoisson},  and \Cref{t:pr-poisson} is used without further comment.

\subsection{The corrected iterate}

The  \emph{corrected iterate}
\begin{equation}
 Y_k=\theta_k+\alpha_k\,h_{\theta_k}(\Phi_k),\qquad k\ge0,
 \label{e:y-def}
\end{equation}
absorbs the telescoping term, so that $Y$ is driven by the martingale difference up to a
remainder of order $\alpha_{k+1}^2/\eb^2$. In i.i.d.\ exploration, $Y_k=\theta_k$.   The construction applies to every exploration sequence satisfying (A3),  with $h_\theta$ and $\MD_{k+1}(\theta)$ as in \eqref{e:hW-gen}.   Indeed, write
$\theta_{k+1}=\theta_k+\alpha_{k+1}[\barf(\theta_k)+\Delta_{k+1}]$, substitute \eqref{e:DeltaPoisson},
and add $\alpha_{k+1}h_{\theta_{k+1}}(\Phi_{k+1})$ to both sides:
\begin{align}
 Y_{k+1}&=Y_k+\alpha_{k+1}\barf(Y_k)+\alpha_{k+1}\MD_{k+1}(\theta_k)+R_{k+1},\label{e:yrec}\\
 R_{k+1}&=\alpha_{k+1}[\barf(\theta_k)-\barf(Y_k)]+(\alpha_{k+1}-\alpha_k)h_{\theta_k}(\Phi_k)\nonumber\\
   &\qquad+\alpha_{k+1}[h_{\theta_{k+1}}(\Phi_{k+1})-h_{\theta_k}(\Phi_{k+1})] .\label{e:y-rem}
\end{align}
In i.i.d.\ exploration, $R_{k+1}=0$.

\begin{lemma}[Corrected iterate]
\label[lemma]{t:pr-corrected}
Assume (A2),  (A3) and (A5),  and let $C_h$ be the constant in \eqref{e:h-bounds}. There is $C$, independent of $\eb\in(0,1]$ and of the step-sizes, such that if $C_h\alpha_k/\eb\le1/2$, then
\begin{equation}
 \begin{gathered}
 \norm{Y_k-\theta_k}\le 2C_h\frac{\alpha_k}{\eb}(1+\norm{Y_k}),
 \\
 \norm{R_{k+1}}\le C\frac{\alpha_{k+1}^2}{\eb^2}(1+\norm{Y_k}).
 \end{gathered}
 \label{e:y-distance}
\end{equation}
\end{lemma}

\begin{proof}
By the first bound in \eqref{e:h-bounds}, $\norm{Y_k-\theta_k}\le C_h(\alpha_k/\eb)(1+\norm{\theta_k})\le C_h(\alpha_k/\eb)(1+\norm{Y_k}+\norm{Y_k-\theta_k})$, and $C_h\alpha_k/\eb\le1/2$ gives the first bound in \eqref{e:y-distance}. In particular $1+\norm{\theta_k}\le2(1+\norm{Y_k})$. The three terms of \eqref{e:y-rem} are bounded as follows. The first, by the Lipschitz continuity of $\barf$ (\Cref{t:Lip_qSGD}) and the first bound in \eqref{e:y-distance}, is at most $C\alpha_{k+1}\norm{\theta_k-Y_k}\le C\alpha_{k+1}\alpha_k\eb^{-1}(1+\norm{Y_k})$. The second, by \Cref{t:pr-steps}(i) and \eqref{e:h-bounds}, is at most $C\alpha_{k+1}^2\eb^{-1}(1+\norm{\theta_k})$. The third, by the Lipschitz continuity of $\theta\mapsto h_\theta$ in \eqref{e:h-bounds} and $\norm{\theta_{k+1}-\theta_k}\le C\alpha_{k+1}(1+\norm{\theta_k})/\eb$ from \eqref{e:fLip}, is at most $C\alpha_{k+1}^2\eb^{-2}(1+\norm{\theta_k})$. Since $\alpha_k\le2^\rho\alpha_{k+1}$, $\eb\le1$ and $1+\norm{\theta_k}\le2(1+\norm{Y_k})$, each of the three is at most $C\alpha_{k+1}^2\eb^{-2}(1+\norm{Y_k})$.
\end{proof}

\subsection{Verification of the assumptions of the cited results}
\label{s:AppCheck}

The results of \cite{laukonmey25a,laumey24a} are cited at several points.    The following lemma records that their assumptions hold for 1SPSA,  so that each citation is legitimate.

\begin{lemma}[Assumption check]
\label[lemma]{t:JMLRcheck}
Assume (A1)--(A4) and (A5)(i)--(ii),  and fix $\eb\in(0,\ebar]$.    Then:

\whamrm{(i)}  Assumptions (A1)--(A5) of \cite{laukonmey25a} hold for the pair $(f,\bfPhi)$ of \Cref{s:setting_SA} with constant step-size $\alpha\le\bar\alpha(\eb)$.    Specifically:
the Markov chain satisfies (DV3) with $V\equiv0$, $W\equiv1$,  $C=\state$,  and it is $\psi$-irreducible and aperiodic (\Cref{t:smallset});
$f(\cdot,x)$ is Lipschitz with the state-independent constant $\ell(x)\equiv C/\eb$,  and $\partial_\theta f(\cdot,x)$ is bounded and Lipschitz (\Cref{t:Lip_qSGD});   since $\ell$ is constant,  $\lim_{r\to\infty}\sup_x \ell(x)/\max\{r,W(x)\}=0$;
the mean flow is exponentially asymptotically stable with Hurwitz linearization (\Cref{t:A*,t:pr-lyap});
and stability at infinity holds in the Lyapunov form:   the function $V_0=\sqrt U$,  with $U$ as in \eqref{e:Udef},  satisfies the exterior drift
\begin{equation}
\begin{gathered}
\nabla U(\theta)^\transpose \barf(\theta) \le -\bigl(\lambdamin(\Sigmaqsa) - C\eb\bigr)\norm{\nabla\Obj(\theta)}^2 \le - c_U\, U(\theta)
\\
\textit{whenever } U(\theta)\ge b_U,
\end{gathered}
\label{e:exterior-drift-ODE}
\end{equation}
with $c_U, b_U$ independent of $\eb\le\ebar$.

\whamrm{(ii)}   The Lyapunov function of \cite[Eq.~(35)]{laukonmey25a} reduces to  $\clV(\theta) = 1+\norm{\theta}^4$ up to constant factors (\Cref{t:DV3holds}).

\whamrm{(iii)}   The conclusions of \cite[Thm.~2.2]{laumey24a} hold for 1SPSA under (A1) with $\rho\in(0,1)$.    Its assumptions on $(f,\bfPhi)$ are those verified in (i),  except that the stability property it uses is \cite[Eq.~(34a)]{laumey24a}:   there is $T$ such that every solution of the mean flow satisfies $\norm{\odestate_t-\theta^*}\le\half\norm{\odestate_0-\theta^*}$ for $t\ge T$.    This holds with $T=c^{-1}\log(4C_V/c_V)$,  with the constants of \eqref{e:V1bounds} and \eqref{e:V1drift}.
\end{lemma}

\begin{proof}
Part (ii) and all statements in (i) other than \eqref{e:exterior-drift-ODE} are proved in \Cref{s:AppPrelim},  as indicated.

\whamrm{Exterior drift.}  By \eqref{e:meanflow_fTaylor},
$\nabla U^\transpose\barf = -\nabla\Obj^\transpose\Sigmaqsa\nabla\Obj + \nabla\Obj^\transpose\Deltabarf$,
and by \eqref{e:barbf_bdds} with (A5)(i),  $\norm{\Deltabarf(\theta)}\le C\eb(1+\norm\theta)\le C'\eb\norm{\nabla\Obj(\theta)}$ outside a fixed ball,  using the coercivity in (A2);   this gives the first inequality in \eqref{e:exterior-drift-ODE}.    The second follows from the Polyak--{\L}ojasiewicz bound $\norm{\nabla\Obj}^2\ge c\,U$ outside a compact set,  by \eqref{e:gradient-lower} and \eqref{e:Ubounds}.   The Lyapunov function required by \cite{laukonmey25a} is $V_0=\sqrt U$:   it is $C^1$ and globally Lipschitz,  since $\nabla\sqrt U=\nabla U/(2\sqrt U)$ is bounded by \eqref{e:Ubounds},  it satisfies $\sqrt U\ge c(1+\norm\theta)$,  and along the mean flow $\ddt\sqrt{U(\odestate_t)}\le-\tfrac12c_U\sqrt{U(\odestate_t)}$ whenever $U(\odestate_t)\ge b_U$.

\whamrm{Halving property.}  By \eqref{e:V1drift},  $\ddt V_1(\odestate_t)\le -cV_1(\odestate_t)$,  so $V_1(\odestate_t)\le e^{-ct}V_1(\odestate_0)$.    By \eqref{e:V1bounds},  $\norm{\odestate_t-\theta^*}\le (C_V/c_V)^{1/2}e^{-ct/2}\norm{\odestate_0-\theta^*}$,  which is at most $\half\norm{\odestate_0-\theta^*}$ for $t\ge c^{-1}\log(4C_V/c_V)$.

\whamrm{Step-sizes.}  The step-sizes in \cite{laumey24a} are $\alpha_0n^{-\rho}$.    Those of (A1) coincide with this form,  with $\alpha_0=1$,  for $n\ge\alpha_0^{-1/\rho}$;   the finitely many earlier steps only change the initial condition,  which keeps finite moments of every order by \eqref{e:fLip}.
\end{proof}

\section{Moment Bounds and Boundedness}
\label{s:AppMoments}

This appendix proves \Cref{t:1SPSAconv} for every exploration sequence satisfying (A3).
For $a\in(0,1]$ denote
\begin{equation}
 v(a,\eb)\eqdef
 \begin{cases}a\eb^2+(a/\eb^2)^2,&\text{(zig-zag)},\\ a/\eb^2,&\text{otherwise},\end{cases}
 \label{e:vdef}
\end{equation}
so that $v(a,\eb)\le\psi_{\textup{m}}(a,\eb)^2\le 2v(a,\eb)$ in the two exploration models,  with $\psi_{\textup{m}}$ as in \eqref{e:moment-scale},
and let $V_1$ be the Lyapunov function of \Cref{t:pr-lyap}.

\subsection{A one-step drift inequality}

\begin{lemma}[Drift about the root]
\label[lemma]{t:pr-drift}
Assume (A2)--(A5). For every integer $p\ge1$ there are $c_*,c_p,C_p>0$, independent of $\eb\in(0,\ebar]$ and of the step-sizes, such that if $\alpha_k\le c_*\eb^2$ and $C_h\alpha_k/\eb\le1/2$ (the condition of \Cref{t:pr-corrected}), then
\begin{equation}
 \begin{split}
 \Expect\bigl[V_1^p(Y_{k+1})\mid\clF_k\bigr]\le(1-&c_p\alpha_{k+1})V_1^p(Y_k)\\
 &+C_p\,\alpha_{k+1}\,v(\alpha_{k+1},\eb)^p .
 \end{split}
 \label{e:moment-drift}
\end{equation}
\end{lemma}

\begin{proof}
The lemma is proved by a Taylor expansion of $V_1^p$ along one step of the corrected iterate \eqref{e:yrec},  using the martingale property of $\MD_{k+1}(\theta_k)$ for the linear term.
Write $a=\alpha_{k+1}\le\alpha_k$, $u=\norm{Y_k-\theta^*}$, $z=Y_{k+1}-Y_k$, and
$(\ell,\nu,\omega)=(\eb^{-1},\eb^{-1},a/\eb^2)$.
In zig-zag exploration these parameters are improved to $(\ell,\nu,\omega)=(1,\,\eb+a/\eb^2,\,a/\eb^2)$.
We use that $a\ell^2\le C c_*$ and $\omega\le Cc_*$.

\whamrm{Step 1: size of the increments.} By \eqref{e:yrec}, $\norm z\le a\norm{\barf(Y_k)}+a\norm{\MD_{k+1}(\theta_k)}+\norm{R_{k+1}}$, where $\norm{\barf(Y_k)}\le Cu$ because $\barf$ is Lipschitz with constant $C$ and $\barf(\theta^*)=0$.    By \Cref{t:pr-corrected},  $\norm{\theta_k-\theta^*}\le u+\norm{Y_k-\theta_k}\le C(1+u)$,  so \eqref{e:D-gen} gives $\norm{\MD_{k+1}(\theta_k)}\le (C/\eb)(1+u)$,  and \eqref{e:y-distance} gives $\norm{R_{k+1}}\le C(a^2/\eb^2)(1+u)$.
In zig-zag exploration the martingale difference does not contain the dominant disturbance:   by \Cref{t:pr-poisson,t:pr-corrected}, $\norm{\MD_{k+1}(\theta_k)}\le C\eb+C(u+\norm{Y_k-\theta_k})$.
Using $a/\eb^2\le1$,  $\eb\le1$ and $1+\norm{Y_k}\le C(1+u)$,
\begin{equation}
 \norm{z}\le Ca(\ell u+\nu),\qquad\norm{R_{k+1}}\le Ca\,\omega\,(1+u).
 \label{e:z-bounds}
\end{equation}

\whamrm{Step 2: Taylor expansion.} Let $F_p=V_1^p$. By \eqref{e:V1bounds}, $\norm{\nabla F_p(y)}\le C\norm{y-\theta^*}^{2p-1}$ and $\norm{\nabla^2F_p(y)}\le C\norm{y-\theta^*}^{2p-2}$ (a constant for $p=1$). Taylor's formula with integral remainder, \eqref{e:z-bounds}, $a\le1$ and $a\ell^2\le1$ (so that $(a\ell)^{2p}\le a^2\ell^2$) give
\[
 \begin{gathered}
 F_p(Y_{k+1})-F_p(Y_k)=\nabla F_p(Y_k)^\transpose z+\clT_p^{\textup{rem}},
 \\
 |\clT_p^{\textup{rem}}|\le C[u^{2p-2}\norm z^2+\norm z^{2p}]\\
 \le Ca\bigl[a\ell^2u^{2p}+a\nu^2u^{2p-2}+(a\nu^2)^p\bigr].
 \end{gathered}
\]
In the linear term, $a\MD_{k+1}(\theta_k)$ has zero conditional mean given $\clF_k$. By \eqref{e:V1drift} and \eqref{e:V1bounds},
\[
 \begin{gathered}
 a\nabla F_p(Y_k)^\transpose\barf(Y_k)\le-a\lambda_pu^{2p},\quad\lambda_p=pc\,c_V^p,
 \\
 |\nabla F_p(Y_k)^\transpose R_{k+1}|\le Ca\omega(u^{2p}+u^{2p-1}).
 \end{gathered}
\]

\whamrm{Step 3: combining.} With $\delta F_p=F_p(Y_{k+1})-F_p(Y_k)$, taking conditional expectations,
\[
 \begin{aligned}
 \Expect[\delta F_p\mid\clF_k]\le a&\bigl[-\lambda_p+C(\omega+a\ell^2)\bigr]u^{2p}\\
 &+Ca\bigl[\omega u^{2p-1}+a\nu^2u^{2p-2}+(a\nu^2)^p\bigr].
 \end{aligned}
\]
Choose $c_*$ so that $C(\omega+a\ell^2)\le\lambda_p/4$. By Young's inequality with exponents $(2p/(2p-1),2p)$ and $(p/(p-1),p)$ (the second pair is not needed when $p=1$),
$C[\omega u^{2p-1}+a\nu^2u^{2p-2}]\le\tfrac14\lambda_pu^{2p}+C'[\omega^{2p}+(a\nu^2)^p]$. Hence $\Expect[\delta F_p\mid\clF_k]\le-\tfrac12a\lambda_pu^{2p}+Ca[\omega^{2p}+(a\nu^2)^p]$, and $u^{2p}\ge V_1^p/C_V^p$ by \eqref{e:V1bounds}. Finally $a\nu^2\le Cv$ and $\omega^2\le Cv$: $a\nu^2=a/\eb^2=v$ and $\omega^2=(a/\eb^2)^2\le v$,  since $a\le\eb^2$.
In zig-zag exploration,  $a\nu^2\le2a\eb^2+2a(a/\eb^2)^2\le2v$ and $\omega^2=(a/\eb^2)^2\le v$.
\end{proof}

\subsection{Proof of \texorpdfstring{\Cref{t:1SPSAconv}}{the stability theorem}~(ii): moment bounds and convergence}
\label{s:AppMomProof}

Fix $\eb\in(0,\ebar]$ and $p\in\{1,2,4\}$.
Since $\rho>0$ under (A1), there is a deterministic $K$ with $\alpha_k\le c_*\eb^2$ and $C_h\alpha_k/\eb\le1/2$ for $k\ge K$. For $k\ge K$ the conditions of \Cref{t:pr-drift,t:pr-corrected} hold. On $k\le K$, \eqref{e:fLip} gives $1+\norm{\theta_{k+1}}\le(1+C\alpha_{k+1}/\eb)(1+\norm{\theta_k})$, hence $\Expect[V_1^p(Y_K)]^{1/(2p)}\le C_{\eb}\,\iota_{2p}$ by \eqref{e:y-def} and \eqref{e:V1bounds}. Iterating \eqref{e:moment-drift},
\begin{equation}
 \begin{split}
 \Expect[V_1^p(Y_k)]\le e^{-c_p(\SAtime_k-\SAtime_K)}&\Expect[V_1^p(Y_K)]\\
 &\hspace{-5em}+C_p\sum_{j=K+1}^ke^{-c_p(\SAtime_k-\SAtime_j)}\alpha_j\,v(\alpha_j,\eb)^p .
 \end{split}
 \label{e:moment-iterate}
\end{equation}
For fixed $\eb$, $v(\alpha_j,\eb)\le C_{\eb}\alpha_j$, so by \eqref{e:conv} the sum is at most $C_{\eb}\alpha_k^p$. Since $\SAtime_k\ge ck^{1-\rho}$, the first term is at most $C_{\eb}\iota_{2p}^{2p}\alpha_k^p$. Take $2p$-th roots and use \eqref{e:V1bounds}:
$\norm{Y_k-\theta^*}_{2p}\le C_{\eb}\iota_{2p}\sqrt{\alpha_k}$. By \Cref{t:pr-corrected} the same bound holds for $\theta_k$, and for the finitely many $k<K$ it follows from the growth bound. This is \eqref{e:mom},  and it gives mean-square convergence since $0<\rho<1$. By (A3) every moment of $\theta_0$ is finite, so the argument applies to every integer $p\ge1$; choosing $p\rho>1$ makes $\sum_k\Prob(\norm{\theta_k-\theta^*}>r)\le Cr^{-2p}\sum_kk^{-p\rho}<\infty$ for each $r>0$, and Borel--Cantelli gives almost-sure convergence. \qed

\subsection{Proof of \texorpdfstring{\Cref{t:pr-uniform}}{the uniform lemma}~(i)}
\label{s:AppUniformA}

Take $c_0\le c_*$ from \Cref{t:pr-drift}, and also $c_0\le1/(2C_h)$. The cap $\alpha_0\le c_0\eb^2$ gives $\alpha_k\le c_*\eb^2$ and $C_h\alpha_k/\eb\le1/2$ for all $k\ge0$, so \Cref{t:pr-drift,t:pr-corrected} apply from $k=0$ with $K=0$ and $p=2$. Iterating \eqref{e:moment-drift}, as in \eqref{e:moment-iterate},
\[
 \begin{split}
 \Expect[V_1^2(Y_k)]\le e^{-c\SAtime_k}&\Expect[V_1^2(Y_0)]\\
 &+C\sum_{j=1}^ke^{-c(\SAtime_k-\SAtime_j)}\alpha_j\,v(\alpha_j,\eb)^2 .
 \end{split}
\]
Since $v(\lambda a,\eb)\le\lambda^2v(a,\eb)$ for $\lambda\ge1$ and the step-sizes are nonincreasing, $v(\alpha_j,\eb)^2\le(\alpha_j/\alpha_k)^4v(\alpha_k,\eb)^2$, and \eqref{e:conv} (first form with $p=4$, after dividing by $\alpha_k^4$) bounds the sum by $Cv(\alpha_k,\eb)^2\le C\psi_{\textup{m}}(\alpha_k,\eb)^4$. For the initial term, $\norm{Y_0-\theta^*}_4\le C(\norm{\theta_0-\theta^*}_4+\alpha_0/\eb)$ by \eqref{e:y-distance}; and $\alpha_0/\eb$ decays at the rate of $\alpha_k/\eb$ along the run: by \eqref{e:step-ratio} with $\gamma<c/4$, $e^{-c\SAtime_k/4}\alpha_0/\eb\le C\alpha_k/\eb\le C\psi_{\textup{m}}(\alpha_k,\eb)$, where the last step uses $\alpha_k/\eb\le\sqrt{\alpha_k}/\eb$ in i.i.d.\ exploration and $\alpha_k/\eb\le\alpha_k/\eb^2$ in zig-zag exploration. Taking fourth roots,
$\norm{Y_k-\theta^*}_4\le C(e^{-c\SAtime_k}\norm{\theta_0-\theta^*}_4+\psi_{\textup{m}}(\alpha_k,\eb))$. Finally \Cref{t:pr-corrected} gives $\norm{\theta_k-Y_k}_4\le C\frac{\alpha_k}{\eb}(1+\norm{Y_k-\theta^*}_4)$ with $\alpha_k/\eb\le C\eb$, which is bounded by $C\,\psi_{\textup{m}}(\alpha_k,\eb)$ plus a bounded multiple of $\norm{Y_k-\theta^*}_4$. This is \Cref{t:pr-uniform}(i). \qed

\subsection{Proof of \texorpdfstring{\Cref{t:1SPSAconv}}{the stability theorem}~(i): ultimate boundedness}
\label{s:AppBounded}

Let $U$ be as in \eqref{e:Udef}, so $\nabla U=\nabla\Obj$, $c(1+\norm\theta^2)\le U(\theta)$ and $\norm{\nabla U}\le C\sqrt U$ by \eqref{e:Ubounds}. Let $Y_k$ be the corrected iterate \eqref{e:y-def}.
The proof has three steps:  an exterior drift for the mean flow,  a one-step drift for the algorithm,  and iteration.

\whamrm{Step 1: exterior drift.} Exactly as in \eqref{e:exterior-drift-ODE},
\[
 \begin{gathered}
 \nabla U(\theta)^\transpose\barf(\theta)\le-\bigl(\lambdamin(\Sigmaqsa)-C\eb\bigr)\norm{\nabla\Obj(\theta)}^2\le-c_UU(\theta)
 \\
 \text{if }U(\theta)\ge b_U,
 \end{gathered}
\]
for $\eb\le\ebar$ and $b_U$ larger than the maximum of $U$ on a fixed ball; $c_U$ and $b_U$ do not depend on $\eb$.    Note that (A4) is not used:   part (i) needs $\eb\le\ebar$ only through the threshold for this exterior drift,  and only (A2) enters,  through \eqref{e:Ubounds},  which uses the coercivity bound and the existence of a global minimizer.

\whamrm{Step 2: one-step bound with $\alpha_{k+1}\le c_\alpha\eb^2$.} Let $a=\alpha_{k+1}$ and suppose $a\le c_\alpha\eb^2$ and $C_h\alpha_k/\eb\le1/2$. By \eqref{e:yrec},  the linear growth of $\barf$,  the bound \eqref{e:D-gen} on $\MD_{k+1}(\theta_k)$ and \Cref{t:pr-corrected}  (none of which uses (A4)), $\norm{Y_{k+1}-Y_k}\le C(a/\eb)\sqrt{U(Y_k)}$ and $\norm{R_{k+1}}\le C(a^2/\eb^2)\sqrt{U(Y_k)}$. Taylor's formula for $U$ (Hessian bounded by $L_{\Obj}$) and $\Expect[\MD_{k+1}(\theta_k)\mid\clF_k]=0$ give, with $\delta U_k=U(Y_{k+1})-U(Y_k)$,
\[
 \begin{gathered}
 |\delta U_k|\le C\frac a\eb\,U(Y_k),
 \\
 \Expect[\delta U_k\mid\clF_k]\le a\nabla U(Y_k)^\transpose\barf(Y_k)+C\frac{a^2}{\eb^2}U(Y_k).
 \end{gathered}
\]
Since $a/\eb^2\le c_\alpha$, choosing $c_\alpha\le c_U/(2C)$ gives
\begin{equation}
\Expect[\delta U_k\mid\clF_k]\le-\tfrac12c_U\,a\,U(Y_k) \qquad \text{when } U(Y_k)\ge b_U .
\label{e:exterior-drift}
\end{equation}
Let $w_k=(U(Y_k)-b_U)_+$ and $p\ge1$. Taylor's formula for $x\mapsto(x-b_U)_+^{2p}$ has linear term $2pw_k^{2p-1}\delta U_k$ and remainder at most $C[w_k^{2p-2}|\delta U_k|^2+|\delta U_k|^{2p}]$. When $w_k>0$ the conditional mean of the linear term is at most $-p\,c\,a\,w_k^{2p}$ by \eqref{e:exterior-drift} and $U\ge w_k$; it vanishes when $w_k=0$. With $U(Y_k)\le b_U+w_k$, $(a/\eb)^2=a\cdot a/\eb^2\le c_\alpha a$ and $(a/\eb)^{2p}\le c_\alpha^pa^p\le c_\alpha a$,
\[
 \Expect[w_{k+1}^{2p}\mid\clF_k]\le(1-p\,c\,a)w_k^{2p}+C_pc_\alpha\,a\bigl(w_k^{2p}+w_k^{2p-2}+1\bigr).
\]
For $c_\alpha$ small the term $C_pc_\alpha aw_k^{2p}$ is absorbed, and Young's inequality gives $C_pc_\alpha aw_k^{2p-2}\le\tfrac14pcaw_k^{2p}+C_pa$. Hence
\begin{equation}
 \Expect[w_{k+1}^{2p}\mid\clF_k]\le(1-c_pa)w_k^{2p}+C_pa,
 \label{e:w-uniform}
\end{equation}
with $c_p,C_p$ independent of $\eb$.

\whamrm{Step 3a: the moment bound.} Under (A1) with $\rho>0$ the conditions of Step 2 hold for $k\ge K$, with $K$ deterministic. By \eqref{e:fLip}, $1+\norm{\theta_{k+1}}\le(1+C\alpha_{k+1}/\eb)(1+\norm{\theta_k})$, so by (A3) every moment of $\theta_k$, $k\le K$, is finite. Iterating \eqref{e:w-uniform} from $K$ and using $\sum_k\alpha_k=\infty$ gives $\limsup_k\Expect[w_k^{2p}]\le C_p/c_p$. Since $c(1+\norm{Y_k}^2)\le b_U+w_k$ and $\norm{Y_k-\theta_k}\le1+\norm{Y_k}$ by \eqref{e:y-distance}, this gives the first claim of \Cref{t:1SPSAconv}(i) with $\clB_p$ depending only on $p$ and the model.

\whamrm{Step 3b: the almost-sure bound.} For fixed $\eb$, the bounds of Step 2 with $C_{\eb}$ in place of $C/\eb$ give $|\delta U_k|\le C_{\eb}aU(Y_k)$ and $\Expect[\delta U_k\mid\clF_k]\le a\nabla U(Y_k)^\transpose\barf(Y_k)+C_{\eb}a^2U(Y_k)$. As above, for $k$ large,
\[
 \Expect[w_{k+1}^{2p}\mid\clF_k]\le(1-ca)w_k^{2p}+C_{\eb,p}\bigl(a^2w_k^{2p}+a^2w_k^{2p-2}+a^{2p}\bigr).
\]
Since $a\to0$, the term $a^2w_k^{2p}$ is absorbed for $k$ large; for $p\ge2$, Young's inequality with exponents $(p/(p-1),p)$ gives $C a^2w_k^{2p-2}\le\tfrac c4aw_k^{2p}+C'a^{p+1}$, and $a^{2p}\le a^{p+1}$. Hence
$\Expect[w_{k+1}^{2p}\mid\clF_k]\le(1-c_pa)w_k^{2p}+C_{\eb,p}a^{p+1}$. Iterating and using \eqref{e:conv} gives $\Expect[w_k^{2p}]\le C_{\eb,p}\alpha_k^p$. Choose $p\rho>1$: by Markov's inequality $\sum_k\Prob(w_k>r)<\infty$ for every $r>0$, so $w_k\to0$ almost surely by Borel--Cantelli. Then $\limsup_k\norm{Y_k}\le\sqrt{b_U/c}$ by \eqref{e:Ubounds}, and $\norm{Y_k-\theta_k}\to0$ by \eqref{e:y-distance} because $\alpha_k\to0$. Thus \eqref{e:UltBdd} holds with $B_\tTheta=\sqrt{b_U/c}$, which is deterministic and independent of the law of $\theta_0$. \qed

\subsection{Proof of \texorpdfstring{\Cref{t:1SPSAconv}}{the stability theorem}~(iii)}
The order bounds are \eqref{e:root} of \Cref{t:A*},  together with
$\|\barf(\theta^\opt)\| = \|\Deltabarf(\theta^\opt)\| \le C\upepsilon(\theta^\opt)^2 \le C\eb^2$ from \eqref{e:barbf_bdds} and $\nabla\Obj(\theta^\opt)=0$.    Sharpness is \Cref{t:pr-bias}(i). \qed

\section{Averaging Estimates}
\label{s:AppAveraging}

In this appendix $\eb\in(0,\ebar]$ and the step-size rule are fixed, and $0\le m<n$, $L=n-m$.
Write $z_k=\norm{\tiltheta_k}_4$ with $\tiltheta_k=\theta_k-\theta^*$,  and recall
$\bar q_{m,n}=L^{-1}\sum_{k=m}^{n-1}q(\tiltheta_k)$,  with $q$ the remainder of \Cref{t:A*}.
The averaging theory compares $\tiltheta_k$ with the solution of the linear recursion driven by the frozen disturbance \eqref{e:frozen},
\begin{equation}
 \begin{gathered}
 X_{k+1}=(I+\alpha_{k+1}A^*)X_k+\alpha_{k+1}\Delta^*_{k+1},\qquad X_0=0,
 \\
 \bar X_{m,n}\eqdef\frac1L\sum_{k=m}^{n-1}X_k .
 \end{gathered}
 \label{e:Xlinear}
\end{equation}

\subsection{Window identities}
\label{s:AppWindow}

For a sequence $\zeta=\{\zeta_k\}$,  and for the change of the disturbance along the iterates,  set
\begin{equation}
 \begin{gathered}
 T_{m,n}(\zeta)=\frac1L\sum_{k=m}^{n-1}\frac{\zeta_{k+1}-\zeta_k}{\alpha_{k+1}},
 \\
 N_{m,n}=\frac1L\sum_{k=m}^{n-1}(\Delta_{k+1}-\Delta^*_{k+1})=\frac1L\sum_{k=m}^{n-1}(\tilf_{\theta_k}-\tilf_{\theta^*})(\Phi_{k+1}) .
 \end{gathered}
 \label{e:window-def}
\end{equation}

\begin{lemma}[Window identities and bounds]
\label[lemma]{t:pr-window}
Assume (A1)--(A4) and (A5)(i)--(ii),  with $0<\eb\le\ebar$.   With $G^*$, $\bar\Delta^*_{m,n}$ as in \eqref{e:frozen} and $X$ as in \eqref{e:Xlinear},
\begin{align}
 \thetaPR_{m,n}-\theta^*&-G^*\bar\Delta^*_{m,n}\nonumber\\
 &=G^*\bigl(\bar q_{m,n}+N_{m,n}-T_{m,n}(\tiltheta)\bigr),\label{e:transfer}\\
 \bar X_{m,n}-G^*\bar\Delta^*_{m,n}&=-G^*\,T_{m,n}(X),\label{e:X-transfer}\\
 \cent{(\thetaPR_{m,n})}&-\bar X_{m,n}\nonumber\\
 &=G^*\bigl(\cent{(\bar q_{m,n})}+\cent{N_{m,n}}-\cent{T_{m,n}(\tiltheta-X)}\bigr).\label{e:linear-transfer}
\end{align}
Moreover,  with $\barfPR_{m,n}\eqdef L^{-1}\sum_{k=m}^{n-1}\barf(\theta_k)$,  we have $\barfPR_{m,n}=A^*(\thetaPR_{m,n}-\theta^*)+\bar q_{m,n}$,  and
\begin{align}
 \norm{\bar q_{m,n}}_2&\le\frac CL\sum_{k=m}^{n-1}z_k^2,
 \label{e:qbar-window}\\
 L\norm{T_{m,n}(\tiltheta)}_2&\le\frac{z_n}{\alpha_n}+\frac{z_m}{\alpha_{m+1}}+\sum_{k=m+1}^{n-1}z_k\bigl(\alpha_{k+1}^{-1}-\alpha_k^{-1}\bigr),\label{e:T-bounds}\\
 L\norm{N_{m,n}}_2&\le C\eb^{-1}\Bigl(\sum_{k=m}^{n-1}z_k^2\Bigr)^{1/2}
 \quad\text{(i.i.d.)},\nonumber\\
 L\norm{N_{m,n}}_2&\le C\Bigl(\sum_{k=m}^{n-1}z_k^2\Bigr)^{1/2}+C\,\frac{z_m+z_{n-1}}{\eb}\nonumber\\
 &\quad+\frac{C}{\eb^2}\sum_{k=m+1}^{n-1}\alpha_k(1+z_{k-1})
 \quad\text{(zig-zag)}.\label{e:N-uncentered}
\end{align}
\end{lemma}

\begin{proof}
The identities are obtained by averaging the recursion over the window,  and the bounds by summation by parts and the Poisson decomposition of Appendix~\ref{s:AppPoisson}.

\whamrm{Step 1: the identities.}
Since $\theta_{k+1}-\theta_k=\alpha_{k+1}f(\theta_k,\Phi_{k+1})$ and $f=\barf+\tilf$, averaging over the window gives $T_{m,n}(\tiltheta)=\barfPR_{m,n}+\bar\Delta^*_{m,n}+N_{m,n}$, because $\tilf_{\theta^*}(\Phi_{k+1})=f(\theta^*,\Phi_{k+1})=\Delta^*_{k+1}$ by $\barf(\theta^*)=0$. By \Cref{t:A*}, $\barf(\theta_k)=A^*\tiltheta_k+q(\tiltheta_k)$, so $\barfPR_{m,n}=A^*(\thetaPR_{m,n}-\theta^*)+\bar q_{m,n}$, and solving with $G^*=-[A^*]^{-1}$ gives \eqref{e:transfer}. For \eqref{e:X-transfer}: $T_{m,n}(X)=A^*\bar X_{m,n}+\bar\Delta^*_{m,n}$ by \eqref{e:Xlinear}. Subtracting \eqref{e:X-transfer} from \eqref{e:transfer} (the operator $T_{m,n}$ is linear in $\zeta$) and centering, using $\Expect[\bar X_{m,n}]=0$, gives \eqref{e:linear-transfer}.

\whamrm{Step 2: summation by parts.}
For any sequence $\zeta$,
\begin{equation}
 L\,T_{m,n}(\zeta)=\frac{\zeta_n}{\alpha_n}-\frac{\zeta_m}{\alpha_{m+1}}-\sum_{k=m+1}^{n-1}\zeta_k\Bigl(\frac1{\alpha_{k+1}}-\frac1{\alpha_k}\Bigr),
 \label{e:sumparts}
\end{equation}
and the bound on $T_{m,n}(\tiltheta)$ follows since $\alpha_{k+1}^{-1}-\alpha_k^{-1}\ge0$. The bound on $\bar q_{m,n}$ is \eqref{e:qbounds}.

\whamrm{Step 3: the Poisson decomposition of $N_{m,n}$.}
Substituting \eqref{e:DeltaPoisson} at $\theta_k$ and at $\theta^*$ into \eqref{e:window-def},  and summing by parts with $H_k\eqdef h_{\theta_k}-h_{\theta^*}$,
\begin{equation}
 \begin{split}
 LN_{m,n}=\sum_{k=m}^{n-1}\bigl[\MD_{k+1}(\theta_k)-\MD^*_{k+1}\bigr]+H_m(\Phi_m)&\\
 -H_{n-1}(\Phi_n)+\sum_{k=m+1}^{n-1}\bigl[h_{\theta_k}(\Phi_k)-h_{\theta_{k-1}}(\Phi_k)\bigr]&.
 \end{split}
 \label{e:adapt}
\end{equation}
The first sum consists of martingale differences, so by orthogonality and \eqref{e:D-lip} its $L_2$ norm is at most $C\ell(\sum z_k^2)^{1/2}$, with $\ell=1/\eb$ in i.i.d.\ exploration and $\ell=C$ in zig-zag exploration. In i.i.d.\ exploration, $h_\theta=0$ and the remaining terms vanish. In zig-zag exploration, the Lipschitz bound $C/\eb$ on $\theta\mapsto h_\theta$ in \eqref{e:h-bounds} gives $C(z_m+z_{n-1})/\eb$ for the boundary terms, and $\norm{h_{\theta_k}-h_{\theta_{k-1}}}\le C\eb^{-1}\norm{\theta_k-\theta_{k-1}}\le C\eb^{-2}\alpha_k(1+\norm{\theta_{k-1}})$ for the last sum, by \eqref{e:fLip}.
\end{proof}

\subsection{Comparison with the linear recursion at a single time}
\label{s:AppPoint}

Let $\Pi_{k,j}=(I+\alpha_kA^*)\cdots(I+\alpha_{j+1}A^*)$ for $k>j$ and $\Pi_{j,j}=I$.

\begin{lemma}[Products]
\label[lemma]{t:pr-product}
$\norm{\Pi_{k,j}}\le Ce^{-c(\SAtime_k-\SAtime_j)}$ for $0\le j\le k$, with $C,c$ depending only on $A^*$ and $\rho$, and uniform in $\eb\in(0,\ebar]$,  provided $\alpha_0\le\bar\alpha$ when $\rho=0$.
\end{lemma}

\begin{proof}
Since $A^*$ is Hurwitz, solve $A^{*\transpose}H+HA^*=-I$ with $H>0$, and note that $H$ and $\norm{A^*}$ are bounded uniformly in $\eb$ since $A^*=-\Sigmaqsa\nabla^2\Obj\,(\theta^\opt)+O(\eb)$ by \Cref{t:A*}. In the norm $\norm{x}_H^2=x^\transpose Hx$, $\norm{(I+\alpha_iA^*)x}_H^2=\norm{x}_H^2-\alpha_i\norm{x}^2+\alpha_i^2\norm{A^*x}_H^2\le(1-c\alpha_i)\norm{x}_H^2$ for $\alpha_i\le\bar\alpha$, a threshold independent of $\eb$. This gives the claim for products of such factors. If $\rho>0$, the finitely many factors with $\alpha_i>\bar\alpha$ have $H$-norm at most a constant, and the exponent is adjusted by a constant; if $\rho=0$ take $\alpha_0\le\bar\alpha$.
\end{proof}

\begin{lemma}[Linear comparison]
\label[lemma]{t:pr-linear}
Assume (A1)--(A4) and (A5)(i)--(ii) with $0<\eb\le\ebar$. For all $k\ge0$,
\begin{equation}
 \norm{\tiltheta_k-X_k}_4\le C_{\eb}\,\iota^2\alpha_k,\qquad \norm{X_k}_4\le C_{\eb}\sqrt{\alpha_k}.
 \label{e:point-linear}
\end{equation}
\end{lemma}

\begin{proof}
The proof compares the corrected versions of the two recursions, so that both are driven by martingale differences, and iterates the resulting linear recursion for the difference.

\whamrm{Step 1: the recursion for the difference.}
Let $Z_k=X_k+\alpha_kh_{\theta^*}(\Phi_k)$ be the corrected version of \eqref{e:Xlinear}, as in \eqref{e:y-def}. Since $\Delta^*_{k+1}=\tilf_{\theta^*}(\Phi_{k+1})$, the identity \eqref{e:DeltaPoisson} at $\theta^*$ gives, for $a=\alpha_{k+1}$,
\[
 \begin{gathered}
 Z_{k+1}=(I+aA^*)Z_k+a\MD^*_{k+1}+R^X_{k+1},
 \\
 R^X_{k+1}=\bigl[(a-\alpha_k)I-a\alpha_kA^*\bigr]h_{\theta^*}(\Phi_k).
 \end{gathered}
\]
Subtract this from \eqref{e:yrec}, using $\barf(Y_k)=A^*(Y_k-\theta^*)+q(Y_k-\theta^*)$ from \Cref{t:A*}. For $S_k=Y_k-\theta^*-Z_k$,
\begin{equation}
 \begin{gathered}
 S_{k+1}=(I+aA^*)S_k+\clM_{k+1}+\clQ_{k+1},\\
 \clM_{k+1}=a\bigl[\MD_{k+1}(\theta_k)-\MD^*_{k+1}\bigr],
 \\
 \clQ_{k+1}=a\,q(Y_k-\theta^*)+R_{k+1}-R^X_{k+1}.
 \end{gathered}
 \label{e:point-recursion}
\end{equation}

\whamrm{Step 2: the forcing terms.}
By \eqref{e:qbounds} and \eqref{e:mom} (with $2p=8$), combined with \eqref{e:y-distance} (for $k<K$ the bounds \eqref{e:y-distance} hold with a constant $C_{\eb}$,  by \eqref{e:h-bounds}), $\norm{a\,q(Y_k-\theta^*)}_4\le Ca\norm{Y_k-\theta^*}_8^2\le C_{\eb}\iota^2a\alpha_k$; the other terms of $\clQ_{k+1}$ satisfy the same bound by \eqref{e:y-distance}, $|a-\alpha_k|\le C\alpha_k^2$ (\Cref{t:pr-steps}(i)) and $\norm{h_{\theta^*}}\le C/\eb$. By \eqref{e:D-lip}, $\norm{\clM_{k+1}}_4\le C_{\eb}a\norm{\tiltheta_k}_4\le C_{\eb}\iota a^{3/2}$, and $\Expect[\clM_{k+1}\mid\clF_k]=0$ by \Cref{t:pr-poisson}. Thus, using $\alpha_k\le2^\rho a$,
\begin{equation}
 \begin{gathered}
 \norm{\clQ_{k+1}}_4\le C_{\eb}\iota^2\alpha_{k+1}^2,\qquad\norm{\clM_{k+1}}_4\le C_{\eb}\iota\,\alpha_{k+1}^{3/2},
 \\
 \Expect[\clM_{k+1}\mid\clF_k]=0 .
 \end{gathered}
 \label{e:point-forcing}
\end{equation}

\whamrm{Step 3: iteration.}
Iterate \eqref{e:point-recursion}:  $S_k=\Pi_{k,0}S_0+\sum_{j\le k}\Pi_{k,j}(\clM_j+\clQ_j)$.
For martingale differences $\clH_j$ the inequality $\norm{\sum_j\clH_j}_4^2\le C\sum_j\norm{\clH_j}_4^2$ holds: with $\clS=\sum_{i<j}\clH_i$, $x=\norm{\clS}_4$ and $y=\norm{\clH_j}_4$, the term of $\Expect\norm{\clS+\clH_j}^4$ linear in $\clH_j$ has mean zero and H\"older's inequality bounds the others, so $\Expect\norm{\clS+\clH_j}^4\le x^4+6x^2y^2+4xy^3+y^4\le(x^2+4y^2)^2$. The matrices $\Pi_{k,j}$ are deterministic, so this applies to $\clH_j=\Pi_{k,j}\clM_j$. By \Cref{t:pr-product} and \eqref{e:conv},
\begin{gather*}
 \Bigl\|\sum_{j\le k}\Pi_{k,j}\clQ_j\Bigr\|_4\le C_{\eb}\iota^2\sum_{j\le k}e^{-c(\SAtime_k-\SAtime_j)}\alpha_j^2\le C_{\eb}\iota^2\alpha_k,\\
 \Bigl\|\sum_{j\le k}\Pi_{k,j}\clM_j\Bigr\|_4\le C_{\eb}\iota\Bigl(\sum_{j\le k}e^{-2c(\SAtime_k-\SAtime_j)}\alpha_j^3\Bigr)^{1/2}\le C_{\eb}\iota\alpha_k .
\end{gather*}
The initial term satisfies $\norm{\Pi_{k,0}S_0}_4\le C_{\eb}\iota e^{-c\SAtime_k}\le C_{\eb}\iota\alpha_k$, since $\SAtime_k\ge ck^{1-\rho}$ by \Cref{t:pr-steps}(iv). Hence $\norm{S_k}_4\le C_{\eb}\iota^2\alpha_k$. Since $\tiltheta_k-X_k=S_k-\alpha_k(h_{\theta_k}-h_{\theta^*})(\Phi_k)$ and the last term has $L_4$ norm at most $C_{\eb}\alpha_k\norm{\tiltheta_k}_4\le C_{\eb}\iota\alpha_k^{3/2}$ by \eqref{e:h-bounds} and \eqref{e:mom}, the first bound in \eqref{e:point-linear} follows. For the second, apply the first to the run started at $\theta_0=\theta^*$ with the same probes (so that $\iota=1$ and $X_0=0=\tiltheta_0'$): its iterates satisfy $\norm{\tiltheta_k'}_4\le C_{\eb}\sqrt{\alpha_k}$ by \eqref{e:mom} and $\norm{\tiltheta_k'-X_k}_4\le C_{\eb}\alpha_k$, hence $\norm{X_k}_4\le C_{\eb}\sqrt{\alpha_k}$.
\end{proof}

\subsection{The averaged remainder and the change of the disturbance}
\label{s:AppQbar}

\begin{lemma}[Centered remainder and centered noise]
\label[lemma]{t:pr-qbar}
Under the assumptions of \Cref{t:pr-linear},
\begin{equation}
 \begin{gathered}
 \norm{\cent{(\bar q_{m,n})}}_2\le\frac{C_{\eb}}L\Bigl[\Bigl(\sum_{k=m}^{n-1}\alpha_k\Bigr)^{1/2}+\iota^3\sum_{k=m}^{n-1}\alpha_k^{3/2}\Bigr],
 \\
 \norm{\cent{N_{m,n}}}_2\le\frac{C_{\eb}}L\Bigl[\iota\Bigl(1+\sum_{k=m}^{n-1}\alpha_k\Bigr)^{1/2}+\iota^2\sum_{k=m}^{n-1}\alpha_k^{3/2}\Bigr].
 \end{gathered}
 \label{e:qbar-bounds}
\end{equation}
\end{lemma}

\begin{proof}
The two bounds are obtained separately;  for each,  the strategy is to replace the summands by functions of the linear iterates or of the stationary chain,  whose correlations decay,  and to bound the replacement error by \Cref{t:pr-linear}.

\whamrm{Step 1: the remainder.} By \eqref{e:qbounds}, \eqref{e:mom} and \eqref{e:point-linear},
$\norm{q(\tiltheta_k)-q(X_k)}_2\le C(\norm{\tiltheta_k}_4+\norm{X_k}_4)\norm{\tiltheta_k-X_k}_4\le C_{\eb}\iota^3\alpha_k^{3/2}$. Centering is a contraction in $L_2$, so it suffices to bound $\sigma^2\eqdef\trace\Cov\bigl(L^{-1}\sum_{k=m}^{n-1}q(X_k)\bigr)$. For $i<j$ let $X_j'$ be the solution of \eqref{e:Xlinear} in which all innovations up to and including $W_i$ are replaced by independent copies. Then $X_j'$ has the law of $X_j$ and is independent of $X_i$. The driving terms agree from index $i+1$ on in i.i.d.\ exploration and from $i+2$ on in zig-zag exploration, since $\Delta^*_{i+1}$ is a function of $(W_i,W_{i+1})$, so
\[
 X_j-X_j'=\Pi_{j,i}(X_i-X_i')+\alpha_{i+1}\Pi_{j,i+1}(\Delta^*_{i+1}-\Delta^{*\prime}_{i+1}),
\]
where the second term is zero in i.i.d.\ exploration, and $\norm{\Delta^*_{i+1}}\le C_{\eb}$ by \eqref{e:fLip}. By \Cref{t:pr-product} and \eqref{e:point-linear}, $\norm{X_j-X_j'}_4\le C_{\eb}e^{-c(\SAtime_j-\SAtime_i)}\sqrt{\alpha_i}$. Therefore, since $q(X_j')$ is independent of $X_i$ and has the mean of $q(X_j)$,
\[
 \begin{aligned}
 \bigl|\Expect\bigl[{\cent{q(X_i)}}^{\transpose}\,\cent{q(X_j)}\bigr]\bigr|
 &=\bigl|\Expect\bigl[{\cent{q(X_i)}}^{\transpose}\bigl(q(X_j)-q(X_j')\bigr)\bigr]\bigr|
 \\
 &\le C_{\eb}\alpha_i^2e^{-c(\SAtime_j-\SAtime_i)} ,
 \end{aligned}
\]
where $\cent{q(X_i)}=q(X_i)-\Expect[q(X_i)]$.
Indeed the first factor has $L_2$ norm at most $C\alpha_i$ by \eqref{e:qbounds} and \eqref{e:point-linear}, and the second at most $C_{\eb}\sqrt{\alpha_j\alpha_i}\,e^{-c(\SAtime_j-\SAtime_i)}$, with $\alpha_j\le\alpha_i$; the case $j=i$ uses $\norm{q(X_i)}_2^2\le C_{\eb}\alpha_i^2$. Summing over $j\ge i$ with the second bound in \eqref{e:conv}, and then over $i$, gives $\sigma^2\le C_{\eb}L^{-2}\sum_{k=m}^{n-1}\alpha_k$, and hence the first bound in \eqref{e:qbar-bounds}.

\whamrm{Step 2: the noise.} In i.i.d.\ exploration, $N_{m,n}=L^{-1}\sum_k[\MD_{k+1}(\theta_k)-\MD^*_{k+1}]$ is a martingale average with mean zero, and its $L_2$ norm is at most $C_{\eb}L^{-1}(\sum z_k^2)^{1/2}\le C_{\eb}\iota L^{-1}(\sum\alpha_k)^{1/2}$ by \eqref{e:D-lip} and \eqref{e:mom}. In zig-zag exploration use \eqref{e:adapt}. The martingale sum is bounded in the same way. The boundary terms are at most $C_{\eb}\iota$, by \eqref{e:h-bounds} and \eqref{e:mom}. For the last sum, integrate along the segment from $\theta_{k-1}$ to $\theta_k$, with $e_k=\theta_k-\theta_{k-1}=\alpha_kf(\theta_{k-1},\Phi_k)$:
\begin{equation}
 h_{\theta_k}(\Phi_k)-h_{\theta_{k-1}}(\Phi_k)=\alpha_k\,\partial_\theta h_{\theta^*}(\Phi_k)\,\Delta^*_k+\clU_k,
 \label{e:h-taylor}
\end{equation}
\[
 \begin{aligned}
 \clU_k=\int_0^1\bigl[\partial_\theta h_{\theta_{k-1}+te_k}(\Phi_k)-\partial_\theta h_{\theta^*}(\Phi_k)\bigr]e_k\,dt&
 \\
 +\alpha_k\,\partial_\theta h_{\theta^*}(\Phi_k)\bigl[f(\theta_{k-1},\Phi_k)-f(\theta^*,\Phi_k)\bigr]&.
 \end{aligned}
\]
The Jacobian of $h_\theta$ is Lipschitz with constant $C/\eb$ (\Cref{t:pr-poisson}(ii)), $\norm{e_k}_4\le C_{\eb}\iota\alpha_k$ by \eqref{e:fLip} and \eqref{e:mom}, and $\norm{\tiltheta_{k-1}}_4\le C_{\eb}\iota\sqrt{\alpha_{k-1}}$, so $\norm{\clU_k}_2\le C_{\eb}\iota^2\alpha_k^{3/2}$. The leading coefficient $g(\Phi_k)\eqdef\partial_\theta h_{\theta^*}(\Phi_k)\,\Delta^*_k$ is a bounded function of the stationary chain, with $\norm{g}_\infty\le C_{\eb}$, and $g(\Phi_i)$, $g(\Phi_j)$ are independent for $|i-j|\ge2$. Hence $\norm{\cent{\bigl(\sum_k\alpha_kg(\Phi_k)\bigr)}}_2^2\le C_{\eb}\sum_k(\alpha_k^2+\alpha_k\alpha_{k+1})\le C_{\eb}\sum_k\alpha_k^2$, and $\sum\alpha_k^2\le\sum\alpha_k$. Combining the pieces and centering (the martingale part has mean zero) gives the second bound in \eqref{e:qbar-bounds}.
\end{proof}

\subsection{Covariance of the PR average}
\label{s:AppCovProof}

The following lemma is the finite-$n$ form of \Cref{t:accel}~(ii).

\begin{lemma}[Fluctuations and covariance of the PR average]
\label[lemma]{t:pr-cov}
Let $0<\eb\le\ebar$, $0\le m\le\mu n$, and
\begin{equation}
 r_n\eqdef C_{\eb}\Bigl(\frac{1}{n\sqrt{\alpha_n}}+\iota^3\sqrt{\frac{\alpha_n}{n}}
        +\iota^3\alpha_n^{3/2}\Bigr).
 \label{e:rn}
\end{equation}
Then, with $C_{\eb}$ independent of the law of $\theta_0$:
\begin{romannum}
\item \textup{(linear comparison)}
$\norm{\cent{(\thetaPR_{m,n})}-\bar X_{m,n}}_2
 \le C_{\eb}\iota^3\bigl(\sqrt{\alpha_n/n}+\alpha_n^{3/2}\bigr)$;
\item \textup{(frozen-disturbance approximation)}
$\norm{\cent{(\thetaPR_{m,n})}-G^*\bar\Delta^*_{m,n}}_2\le r_n$;
\item \textup{(covariance)}
\begin{equation}
 \begin{split}
 \Bigl\|\Cov(\thetaPR_{m,n})&-\frac1L\SigmaPR\Bigr\|
  \\
  &\le 2\sigmaPR_L\,r_n+r_n^2+\frac1{L^2}\bigl\|G^*(C_1+C_1^\transpose)G^{*\transpose}\bigr\|;
 \end{split}
 \label{e:pr-cov-limit}
\end{equation}
\item \textup{(limit)} if $1/3<\rho<1$, then
\[
\bigl\|L\,\Cov(\thetaPR_{m,n})-\SigmaPR\bigr\|\le C_{\eb}\iota^6\,n^{-\frac12\min\{1-\rho,\,3\rho-1\}}
\]
which tends to zero as $n\to\infty$.
\end{romannum}
\end{lemma}

The first term of $r_n$ in (ii) bounds $\norm{\bar X_{m,n}-G^*\bar\Delta^*_{m,n}}_2$.    The next lemma is the finite-$L$ form of \Cref{t:accel}~(iii)--(iv).

\begin{lemma}[Covariance and $\eb$]
\label[lemma]{t:pr-scale}
Let $0<\eb\le\ebar$. The constants below do not depend on $\eb$, $L$ or $m$.
\begin{romannum}
\item In i.i.d.\ exploration, \ $\sigmaPR_L\le\dfrac{C}{\sqrt L}\Bigl(\dfrac{|\Obj_*|}{\eb}+\eb\Bigr)$,  and \eqref{e:iid-leading} holds.
\item In zig-zag exploration, \ $\sigmaPR_L\le\dfrac{C}{\sqrt L}\Bigl(\dfrac{|\Obj_*|}{\eb\sqrt L}+\eb\Bigr)$,  and \eqref{e:zz-limit} holds.
\end{romannum}
\end{lemma}

\subsection{Proofs of \texorpdfstring{\Cref{t:accel}~(i) and \Cref{t:pr-cov}}{the bias, mean-square error and covariance bounds}}

Throughout this subsection the elementary sums of \Cref{t:pr-steps}(iv) are used: $\sum_{k=m}^{n-1}\alpha_k\le Cn\alpha_n$, $\sum_{k=m}^{n-1}\alpha_k^{3/2}\le C(\sqrt{n\alpha_n}+n\alpha_n^{3/2})$ and $1+\log(n+1)\le C\sqrt{n\alpha_n}$; also $L\ge(1-\mu)n$.

\whamrm{Bias, \eqref{e:bias}.} By \Cref{t:pr-linear}, $\norm{\Expect[\tiltheta_k]}=\norm{\Expect[\tiltheta_k-X_k]}\le C_{\eb}\iota^2\alpha_k$, since $\Expect[X_k]=0$. Averaging over the window gives $\norm{\Expect[\thetaPR_{m,n}]-\theta^*}\le C_{\eb}\iota^2L^{-1}\sum_{k<n}\alpha_k\le C_{\eb}\iota^2\alpha_n$.

\whamrm{Linear comparisons, \Cref{t:pr-cov}(i)--(ii).} The window sum of the increments of $X$ obeys,
by \eqref{e:sumparts},
\[
\begin{aligned}
L\norm{T_{m,n}(X)}_4 &\le \frac{\norm{X_n}_4}{\alpha_n}+\frac{\norm{X_m}_4}{\alpha_{m+1}}
\\
&\quad +\sum_{k}\norm{X_k}_4\bigl(\alpha_{k+1}^{-1}-\alpha_k^{-1}\bigr)
\le \frac{C_{\eb}}{\sqrt{\alpha_n}}\,:
\end{aligned}
\]
the endpoint terms are bounded by \eqref{e:point-linear}, and the sum because
$\sqrt{\alpha_k}(\alpha_{k+1}^{-1}-\alpha_k^{-1})=(1+\sqrt{\alpha_k/\alpha_{k+1}})(\alpha_{k+1}^{-1/2}-\alpha_k^{-1/2})$, whose first factor is bounded and whose second telescopes. Thus
\begin{equation}
 \norm{T_{m,n}(X)}_2\le\frac{C_{\eb}}{L\sqrt{\alpha_n}} .
 \label{e:T-X}
\end{equation}
For $\zeta=\tiltheta-X$, $\norm{\zeta_k}_4\le C_{\eb}\iota^2\alpha_k$ and $\alpha_k(\alpha_{k+1}^{-1}-\alpha_k^{-1})=\alpha_k/\alpha_{k+1}-1\le\rho/k$ by \Cref{t:pr-steps}(i); so
\begin{equation}
 \norm{T_{m,n}(\tiltheta-X)}_2\le C_{\eb}\iota^2\frac{1+\log(n+1)}{L}\le C_{\eb}\iota^2\sqrt{\alpha_n/n}.
 \label{e:T-diff}
\end{equation}
Insert \eqref{e:T-diff} and \Cref{t:pr-qbar} in \eqref{e:linear-transfer}. With the sums above, each of the three terms is at most
$C_{\eb}\iota^3(\sqrt{\alpha_n/n}+\alpha_n^{3/2})$ (here we use $\iota^3L^{-1}\sum\alpha_k^{3/2}\le C\iota^3(\alpha_n^{3/2}+(1+\log(n+1))/n)$ and $(1+\log(n+1))/n\le C\sqrt{\alpha_n/n}$). This is \Cref{t:pr-cov}(i). Adding \eqref{e:X-transfer} and \eqref{e:T-X} gives (ii), with $r_n$ as in \eqref{e:rn}.

\whamrm{Covariance, (iii)--(iv).} Let $\clG=G^*\bar\Delta^*_{m,n}$ and $J=\cent{(\thetaPR_{m,n})}-\clG$; both have mean zero, $\norm{\clG}_2=\sigmaPR_L$ and $\norm J_2\le r_n$ by (ii). Then $\Cov(\thetaPR_{m,n})-\SigmaPR_L=\Expect[\clG J^\transpose+J\clG^\transpose+JJ^\transpose]$, whose norm is at most $2\sigmaPR_Lr_n+r_n^2$ by the Cauchy--Schwarz inequality. Together with the exact identity \eqref{e:frozen-cov} this is \eqref{e:pr-cov-limit}. For (iv): by \Cref{t:pr-scale}, $\sigmaPR_L\le C_{\eb}L^{-1/2}$, so $L(2\sigmaPR_Lr_n+r_n^2)\le C_{\eb}(\sqrt n\,r_n+nr_n^2)$, and
$\sqrt n\,r_n\le C_{\eb}\iota^3\bigl(n^{-(1-\rho)/2}+n^{-\rho/2}+n^{-(3\rho-1)/2}\bigr)\le C_{\eb}\iota^3n^{-\frac12\min\{1-\rho,\,3\rho-1\}}$ for $1/3<\rho<1$ (for $\rho>1/2$ the minimum of the three exponents is $1-\rho$; for $\rho\le1/2$ it is $3\rho-1$); also $nr_n^2\le C_{\eb}\iota^6 n^{-\min\{1-\rho,3\rho-1\}}$. The term $L^{-1}\norm{G^*(C_1+C_1^\transpose)G^{*\transpose}}$ is $O(1/n)$.

\whamrm{Mean-square error, \eqref{e:mse}.} Use the uncentered identity \eqref{e:transfer} with $z_k\le C_{\eb}\iota_4\sqrt{\alpha_k}$, from \eqref{e:mom} with $p=2$. By \eqref{e:qbar-window}, $\norm{\bar q_{m,n}}_2\le C_{\eb}\iota_4^2\alpha_n$ and, by the same telescoping argument as for $X$ above, $\norm{T_{m,n}(\tiltheta)}_2\le C_{\eb}\iota_4/(L\sqrt{\alpha_n})\le C_{\eb}\iota_4n^{-1/2}$ (as $n^{-1+\rho/2}\le n^{-1/2}$). By \eqref{e:N-uncentered}, $\norm{N_{m,n}}_2\le C_{\eb}\iota_4(n^{-1/2}+\alpha_n)$: in zig-zag exploration the last term of \eqref{e:N-uncentered} contributes $C_{\eb}\alpha_n(1+\iota_4)$ and the boundary terms $O_{\eb}(\iota_4/n)$. Finally $\sigmaPR_L\le C_{\eb}n^{-1/2}$ by \Cref{t:pr-scale}. Hence $\norm{\thetaPR_{m,n}-\theta^*}_2\le C_{\eb}\iota_4^2(n^{-1/2}+\alpha_n)$, and squaring gives \eqref{e:mse}.

\qed

\subsection{A computable proxy for the covariance}

\begin{remark}[A computable proxy for the covariance]
\label{r:proxy}
Let $\Pi_{k,j}=(I+\alpha_kA^*)\cdots(I+\alpha_{j+1}A^*)$ for $k>j$ and $\Pi_{j,j}=I$.
Then $\bar X_{m,n}=\sum_{j=1}^{n-1}K_j\Delta^*_j$ with
$K_j=\frac{\alpha_j}{L}\sum_{k=\max(m,j)}^{n-1}\Pi_{k,j}$, and by \eqref{e:frozen},
\begin{equation}
 \begin{split}
 \Cov(\bar X_{m,n})=\sum_{j=1}^{n-1}&K_jC_0K_j^\transpose
   \\
   &+\sum_{j=1}^{n-2}\bigl(K_jC_1K_{j+1}^\transpose+K_{j+1}C_1^\transpose K_j^\transpose\bigr),
 \end{split}
 \label{e:linear-cov}
\end{equation}
where $C_1=0$ for i.i.d.\ exploration. For a constant step-size $\alpha$ and $F=I+\alpha A^*$,
$K_j=L^{-1}F^{(m-j)_+}\bigl(I-F^{\,n-\max(m,j)}\bigr)G^*$.
Since
$\Expect[\bar X_{m,n}]=0$, \Cref{t:pr-cov}~(i) bounds the difference between
$\norm{\cent{(\thetaPR_{m,n})}}_2$ and $\sqrt{\trace\Cov(\bar X_{m,n})}$ by
$C_{\eb}\,\iota^3\bigl(\sqrt{\alpha_n/n}+\alpha_n^{3/2}\bigr)$,
which is $o(n^{-1/2})$ for $1/3<\rho<1$.
\end{remark}

\subsection{Proofs of \texorpdfstring{\Cref{t:Asympt_target} and \Cref{t:gradavg}}{the corollaries}}
\label{s:AppCorollaries}

\whamrm{Proof of \Cref{t:Asympt_target}.}
Part (i) is \Cref{t:pr-cov}(iv). For (ii), the identity of \Cref{t:pr-window} gives, after centering,
$\cent{(\barfPR_{m,n})}=A^*\cent{(\thetaPR_{m,n})}+\cent{(\bar q_{m,n})}$.
By \Cref{t:pr-qbar} and the sums of \Cref{t:pr-steps}(iv),
$\norm{\cent{(\bar q_{m,n})}}_2\le C_{\eb}\iota^3\bigl(\sqrt{\alpha_n/n}+\alpha_n^{3/2}\bigr)=o(n^{-1/2})$ for $\rho>1/3$.
Also $\norm{\cent{(\thetaPR_{m,n})}}_2\le\sigmaPR_L+r_n\le C_{\eb}\,\iota^3\, n^{-1/2}$ by \Cref{t:pr-cov}(ii) and \Cref{t:pr-scale}. Hence
\[
 \begin{aligned}
 \bigl\|L\Cov(\barfPR_{m,n})&-A^*\,L\Cov(\thetaPR_{m,n})\,A^{*\transpose}\bigr\|
 \\
 &\le L\bigl(2\norm{A^*}\,\norm{\cent{(\thetaPR_{m,n})}}_2\,\norm{\cent{(\bar q_{m,n})}}_2\\
 &\hspace{6.5em}+\norm{\cent{(\bar q_{m,n})}}_2^2\bigr)\longrightarrow0 ,
 \end{aligned}
\]
and by part (i), $A^*\,L\Cov(\thetaPR_{m,n})\,A^{*\transpose}\to A^*\SigmaPR A^{*\transpose}=\Sigma_{\Delta^*}$, since $A^*G^*=-I$. \qed

\whamrm{Proof of \Cref{t:gradavg}.}
The Hessian of $\Obj$ is Lipschitz by (A2), so for each $k$,
$\nabla\Obj\,(\theta_k)=\nabla\Obj\,(\theta^*)+\nabla^2\Obj\,(\theta^*)\tiltheta_k+u_k$ with $\norm{u_k}\le C\norm{\tiltheta_k}^2$. Averaging over the window gives the stated identity with $\clE_{m,n}=L^{-1}\sum_{k=m}^{n-1}u_k$, and
$\norm{\clE_{m,n}}_2\le CL^{-1}\sum_kz_k^2\le C_{\eb}\iota_4^2L^{-1}\sum_k\alpha_k\le C_{\eb}\iota_4^2\alpha_n$,
by \eqref{e:mom} and \Cref{t:pr-steps}(iv). For the covariance limit: $\nabla\Obj\,(\theta^*)$ is deterministic, so
$\cent{(\nabobjPR_{m,n})}=\nabla^2\Obj\,(\theta^*)\cent{(\thetaPR_{m,n})}+\cent{\clE_{m,n}}$, and for $1/2<\rho<1$ the error satisfies $\sqrt L\,\norm{\cent{\clE_{m,n}}}_2\le C_{\eb}\iota_4^2\sqrt n\,\alpha_n\to0$. As in the previous proof, the cross terms vanish in the limit and \Cref{t:pr-cov}(iv) gives
$\lim_n L\Cov(\nabobjPR_{m,n})=\nabla^2\Obj\,(\theta^*)\,\SigmaPR\,\nabla^2\Obj\,(\theta^*)$. \qed

\subsection{Proof of \texorpdfstring{\Cref{t:pr-uniform}(ii)}{the uniform window bound}}
\label{s:AppWindowProof}

Apply the identity \eqref{e:transfer}. By part (i), proved in \Cref{s:AppUniformA}, $z_k\le CE_k\le CE$ for $k\ge m$, since $E_k$ is nonincreasing; recall $E=E_m$. Then:
\begin{itemize}[leftmargin=1.5em,itemsep=2pt]
\item $\norm{\bar q_{m,n}}_2\le CE^2$ by \eqref{e:qbar-window}.
\item The coefficients of $z_k$ in the bound \eqref{e:T-bounds} for $L\norm{T_{m,n}(\tiltheta)}_2$ sum to at most $2/\alpha_n$, because $\sum_{k=m+1}^{n-1}(\alpha_{k+1}^{-1}-\alpha_k^{-1})=\alpha_n^{-1}-\alpha_{m+1}^{-1}$; hence $\norm{T_{m,n}(\tiltheta)}_2\le CE/(L\alpha_n)$.
\item In i.i.d.\ exploration, \eqref{e:N-uncentered} gives $\norm{N_{m,n}}_2\le C\eb^{-1}L^{-1}\sqrt L\,E=CE/(\eb\sqrt L)$. In zig-zag exploration, using $\sum_{k=m+1}^{n-1}\alpha_k\le L\alpha_{m+1}$,
$\norm{N_{m,n}}_2\le C\bigl(E/\sqrt L+E/(\eb L)+\alpha_{m+1}(1+E)/\eb^2\bigr)$.
\end{itemize}
Since $\norm{G^*\bar\Delta^*_{m,n}}_2=\sigmaPR_L$ and $\norm{G^*}\le C$ by \Cref{t:A*}, the identity \eqref{e:transfer} gives \eqref{e:uniformiid} and \eqref{e:uniformzz}. All constants come from \Cref{t:pr-drift,t:pr-corrected,t:pr-poisson,t:pr-window}, and are uniform in $\eb\in(0,\ebar]$ under the cap $\alpha_0\le c_0\eb^2$. \qed

\subsection{Proof of \texorpdfstring{\Cref{t:pr-scale}}{the covariance scaling lemma}}
\label{s:AppScaleProof}

\whamrm{Decomposition.} The representation \eqref{e:root-noise} is the integral identity \eqref{e:f_decomp} evaluated at $\theta^*$:  $\Delta^*_k=f(\theta^*,\Phi_k)=-(\Obj_*/\upepsilon_*)\qsaprobe_k+R^*_k$ with $R^*_k=f_1(\theta^*,\Phi_k)$. Since $\nabla\Obj\,(\theta^{\opt})=0$ and the probes are bounded, $\norm{\nabla\Obj\,(\theta^*+t\upepsilon_*\qsaprobe_k)}\le L_{\Obj}(d_*+\upepsilon_*\norm{\qsaprobe_k})\le C\eb$, so $\norm{R^*_k}\le C\eb$ by \eqref{e:f_decomp}. As $\Expect[\Delta^*_k]=0$ and $\Expect[\qsaprobe_k]=0$, also $\Expect[R^*_k]=0$. Each $R^*_k$ is a function of $\Phi_k$, so it has the same independence across lags $\ge2$ as $\Delta^*_k$. In both exploration models $\norm{\Delta^*_k}_2\le C(|\Obj_*|/\eb+\eb)$.

\whamrm{(i).} In i.i.d.\ exploration the $\Delta^*_k$ are i.i.d., so $C_1=0$ and $\SigmaPR_L=L^{-1}G^*C_0G^{*\transpose}$; hence $\sigmaPR_L=L^{-1/2}\norm{G^*\Delta^*_1}_2\le CL^{-1/2}(|\Obj_*|/\eb+\eb)$, and $\SigmaPR=G^*C_0G^{*\transpose}$. Expanding $C_0=\Expect[\Delta^*_1(\Delta^*_1)^\transpose]$ with $\Expect[\qsaprobe_1\qsaprobe_1^\transpose]=\Sigma_W$, the two cross terms are bounded in norm by $2|\Obj_*/\upepsilon_*|\,\norm{\qsaprobe_1}_2\norm{R^*_1}_2\le C|\Obj_*|$ and the term $\Expect[R^*_1(R^*_1)^\transpose]$ by $C\eb^2$, which gives \eqref{e:iid-leading}.

\whamrm{(ii).} In zig-zag exploration, by the telescoping identity \eqref{e:zz-telescope},
\[
 \bar\Delta^*_{m,n}=-\frac{\Obj_*\zsigma}{L\,\upepsilon_*}(W_n-W_m)+\frac1L\sum_{k=m}^{n-1}R^*_{k+1}.
\]
In the squared $L_2$ norm of the last sum only the diagonal and adjacent pairs contribute, each at most $C\eb^2$, so that norm is at most $C\eb/\sqrt L$. The first term has $L_2$ norm at most $C|\Obj_*|/(\eb L)$. Hence $\sigmaPR_L\le CL^{-1/2}\bigl(|\Obj_*|/(\eb\sqrt L)+\eb\bigr)$. Multiplying by $\sqrt L$, the first term tends to zero in $L_2$ as $L\to\infty$ and the second stays bounded in $L_2$; by the Cauchy--Schwarz inequality the covariance of $\sqrt L\,\bar\Delta^*_{m,n}$ has the same limit as that of $L^{-1/2}\sum_kR^*_{k+1}$. Counting lags as in \eqref{e:frozen-cov} gives $\Sigma_{\Delta^*}=\Expect[R^*_1(R^*_1)^\transpose]+\Expect[R^*_1(R^*_2)^\transpose+R^*_2(R^*_1)^\transpose]$, and each term is $O(\eb^2)$; with $\norm{G^*}\le C$ this gives $\trace\SigmaPR\le C\eb^2$. \qed

\subsection{Proof of \texorpdfstring{\Cref{t:accel}}{the acceleration theorem}}

Part (i) is established above,  and part (ii) is \Cref{t:pr-cov}~(iv).    The bounds \eqref{e:iid-leading} and \eqref{e:zz-limit} in parts (iii) and (iv) are contained in \Cref{t:pr-scale}.
It remains to establish \eqref{e:IID_var} when $\Obj(\theta^\opt)\ne0$.    The matrix $G^*\Sigma_WG^{*\transpose}$ is bounded below by $cI$ with $c>0$ independent of $\eb$,  since $\Sigma_W>0$ and $\|A^*\|\le C$  (\Cref{t:A*});   moreover  $\upepsilon_*\le C\eb$,  and $|\Obj_*|\ge \half|\Obj(\theta^\opt)|$ for all $\eb$ sufficiently small,  by \eqref{e:root}.    Hence \eqref{e:iid-leading} gives $\trace(\SigmaPR)\ge c\,\Obj(\theta^\opt)^2/\eb^2 - C$,  which implies \eqref{e:IID_var} for $\eb$ sufficiently small.    \qed

\section{Proofs of the Bias and Budget Results}
\label{s:AppBudgetSec}

\subsection{Proof of \texorpdfstring{\Cref{t:bias}}{the bias theorem}}
\label{s:AppBias}

\whamrm{Step 1: reduction of $\barOops^*$.}
We first verify the equality of the two expressions in \eqref{e:barOopsDef},  and reduce both to a form suited to computation.
Since $\uppsi(\theta,x)=\barf(\theta)-h_\theta(x)$ (\Cref{s:AppPoisson}), $\partial_\theta\uppsi\,(\theta^*,x)=A^*-\partial_\theta h_{\theta^*}(x)$, and $\Expect_\uppi[A^*f(\theta^*,\Phi_{n+1})]=A^*\Expect[\Delta^*_{n+1}]=0$; hence the first expression equals
\begin{equation}
\barOops^* = -\Expect_\uppi\bigl[\partial_\theta h_{\theta^*}(\Phi_{n+1})\,\Delta^*_{n+1}\bigr].
\label{e:barOopsReduced}
\end{equation}
For the second expression in \eqref{e:barOopsDef}: Poisson's equation \eqref{e:fishMP} gives $P\haf_\theta=\haf_\theta-\tilf_\theta$, and differentiation in $\theta$ (justified by \Cref{t:poisson-gen}(i)) yields
$\Expect[\partial_\theta\haf\,(\theta^*,\Phi_{n+1})\mid\clF_n]=\partial_\theta\haf\,(\theta^*,\Phi_n)-\partial_\theta\tilf\,(\theta^*,\Phi_n)$.
Since $f(\theta^*,\Phi_n)$ is $\clF_n$-measurable, conditioning and stationarity show that the second expression equals $-\Expect_\uppi[\partial_\theta\haf\,(\theta^*,\Phi_{n+1})f(\theta^*,\Phi_{n+1})]+\Expect_\uppi[\partial_\theta\tilf\,(\theta^*,\Phi_{n+1})f(\theta^*,\Phi_{n+1})]$.
With $\partial_\theta\tilf=\partial_\theta f-A^*$ at $\theta^*$ and $\Expect[A^*\Delta^*_n]=0$, the right-hand side equals $\Expect_\uppi[\partial_\theta\uppsi\,(\theta^*,\Phi_{n+1})f(\theta^*,\Phi_{n+1})]$, which is the first expression. This proves the equality in \eqref{e:barOopsDef}.

\whamrm{Step 2: part (i).}
In i.i.d.\ exploration, $h_\theta=0$ (\Cref{t:pr-poisson}(i)), so $\barOops^*=0$ by \eqref{e:barOopsReduced}. For the constant step-size algorithm:   by \Cref{t:JMLRcheck}(i) the assumptions of \cite{laukonmey25a} hold, and by \Cref{t:pr-poisson}(i) the disturbance $\{\Delta_{n+1}\}$ is a martingale difference sequence, so \cite[Cor.~2.4]{laukonmey25a} applies and gives $\lim_{n\to\infty}\Expect[\barf(\theta_n)]=0$.

\whamrm{Step 3: part (ii), the computation of $\barOops^*$.}
In zig-zag exploration, by \eqref{e:hExplicit},
\[
\begin{gathered}
\partial_\theta h_{\theta^*}(w',w)=-w\,\nabla\chi_\zsigma\,(\theta^*)^\transpose+\partial_\theta g_1(\theta^*,w),
\\
g_1(\theta,w)\eqdef\Expect\bigl[f_1(\theta,(w;W))\bigr]-\barf(\theta),
\end{gathered}
\]
with $W\sim\uppi_W$.  Evaluate \eqref{e:barOopsReduced} with $\Phi_{n+1}=(W_n;W_{n+1})$, so that the second coordinate is $w=W_{n+1}$, and with the decomposition \eqref{e:root-noise}:  $\Delta^*_{n+1}=-(\Obj_*/\upepsilon_*)\qsaprobe_{n+1}+R^*_{n+1}$, $\qsaprobe_{n+1}=\zsigma(W_{n+1}-W_n)$. This produces four terms:
\[
\begin{aligned}
\barOops^* &= -\Expect\Bigl[\Bigl(-W_{n+1}\nabla\chi_\zsigma\,(\theta^*)^\transpose+\partial_\theta g_1(\theta^*,W_{n+1})\Bigr)
\\
&\qquad\qquad\times\Bigl(-\frac{\Obj_*}{\upepsilon_*}\qsaprobe_{n+1}+R^*_{n+1}\Bigr)\Bigr]
\\
&\eqdef \clI_1+\clI_2+\clI_3+\clI_4,
\end{aligned}
\]
Each term is treated in turn; recall from \Cref{s:AppScaleProof} that $\norm{R^*_{n+1}}\le C\eb$.

\textit{The dominant term $\clI_1$.}  Since $\Expect[W_{n+1}W_n^\transpose]=0$ and $\Expect[W_{n+1}W_{n+1}^\transpose]=\Sigma_W$,
\[
\begin{aligned}
\clI_1&=-\frac{\Obj_*\zsigma}{\upepsilon_*}\,\Expect\bigl[W_{n+1}(W_{n+1}-W_n)^\transpose\bigr]\nabla\chi_\zsigma\,(\theta^*)
\\
&=-\frac{\Obj_*\zsigma}{\upepsilon_*}\,\Sigma_W\nabla\chi_\zsigma\,(\theta^*) .
\end{aligned}
\]
By \eqref{e:hExplicit}, $\nabla\chi_\zsigma=-\zsigma\bigl[\nabla\Obj/\upepsilon-(\Obj/\upepsilon^2)\nabla\upepsilon\bigr]$, and $\nabla\upepsilon=\eb\nabla b$. With $\Sigmaqsa=2\zsigma^2\Sigma_W$ (\Cref{t:probe-moments}),
\[
\begin{aligned}
\clI_1&=\frac{\Obj_*}{2\upepsilon_*^2}\,\Sigmaqsa\nabla\Obj\,(\theta^*)
-\frac{\Obj_*^2\,\eb}{2\upepsilon_*^3}\,\Sigmaqsa\nabla b\,(\theta^*)
\\
&=\frac{\Obj_*}{2\upepsilon_*^2}\,\Sigmaqsa\nabla\Obj\,(\theta^*)
-\frac{\Obj_*^2}{2\eb^2\,b(\theta^*)^3}\,\Sigmaqsa\nabla b\,(\theta^*),
\end{aligned}
\]
using $\upepsilon_*=\eb\,b(\theta^*)$. The second term is the dominant term of \eqref{e:barOopsZZ}. The first is $O(1)$:  by \eqref{e:meanflow_fTaylor}, $0=\barf(\theta^*)=-\Sigmaqsa\nabla\Obj\,(\theta^*)+\Deltabarf(\theta^*)$ with $\norm{\Deltabarf(\theta^*)}\le C\eb^2b(\theta^*)^2\le C\eb^2$ by \eqref{e:barbf_bdds} and \eqref{e:root}, so $\norm{\Sigmaqsa\nabla\Obj\,(\theta^*)}\le C\eb^2$ and the first term is bounded by $C$ uniformly in $\eb\in(0,\ebar]$.

\textit{The term $\clI_2$.}  $\clI_2=\Expect[W_{n+1}\nabla\chi_\zsigma\,(\theta^*)^\transpose R^*_{n+1}]$. At $\theta^*$, $\norm{\nabla\Obj\,(\theta^*)}\le C$ and $\Obj_*\le C$, so $\norm{\nabla\chi_\zsigma\,(\theta^*)}\le C/\eb$; with $\norm{R^*_{n+1}}\le C\eb$ and bounded innovations, $\norm{\clI_2}\le C$.

\textit{The term $\clI_3$.}  $\clI_3=(\Obj_*/\upepsilon_*)\,\Expect[\partial_\theta g_1(\theta^*,W_{n+1})\,\qsaprobe_{n+1}]$, of apparent order $1/\eb$; the vanishing third moments in (A3) reduce it to $O(1)$. Differentiating \eqref{e:f_decomp} in $\theta$, with $\xi=\zsigma(W-w)$ the probe attached to $(w;W)$:
\[
\begin{aligned}
\partial_\theta f_1(\theta,\phi)&=-\xi\xi^\transpose\!\int_0^1\!\nabla^2\Obj\bigl(\theta+t\upepsilon_\theta\xi\bigr)\bigl(I+t\,\xi\nabla\upepsilon(\theta)^\transpose\bigr) dt
\\
&=-\xi\xi^\transpose\nabla^2\Obj\,(\theta)+O(\eb),
\end{aligned}
\]
uniformly in $\phi$, by the Lipschitz continuity of $\nabla^2\Obj$ (A2), $\upepsilon_\theta\norm\xi\le C\eb$ at bounded $\theta$, and $\norm{\nabla\upepsilon}\le C\eb$. Averaging over $W\sim\uppi_W$, with $\Expect[\xi\xi^\transpose]=\zsigma^2(\Sigma_W+ww^\transpose)$, and using $A^*=\partial_\theta\barf\,(\theta^*)=-\Sigmaqsa\nabla^2\Obj\,(\theta^*)+O(\eb)$ (\Cref{t:A*}, with $\nabla^2\Obj\,(\theta^{\opt})=\nabla^2\Obj\,(\theta^*)+O(\eb^2)$ by (A2) and \eqref{e:root}):
\[
\begin{aligned}
\partial_\theta g_1(\theta^*,w)&=-\zsigma^2(\Sigma_W+ww^\transpose)\nabla^2\Obj\,(\theta^*)-A^*+O(\eb)
\\
&=\zsigma^2(\Sigma_W-ww^\transpose)\nabla^2\Obj\,(\theta^*)+O(\eb),
\end{aligned}
\]
since $\Sigmaqsa=2\zsigma^2\Sigma_W$. Now pair with $\qsaprobe_{n+1}=\zsigma(W_{n+1}-W_n)$: the innovation $W_n$ is independent of $W_{n+1}$ with zero mean, so only the $W_{n+1}$ part survives:
\[
\begin{aligned}
\Expect\bigl[\partial_\theta g_1&(\theta^*,W_{n+1})\,\qsaprobe_{n+1}\bigr]
\\
&=\zsigma^3\,\Expect\bigl[(\Sigma_W-WW^\transpose)\nabla^2\Obj\,(\theta^*)\,W\bigr]+O(\eb),
\end{aligned}
\]
with $W=W_{n+1}$. The term $\Expect[\Sigma_W\nabla^2\Obj\,(\theta^*)W]$ vanishes since $\Expect[W]=0$,  and $\Expect[WW^\transpose\nabla^2\Obj\,(\theta^*)W]$ is a linear combination of third moments $\Expect[W^iW^jW^k]$,  which vanish by (A3). Hence $\norm{\clI_3}\le C(\Obj_*/\upepsilon_*)\,\eb\le C$.

\textit{The term $\clI_4$.}  $\clI_4=-\Expect[\partial_\theta g_1(\theta^*,W_{n+1})\,R^*_{n+1}]$: by \Cref{t:Lip_qSGD}(ii) the Jacobian $\partial_\theta g_1$ is bounded by $C$, so $\norm{\clI_4}\le C\eb$.

Collecting the four terms gives \eqref{e:barOopsZZ}, with $\clE_{\Oops}$ the sum of the $O(1)$ contributions.

\whamrm{Step 4: part (ii), the constant step-size limit.}
By \Cref{t:JMLRcheck}(i) the assumptions of \cite{laukonmey25a} hold for 1SPSA with constant step-size $\alpha\le\bar\alpha(\eb)$. Its Thm.~2.1 establishes ergodicity of the pair $(\theta_n,\Phi_n)$, with unique invariant law $\varpi$, together with the limit
$\lim_{n\to\infty}\Expect[\barf(\theta_n)]=\alpha\,\barOops_\alpha$ and the approximation $\barOops_\alpha=\barOops^*+O(\alpha)$,
with $\barOops^*$ as in \eqref{e:barOopsDef}. Combining the two displays gives \eqref{e:TargetBiasConst}.

\whamrm{Step 5: part (iii).}
Under (A5)(iii), $b\equiv1$ on the open set $\clR\ni\theta^{\opt}$. Since $d_*\le C\eb^2$ by \eqref{e:root}, there is $\eb^0>0$ with $\theta^*\in\clR$ for all $\eb\le\eb^0$, and then $\nabla b\,(\theta^*)=0$. The dominant term of \eqref{e:barOopsZZ} vanishes, leaving $\norm{\barOops^*}=\norm{\clE_{\Oops}}\le C$ uniformly in $\eb\in(0,\eb^0]$; by \eqref{e:TargetBiasConst} the constant step-size limit is $O(\alpha)$ with coefficient bounded uniformly in $\eb$.

\whamrm{Step 6: part (iv).}
By \Cref{t:JMLRcheck}(iii) the conclusions of \cite[Thm.~2.2]{laumey24a} hold for 1SPSA under (A1) with $\rho\in(0,1)$. Part (iv) of that theorem states that for $\rho\in(0,2/3)$,
$\lim_{n\to\infty}\alpha_n^{-1}\Expect\bigl[n^{-1}\sum_{k=0}^{n-1}\barf(\theta_k)\bigr]=(1-\rho)^{-1}\barOops^*$, with $\barOops^*$ as in \eqref{e:barOopsDef}. \qed

\subsection{Proof of \texorpdfstring{\Cref{t:pr-constant}}{the constant step-size corollary}}
\label{s:AppConstant}

With $\alpha_k\equiv\alpha\le c_0\eb^2$, \Cref{t:pr-uniform}(ii) applies. As $m_n,\,n-m_n\to\infty$, $E_{m_n}\to\psi_{\textup{m}}(\alpha,\eb)$ because $e^{-cm_n\alpha}\to0$; the terms $E/(L\alpha_n)$, $E/(\eb\sqrt L)$, $E/\sqrt L$ and $E/(\eb L)$ vanish as $L=n-m_n\to\infty$, and $\sigmaPR_L\to0$ by \Cref{t:pr-scale}. Hence the limit superior in \eqref{e:constant} is at most $C\bigl[\psi_{\textup{m}}(\alpha,\eb)^2+\alpha\bigl(1+\psi_{\textup{m}}(\alpha,\eb)\bigr)/\eb^2\bigr]$, the last term appearing only in zig-zag exploration. Under the cap $\alpha\le c_0\eb^2$, $\psi_{\textup{m}}(\alpha,\eb)\le C$ and $\psi_{\textup{m}}(\alpha,\eb)^2\le C\alpha/\eb^2$ in both exploration models: in i.i.d.\ exploration this is an identity, and in zig-zag exploration, $\psi_{\textup{m}}^2\le2(\eb^2\alpha+\alpha^2/\eb^4)$ with $\eb^2\alpha\le\alpha/\eb^2$ and $\alpha^2/\eb^4\le c_0\alpha/\eb^2$. The bound is therefore $C\alpha/\eb^2$.

\whamrm{Part (ii).}   For $\alpha\le\bar\alpha(\eb)$ the joint process $\bfPsi$ is geometrically ergodic,  with unique invariant measure denoted $\varpi$,  as shown in the proof of \Cref{t:bias} using \cite{laukonmey25a}.   Consequently $\Expect[\theta_k]\to\Expect_\varpi[\theta]$ \cite[Lemma~D.6(i)]{laukonmey25a},  and the variance of the window average vanishes as $n-m_n\to\infty$ by the bound on the covariance of the PR average in \cite[Thm.~2.1]{laukonmey25a},  of order $1/(n-m_n)$,  with the coupling of its part (iii) for the transient,  so that the limit superior in \eqref{e:constant-flat} equals $\|\Expect_\varpi[\theta]-\theta^*\|$.    Write $\barf(\theta)=A^*(\theta-\theta^*)+q(\theta-\theta^*)$.   Since $\partial_\theta\barf$ is Lipschitz with a constant independent of $\eb$  (differentiate $\barf(\theta)=-\Expect_\uppi\bigl[\xi\xi^\transpose\int_0^1\nabla\Obj(\theta+t\upepsilon_\theta\xi)\,dt\bigr]$ and use (A2) and (A5)(ii)),  $\|q(x)\|\le C\|x\|^2$.    Taking expectations under $\varpi$ and applying \eqref{e:TargetBiasConst},
\[
\Expect_\varpi[\theta]-\theta^* = -\alpha\,G^*\barOops^* + G^*\Expect_\varpi[q(\theta-\theta^*)] + O_{\eb}(\alpha^2) ,
\]
and $\|\Expect_\varpi[q(\theta-\theta^*)]\|\le C\Expect_\varpi\|\theta-\theta^*\|^2\le C\psi_{\textup{m}}(\alpha,\eb)^2\le 2C(\eb^2\alpha+\alpha^2/\eb^4)$ by \Cref{t:pr-uniform}~(i),  letting $k\to\infty$.   The bound $\|\barOops^*\|\le C$ is \Cref{t:bias}~(iii).
\qed

\subsection{Proof of \texorpdfstring{\Cref{t:pr-budget}}{the budget theorem}}
\label{s:AppBudget}

Set
\begin{equation}
 \kappa=\begin{cases}\rho/2,&\text{(zig-zag)},\\ \min\{\rho/2,\,1/3\},&\text{(i.i.d.)},\end{cases}
 \label{e:kappa-def}
\end{equation}
so that $\kappa=2\gamma$ and the exponents in \eqref{e:budget} are $2\kappa$. The strategy is to apply \Cref{t:pr-uniform} with $n=N$ and to check that every term of \eqref{e:uniformiid} or \eqref{e:uniformzz} is $O\bigl((1+\norm{\theta_0-\theta^*}_4)N^{-\kappa}\bigr)$.

The cap $\alpha_0=c_0\eb^2$ is that of \Cref{t:pr-uniform}, and $\eb=\upepsilon_{\sbullet,0}N^{-\gamma}\le\upepsilon_{\sbullet,0}\le\ebar$, so the lemma applies. Since $2\gamma<\rho$, $\alpha_0=c_0\upepsilon_{\sbullet,0}^2N^{-2\gamma}\ge c_0\upepsilon_{\sbullet,0}^2N^{-\rho}$, hence $\alpha_k\asymp N^{-\rho}$ for $\mu_0N\le k\le N$, with constants depending on $c_0\upepsilon_{\sbullet,0}^2$, $\mu_0$ and $\rho$. In particular $L=N-m\asymp N$, $\alpha_{m+1}\asymp\alpha_N\asymp N^{-\rho}$ and $\SAtime_m\ge m\alpha_m\ge cN^{1-\rho}$, so the initial term in \eqref{e:uniform-e} satisfies $e^{-c\SAtime_m}\norm{\theta_0-\theta^*}_4\le CN^{-1}\norm{\theta_0-\theta^*}_4$, and
\[
\begin{gathered}
E=E_m\le C\bigl(\norm{\theta_0-\theta^*}_4\,N^{-1}+\psi_{\textup{m}}(cN^{-\rho},\eb)\bigr),
\\
\eb=\upepsilon_{\sbullet,0}N^{-\gamma}.
\end{gathered}
\]

zig-zag exploration, $\gamma=\rho/4$: here $\psi_{\textup{m}}\le C(N^{-\rho/4-\rho/2}+N^{-\rho+\rho/2})\le CN^{-\rho/2}$, so $E\le C(1+\norm{\theta_0-\theta^*}_4)N^{-\rho/2}$ and $E^2\le C(1+\norm{\theta_0-\theta^*}_4)^2N^{-\rho}$. The other terms of \eqref{e:uniformzz} are $E/(L\alpha_N)\le CEN^{-1+\rho}$, $E/\sqrt L$, $E/(\eb L)\le CEN^{-1+\rho/4}$, and $\alpha_{m+1}(1+E)/\eb^2\le C(1+E)N^{-\rho/2}$; with \Cref{t:pr-scale}(ii), $\sigmaPR_L\le C(N^{-1+\gamma}+N^{-1/2-\gamma})$. Each is at most $C(1+\norm{\theta_0-\theta^*}_4)N^{-\rho/2}$, and $\kappa=\rho/2$.

i.i.d.\ exploration, $\gamma=\min\{\rho/4,1/6\}$: here $\psi_{\textup{m}}=\sqrt a/\eb\le CN^{-\rho/2+\gamma}$, so $E\le C(1+\norm{\theta_0-\theta^*}_4)N^{-\rho/2+\gamma}$ and $E^2$ is of order $N^{-(\rho-2\gamma)}$; $E/(\eb\sqrt L)$ is of order $N^{-(1/2+\rho/2-2\gamma)}$, $E/(L\alpha_N)$ of order $N^{-(1-\rho/2-\gamma)}$ and, by \Cref{t:pr-scale}(i), $\sigmaPR_L$ of order $N^{-(1/2-\gamma)}$. Each exponent is at least $\kappa$: $\rho-2\gamma\ge\rho/2\ge\kappa$ since $2\gamma\le\rho/2$; $1/2-\gamma\ge1/3\ge\kappa$ since $\gamma\le1/6$; and the remaining two exponents are at least $1/2-\gamma$.

In both models, \eqref{e:uniformiid} or \eqref{e:uniformzz} gives $\norm{\thetaPR_{m,N}-\theta^*}_2\le C(1+\norm{\theta_0-\theta^*}_4)^2N^{-\kappa}$. Add the exploration bias $d_*\le C\eb^2=C\upepsilon_{\sbullet,0}^2N^{-2\gamma}$, with $2\gamma=\kappa$, and use $\norm{\theta_0-\theta^*}_4\le\norm{\theta_0-\theta^{\opt}}_4+C$: this gives $\norm{\thetaPR_{m,N}-\theta^{\opt}}_2\le C(1+\norm{\theta_0-\theta^{\opt}}_4)^2N^{-\kappa}$, and squaring gives \eqref{e:budget}, since $2\kappa=\rho$ in zig-zag exploration and $2\kappa=\min\{\rho,2/3\}$ in i.i.d.\ exploration. For a constant step-size $\alpha\asymp N^{-\rho}$ with $\alpha\le c_0\eb^2$ the same estimates hold, since again $\SAtime_m=m\alpha\ge cN^{1-\rho}$ and $\alpha_{m+1}=\alpha_N=\alpha$. \qed

\section{Proof of \texorpdfstring{\Cref{t:twoterms}}{the Covariance and Bias Theorem}}
\label{s:AppGeneral}

Throughout this appendix (A1)--(A5) hold with $0<\eb\le\ebar$,  the exploration sequence is any sequence satisfying (A3),  and the notation is that of \Cref{s:AppPoissonGen}:   $\hat g$ is the solution \eqref{e:hatg} of Poisson's equation with forcing function $g$,  and $K_\Phi$, $C_\Phi$, $\varrho_\Phi$ are the constants in \eqref{e:unif-erg} and \eqref{e:hatg-bdd}.     Expectations are for the stationary chain,  $\Phi_0\sim\uppi$,  and $\qsaprobe_k=\qsaprobe(\Phi_k)$.

The coefficient of the dominant disturbance is $\chi(\theta)=\Obj(\theta)/\upepsilon(\theta)$,  as in \eqref{e:chidef},  and $\chi_*\eqdef\chi(\theta^*)=\Obj_*/\upepsilon_*$,  so that the disturbance at the root \eqref{e:root-noise} is $\Delta^*_k=-\chi_*\qsaprobe_k+R^*_k$ with $R^*_k=f_1(\theta^*,\Phi_k)$.    Four facts are used repeatedly:
\begin{equation}
\begin{gathered}
\Expect_\uppi[R^*_k]=0\,,\qquad \|R^*_k\|\le C\eb\,,
\\
0\le\chi_*\le C\,\frac{\Obj_*}{\eb}\,,\qquad \|\nabla\chi\,(\theta^*)\|\le\frac{C}{\eb}\,.
\end{gathered}
\label{e:root-facts}
\end{equation}
The first holds because $\Expect_\uppi[f_1(\theta^*,\Phi)]=\barf(\theta^*)=0$;   the second because $\|\nabla\Obj\,(\theta^*+t\upepsilon_*\xi)\|\le C\eb$ for bounded $\xi$,  by \eqref{e:root} and $\nabla\Obj\,(\theta^\opt)=0$;   the third because $b\ge1$ and $\Obj\ge0$;   the last is shown in the proof of \Cref{t:poisson-gen}.

\subsection{Part (i): the asymptotic covariance}

Consider the stationary sequence $Z_k\eqdef(\qsaprobe_k;R^*_k)$,  with values in $\Re^{2d}$ and mean zero.     Its \new{cross covariances} are summable by \eqref{e:hatg-bdd},  so its asymptotic covariance exists and is the limit of covariance matrices:
\[
\begin{aligned}
\Sigma_Z&\eqdef\sum_{j=-\infty}^\infty\Expect_\uppi\bigl[Z_0Z_j^\transpose\bigr]=\lim_{L\to\infty}\frac1L\Cov\Bigl(\sum_{k=1}^LZ_k\Bigr)
\\
&=\begin{pmatrix}\Sxi& K\\ K^\transpose & \Sigma_{R^*}\end{pmatrix}\ge0\,,
\end{aligned}
\]
\[
K\eqdef\sum_{j=-\infty}^\infty\Expect_\uppi\bigl[\qsaprobe_0(R^*_j)^\transpose\bigr],
\qquad
\Sigma_{R^*}\eqdef\sum_{j=-\infty}^\infty\Expect_\uppi\bigl[R^*_0(R^*_j)^\transpose\bigr].
\]
The upper left block is $\Sxi$ by \eqref{e:Sxi},  and the identity \eqref{e:SxiR} is the same computation:   $\Expect_\uppi[\qsaprobe_0\qsaprobe_j^\transpose]=R(j)^\transpose$ for $j\ge1$,  and $R(-j)$ for $j\le-1$.     Since $\Delta^*_k=(-\chi_*I,\ I)Z_k$,
\begin{equation}
\Sigma_{\Delta^*}=\chi_*^2\,\Sxi-\chi_*\bigl(K+K^\transpose\bigr)+\Sigma_{R^*}\,.
\label{e:SigDelta-three}
\end{equation}
By \eqref{e:hatg-bdd} and \eqref{e:root-facts},  $\|\Sigma_{R^*}\|\le C\sum_j\varrho_\Phi^{|j|}\eb^2\le C\eb^2$.     Positive semidefiniteness of $\Sigma_Z$ bounds the cross term:   for unit vectors $u,v\in\Re^d$,
\[
|u^\transpose Kv|\le\bigl(u^\transpose\Sxi u\bigr)^{1/2}\bigl(v^\transpose\Sigma_{R^*}v\bigr)^{1/2}\le C\eb\,\|\Sxi\|^{1/2}\,.
\]
Hence $\|\Sigma_{\Delta^*}-\chi_*^2\Sxi\|\le C(\chi_*\eb\|\Sxi\|^{1/2}+\eb^2)\le C(\Obj_*\|\Sxi\|^{1/2}+\eb^2)$,  and \eqref{e:SigmaPRgeneral} follows from $\SigmaPR=G^*\Sigma_{\Delta^*}G^{*\transpose}$,  $\chi_*=\Obj_*/\upepsilon_*$ and $\|G^*\|\le C$  (\Cref{t:A*}).   \qed

\subsection{\new{Part (ii): the bound on \texorpdfstring{$\barOops^*$}{Upsilon}}}

\whamrm{Step 1: the Jacobian of the Poisson solution.}
By \Cref{t:poisson-gen}(i),  $\haf(\theta,\phi)=-\chi(\theta)\hat\qsaprobe(\phi)+\haf_1(\theta,\phi)$ is continuously differentiable in $\theta$,  with
\[
\begin{gathered}
\partial_\theta\haf\,(\theta,\phi)=-\hat\qsaprobe(\phi)\,\nabla\chi\,(\theta)^\transpose+\partial_\theta\haf_1(\theta,\phi)\,,
\\
\partial_\theta\haf_1(\theta,\cdot)=\sum_{k=0}^\infty P^k\bigl[\partial_\theta f_1(\theta,\cdot)-\partial_\theta\barf\,(\theta)\bigr].
\end{gathered}
\]

\whamrm{Step 2: four terms.}
Substituting Step~1 and $\Delta^*_0=-\chi_*\qsaprobe_0+R^*_0$ into $\barOops^*=-\Expect_\uppi[\partial_\theta\haf\,(\theta^*,\Phi_1)\Delta^*_0]$,
\[
\begin{aligned}
\barOops^*&=-\Expect_\uppi\Bigl[\bigl(-\hat\qsaprobe(\Phi_1)\nabla\chi\,(\theta^*)^\transpose+\partial_\theta\haf_1(\theta^*,\Phi_1)\bigr)
\\
&\qquad\qquad\times\bigl(-\chi_*\qsaprobe_0+R^*_0\bigr)\Bigr]
\\
&=\clI_1+\clI_2+\clI_3+\clI_4\,,
\end{aligned}
\]
\[
\begin{aligned}
\clI_1&=-\chi_*\,\Expect_\uppi\bigl[\hat\qsaprobe(\Phi_1)\qsaprobe_0^\transpose\bigr]\nabla\chi\,(\theta^*)\,,
\\
\clI_2&=\Expect_\uppi\bigl[\hat\qsaprobe(\Phi_1)\,(R^*_0)^\transpose\bigr]\nabla\chi\,(\theta^*)\,,
\\
\clI_3&=\chi_*\,\Expect_\uppi\bigl[\partial_\theta\haf_1(\theta^*,\Phi_1)\,\qsaprobe_0\bigr]\,,
\\
\clI_4&=-\Expect_\uppi\bigl[\partial_\theta\haf_1(\theta^*,\Phi_1)\,R^*_0\bigr]\,.
\end{aligned}
\]

\whamrm{Step 3: the terms $\clI_1$,  $\clI_2$ and $\clI_4$.}
By the definition \eqref{e:hatg} of $\hat\qsaprobe$ and the Markov property,  $\Expect_\uppi[\hat\qsaprobe(\Phi_1)\qsaprobe_0^\transpose]=\sum_{k\ge0}\Expect_\uppi[\qsaprobe_{k+1}\qsaprobe_0^\transpose]=R_+$,  so that
\[
\clI_1=-\chi_*\,R_+\nabla\chi\,(\theta^*)\,.
\]
By \eqref{e:hatg-bdd} and \eqref{e:root-facts},  $\|\clI_2\|\le K_\Phi\|\qsaprobe\|_\infty\cdot C\eb\cdot C/\eb\le C$,  and $\|\clI_4\|\le C\eb$ since $\|\partial_\theta\haf_1\|\le C$.

\whamrm{Step 4: the term $\clI_3$.}
This term is of apparent order $1/\eb$.    Differentiating \eqref{e:f_decomp} in $\theta$,  with $\xi=\qsaprobe(\phi)$,
\[
\begin{aligned}
\partial_\theta f_1(\theta,\phi)&=-\xi\xi^\transpose\!\int_0^1\!\nabla^2\Obj\bigl(\theta+t\upepsilon_\theta\xi\bigr)\bigl(I+t\,\xi\nabla\upepsilon(\theta)^\transpose\bigr) dt\,,
\\
\partial_\theta f_1(\theta^*,\phi)&=-\xi\xi^\transpose H+g_{\eb}(\phi)\,,\qquad \|g_{\eb}\|_\infty\le C\eb\,,
\end{aligned}
\]
by the Lipschitz continuity of $\nabla^2\Obj$,  $\upepsilon_*\le C\eb$ and $\|\nabla\upepsilon\|\le C\eb$.     By Step~1 and the Markov property,  using $\Expect_\uppi[\qsaprobe_0]=0$ to remove the centering,
\[
\begin{aligned}
\Expect_\uppi\bigl[\partial_\theta\haf_1(\theta^*,\Phi_1)\,\qsaprobe_0\bigr]
&=\sum_{k=1}^\infty\Expect_\uppi\bigl[\partial_\theta f_1(\theta^*,\Phi_k)\,\qsaprobe_0\bigr]
\\
&=-\Rthree(H)+\sum_{k=1}^\infty\Expect_\uppi\bigl[g_{\eb}(\Phi_k)\,\qsaprobe_0\bigr],
\end{aligned}
\]
in which,  for a $d\times d$ matrix $M$,
\begin{equation}
\Rthree(M)\eqdef\sum_{k=1}^\infty\Expect_\uppi\bigl[\qsaprobe(\Phi_k)\,\qsaprobe(\Phi_k)^\transpose M\,\qsaprobe(\Phi_0)\bigr]\in\Re^d .
\label{e:Rthree}
\end{equation}
Each entry of each term of this sum is a linear combination of the lagged third moments in \eqref{e:third},  so $\Rthree(H)=0$ under (A3).     The last sum is bounded by $C\eb$:   since $\Expect_\uppi[\qsaprobe_0]=0$,  the function $g_{\eb}$ may be replaced by $g_{\eb}-\uppi(g_{\eb})$,  and then the second bound in \eqref{e:hatg-bdd} applies.     Hence $\|\clI_3\|\le C\chi_*\eb\le C\Obj_*$.

\whamrm{Step 5: conclusion.}
Collecting the four terms,  $\|\barOops^*+\chi_*R_+\nabla\chi\,(\theta^*)\|\le C$.     Finally,  $\nabla\chi=\nabla\Obj/\upepsilon-\Obj\,\nabla\upepsilon/\upepsilon^2$,  so that
\[
-\chi_*\nabla\chi\,(\theta^*)=\frac{\Obj_*^2}{\upepsilon_*^3}\nabla\upepsilon\,(\theta^*)-\frac{\Obj_*}{\upepsilon_*^2}\nabla\Obj\,(\theta^*)\,,
\]
and the last term is bounded by $C$,  because $\|\nabla\Obj\,(\theta^*)\|\le C\eb^2$ by \eqref{e:root} and $\upepsilon_*\ge\eb$.     This gives \eqref{e:Oopsgeneral}.   \qed

\begin{remark}[Lagged third moments]
\label{r:Rthree}
If the third moments in \eqref{e:third} are assumed to vanish only for $k=0$,  then the proof shows that
\[
\bigl\|\barOops^*+\chi_*\bigl[R_+\nabla\chi\,(\theta^*)+\Rthree(H)\bigr]\bigr\|\le C\,,
\]
with an additional term of order $\Obj_*/\eb$.     It is not zero in general:   for $d=1$ take $\qsaprobe_n=W_n(1+\half W_{n-1})$ with $\{W_n\}$ i.i.d.\ and uniform on $[-1,1]$.    Then $R_+=0$,  the third moment under $\uppi$ vanishes,  and $\Rthree(1)=\Expect[\qsaprobe_1^2\qsaprobe_0]=1/9$.
The condition \eqref{e:third} holds for i.i.d.\ exploration,  by independence and $\Expect[\qsaprobe_0]=0$;   whenever the stationary sequences $\{\qsaprobe_n\}$ and $\{-\qsaprobe_n\}$ have the same law;   and for zig-zag exploration:   with $\qsaprobe_1=\zsigma(W_1-W_0)$ and $\qsaprobe_0=\zsigma(W_0-W_{-1})$,  the innovations $W_1$ and $W_{-1}$ are independent of $W_0$ with zero mean,  which leaves a linear combination of third moments of $W_0$,  and these vanish.
\end{remark}

\textit{The examples.}
For i.i.d.\ exploration,  $\hat\qsaprobe=\qsaprobe$ and $\Phi_1$ is independent of $\Phi_0$,  so $R_+=0$;   in fact $\barOops^*=0$,  since each of the four terms contains a factor with zero mean.     For zig-zag exploration,  $R_+=R(1)=-\half\Sigmaqsa$,  and \eqref{e:Oopsgeneral} reduces to \eqref{e:OopsIntro},  which is \Cref{t:bias}(ii).

\subsection{\new{Part (ii): the asymptotic bias}}

The assumptions of \cite{laukonmey25a} are verified in \Cref{t:JMLRcheck}(i).     The verification uses the exploration sequence only through \Cref{t:smallset},  which holds under (A3),  and through \Cref{t:Lip_qSGD,t:A*,t:pr-lyap},  which depend only on the law of $\qsaprobe(\Phi)$ under $\uppi$.     Hence \cite[Thm.~2.1]{laukonmey25a} applies.     For $\alpha\le\bar\alpha(\eb)$ the pair $(\theta_n,\Phi_n)$ has a unique invariant measure $\varpi$,  and with $\tiltheta_n=\theta_n-\theta^*$ the following limits exist,  from each initial condition:
\begin{equation}
\begin{aligned}
\lim_{n\to\infty}\Expect[\theta_n]&=\Expect_\varpi[\theta]\,,
\\
\lim_{n\to\infty}\Expect[\barf(\theta_n)]&=\Expect_\varpi[\barf(\theta)]=\alpha\barOops^*+O(\alpha^2)\,,
\\
\lim_{n\to\infty}\Expect[\tiltheta_n\tiltheta_n^\transpose]&=\Expect_\varpi[\tiltheta\tiltheta^\transpose]=\alpha Z+O(\alpha^{3/2})\,,
\end{aligned}
\label{e:JMLRlimits}
\end{equation}
in which $Z\ge0$ is the solution of the Lyapunov equation $A^*Z+ZA^{*\transpose}+\Sigma_{\Delta^*}=0$.     The error terms depend on $\eb$.

Take the mean of $\barf(\theta)=A^*(\theta-\theta^*)+q(\theta-\theta^*)$ under $\varpi$,  with $\bar\theta_\alpha=\Expect_\varpi[\theta]$,  and multiply by $[A^*]^{-1}=-G^*$:
\[
\bar\theta_\alpha-\theta^*=-\alpha\,G^*\barOops^*+G^*\Expect_\varpi\bigl[q(\tiltheta)\bigr]+O(\alpha^2)\,.
\]
\begin{revblock}
It remains to identify the limit of $\alpha^{-1}\Expect_\varpi[q(\tiltheta)]$ as $\alpha\downarrow0$,  for fixed $\eb$.

\whamrm{Fourth moments.}
Reduce $\bar\alpha(\eb)$ if necessary so that $\alpha\le c_*\eb^2$ and $C_h\alpha/\eb\le\half$.     Then \Cref{t:pr-drift} applies with $p=2$ and constant step-size,  and gives
\new{\[
\limsup_{k\to\infty}\Expect[V_1^2(Y_k)]\le C\,v(\alpha,\eb)^2\le C_{\eb}\alpha^2\,.
\]}
By \eqref{e:V1bounds} and \Cref{t:pr-corrected},  $\limsup_{k\to\infty}\Expect[\|\theta_k-\theta^*\|^4]\le C_{\eb}\alpha^2$.     The law of $\theta_k$ converges weakly to the marginal of $\varpi$ \cite{laukonmey25a},  so that by Fatou's lemma
\begin{equation}
\Expect_\varpi\bigl[\|\tiltheta\|^4\bigr]\le C_{\eb}\,\alpha^2\,.
\label{e:fourth-steady}
\end{equation}

\whamrm{Second-order expansion.}
Under (A2) and (A5) the mean vector field $\barf(\theta)=-\Expect_\uppi[\qsaprobe(\Phi)\Obj(\theta+\upepsilon(\theta)\qsaprobe(\Phi))]/\upepsilon(\theta)$ is twice continuously differentiable:   $\Obj$ and $b$ are twice continuously differentiable,  $b\ge1$,  and the probes are bounded,  so the derivatives may be taken inside the expectation.     Hence
\[
q(x)=\half\sum_{i,j=1}^dx_ix_j\,\partial_i\partial_j\barf\,(\theta^*)+r(x)\,,
\]
with $\|r(x)\|/\|x\|^2\to0$ as $x\to0$.     The bound \eqref{e:qbounds} gives $\|\partial_i\partial_j\barf\,(\theta^*)\|\le C$,  and then $\|r(x)\|\le C\|x\|^2$ for all $x$,  with $C$ independent of $\eb$.     Fix $\delta>0$ and let $\omega(\delta)=\sup\{\|r(x)\|/\|x\|^2:0<\|x\|\le\delta\}$.     By \eqref{e:JMLRlimits} and \eqref{e:fourth-steady},
\[
\begin{aligned}
\frac1\alpha\Expect_\varpi\bigl[\|r(\tiltheta)\|\bigr]
&\le\omega(\delta)\,\frac{\Expect_\varpi[\|\tiltheta\|^2]}{\alpha}+\frac{C}{\alpha\delta^2}\Expect_\varpi\bigl[\|\tiltheta\|^4\bigr]
\\
&\le C_{\eb}\bigl(\omega(\delta)+\alpha/\delta^2\bigr).
\end{aligned}
\]
Let $\alpha\downarrow0$ and then $\delta\downarrow0$:   the left-hand side vanishes in the limit.     The third limit in \eqref{e:JMLRlimits} then gives
\[
\lim_{\alpha\downarrow0}\frac1\alpha\,G^*\Expect_\varpi\bigl[q(\tiltheta)\bigr]=\half\,G^*\sum_{i,j=1}^dZ_{ij}\,\partial_i\partial_j\barf\,(\theta^*)=\bcurv\,,
\]
which is \eqref{e:TargetBiasConst-gen} with \eqref{e:curv}.

\whamrm{The bound on $\bcurv$.}
Since $\|\partial_i\partial_j\barf\,(\theta^*)\|\le C$ and $\|G^*\|\le C$,  $\|\bcurv\|\le C\trace(Z)$.     By \Cref{t:A*},  $A^*=-\Sigmaqsa\nabla^2\Obj\,(\theta^\opt)+O(\eb)$,  and the matrix $\Sigmaqsa\nabla^2\Obj\,(\theta^\opt)$ is similar to a symmetric positive definite matrix,  so for $\eb\le\ebar$ there are $C,c>0$,  independent of $\eb$,  with $\|e^{A^*t}\|\le Ce^{-ct}$ for $t\ge0$  ($\ebar$ is reduced if necessary).     Hence
\[
\begin{gathered}
Z=\int_0^\infty e^{A^*t}\,\Sigma_{\Delta^*}\,e^{A^{*\transpose}t}\,dt\,,
\\
\|Z\|\le C\|\Sigma_{\Delta^*}\|\le C\|\SigmaPR\|\,,
\end{gathered}
\]
where the last bound uses $\Sigma_{\Delta^*}=A^*\SigmaPR A^{*\transpose}$ and $\|A^*\|\le C$.   \qed

\begin{remark}[The curvature term in dimension one]
\label{r:curvature}
For $d=1$ the curvature term is $\bcurv=\barf''(\theta^*)\Sigma_{\Delta^*}/(4(A^*)^2)$.     For i.i.d.\ exploration $\barOops^*=0$,  and this is the constant found in \Cref{t:pr-bias}.
\end{remark}
\end{revblock}

\subsection{Antithetic exploration}
\label{s:AppAnti}

For antithetic exploration,  $\qsaprobe_n=W_n$ for $n$ even and $\qsaprobe_n=-\qsaprobe_{n-1}$ for $n$ odd,  the exploration sequence is a function of the Markov chain $\Phi_n=(\qsaprobe_n;\,n \bmod 2)$,  whose invariant measure $\uppi$ is the product of the law of $W_0$ and the uniform distribution on $\{0,1\}$,  provided $W_0$ and $-W_0$ have the same law.     This chain has period two,  so it is not uniformly ergodic,  and (A3) fails.

\begin{proposition}[Antithetic exploration]
\label[proposition]{t:antithetic}
Suppose that (A1),  (A2),  (A4) and (A5) hold,  and that the innovations are bounded,  with covariance $\Sigma_W>0$,  and with $W_0$ and $-W_0$ equal in law.     Then,  for antithetic exploration:
\begin{romannum}
\item  $P^2g=\uppi(g)$ for every bounded measurable function of the form $g(\phi)=g_0(\qsaprobe(\phi))$,  and $\hat g\eqdef g+Pg-2\uppi(g)$ is a bounded solution of Poisson's equation $\hat g-P\hat g=g-\uppi(g)$,  with $\|\hat g\|_\infty\le4\|g\|_\infty$.
\item  $\Sigmaqsa=\Sigma_W$,  $R(1)=-\half\Sigmaqsa$,  $R(k)=0$ for $k\ge2$,  $\Sxi=0$,  and \eqref{e:third} holds.
\item  The conclusions of \Cref{t:1SPSAconv}\new{,  of part (i) of \Cref{t:twoterms} and the bound \eqref{e:Oopsgeneral}} hold,  and therefore those of \Cref{t:tradeoff}.
\end{romannum}
\end{proposition}

\begin{proof}
From the state $(\xi;0)$ the chain moves to $(-\xi;1)$,  and from $(\xi;1)$ it moves to $(W;0)$,  with $W$ an independent copy of $W_0$.     Hence $P^2g\,(\xi;0)=\Expect[g_0(W)]$ and $P^2g\,(\xi;1)=\Expect[g_0(-W)]$,  and both are equal to $\uppi(g)$ by symmetry.     Then $\hat g-P\hat g=g-P^2g=g-\uppi(g)$,  which is (i).
For (ii),  let $\Phi_0\sim\uppi$.     With probability one-half $\Phi_0=(\qsaprobe_0;0)$ and $\qsaprobe_1=-\qsaprobe_0$,  and otherwise $\qsaprobe_1$ is independent of $\qsaprobe_0$,  so $R(1)=-\half\Sigma_W$;   for $k\ge2$ the probe $\qsaprobe_k$ is independent of $\qsaprobe_0$ or equal to minus a probe that is,  so $R(k)=0$.     The same case analysis gives \eqref{e:third}:   for $k=1$ the expectation is $-\half\Expect[W^iW^jW^l]=0$ by symmetry,  and for $k\ge2$ it factors.
For (iii):   the proofs of \Cref{t:1SPSAconv} in \Cref{s:AppMoments}\new{,  of part (i) of \Cref{t:twoterms} and of the bound \eqref{e:Oopsgeneral}} above use the chain only through \Cref{t:poisson-gen} and the two bounds \eqref{e:hatg-bdd},  applied to functions of the probe:   $\qsaprobe$,  $f(\theta,\cdot)$,  $f_1(\theta,\cdot)$ and their derivatives in $\theta$.     For such functions,  part (i) gives the first bound in \eqref{e:hatg-bdd} with $K_\Phi=4$,  and the second holds because the expectation there is $\Expect_\uppi[P^kg_1(\Phi_0)\,g_2(\Phi_0)^\transpose]$,  which is zero for $k\ge2$.     The series \eqref{e:hatg} is replaced by the finite sum in (i),  which may be differentiated in $\theta$.
\end{proof}

\new{The bias formula \eqref{e:TargetBiasConst-gen}} is not covered:   the theory of \cite{laukonmey25a} is developed for aperiodic chains.

\section{The Tamed Washout Filter with Correlated Probes}
\label{s:AppTamedGen}

\Cref{t:tamedthm} concerns i.i.d.\ probes.    The following proposition shows what the filter achieves for a general exploration sequence;   it justifies the remarks at the end of \Cref{s:tamedsec}.     For the pair $x=(\theta;\wf)$ with update function $F$ in \eqref{e:Ftamed},  let $\hat F(x,\cdot)$ be the solution \eqref{e:hatg} of Poisson's equation with forcing function $F(x,\cdot)$,  and
\[
\barOops^{x*}\eqdef-\Expect_\uppi\bigl[\partial_x\hat F(x^*,\Phi_1)\,F(x^*,\Phi_0)\bigr]\in\Re^{d+1}\,,
\]
with first $d$ components denoted $\barOops^*_\theta$.     As in \Cref{s:tamedthm},  $\SigmaPR=G^*\Sigma^\theta_{\Delta^*}G^{*\transpose}$,  where $\Sigma^\theta_{\Delta^*}$ is the asymptotic covariance of the $\theta$-component of $\{F(x^*,\Phi_k)\}$.

\begin{proposition}[Filter with correlated probes]
\label[proposition]{t:tamed-gen}
Consider the tamed washout filter \eqref{e:tamed} with an exploration sequence satisfying (A3),  and suppose that (A1),  (A2),  (A4) and (A5) hold,  with $0<\eb\le\ebar$.     There is $C$,  independent of $\eb$,  such that:
\begin{romannum}
\item   $\|\SigmaPR\|\le C\eb^2$.

\item   With $H=\nabla^2\Obj\,(\theta^*)$ and
$\displaystyle
M_\qsaprobe(H)\eqdef\sum_{k=1}^\infty\Expect_\uppi\Bigl[\qsaprobe_k\,\qsaprobe_0^\transpose\bigl(\trace(H\Sigmaqsa)-\qsaprobe_0^\transpose H\qsaprobe_0\bigr)\Bigr],
$
\begin{equation}
\Bigl\|\barOops^*_\theta+\frac{\Obj_*}{2\,b(\theta^*)}\,M_\qsaprobe(H)\,\nabla b\,(\theta^*)\Bigr\|\le C\eb\,,
\label{e:Oops-tamed-gen}
\end{equation}
and the last component of $\barOops^{x*}$ is bounded by $C\eb^2$.     In particular $\|\barOops^{x*}\|\le C$ for every gain satisfying (A5).

\item   There is $\bar\alpha(\eb)>0$ such that for the constant step-size algorithm with $\alpha\le\bar\alpha(\eb)$,
$\lim_{n\to\infty}\Expect[\barF(x_n)]=\alpha\,\barOops^{x*}+O(\alpha^2)$.
\end{romannum}
\end{proposition}

Compare with \Cref{t:twoterms}:   without the filter the two error terms are of order $\Obj_*^2/\eb^2$ whenever they are present.     With the filter the covariance is of order $\eb^2$ for every exploration sequence,  and the asymptotic bias is bounded uniformly in $\eb$;   it vanishes for i.i.d.\ probes.

\begin{proof}
Write $\res_*=\res(x^*)$ and $g_*=\nabla_\theta\res\,(x^*)=\nabla\Obj\,(\theta^*)/b(\theta^*)-\Obj_*\nabla b\,(\theta^*)/b(\theta^*)^2$,  so that $\nabla_x\res\,(x^*)=(g_*;-1)$.     By \eqref{e:cstar} and \eqref{e:root},
\begin{equation}
\begin{gathered}
\frac{\res_*}{\eb^2}=-\half b(\theta^*)\trace(H\Sigmaqsa)+O(\eb)\,,
\\
g_*=-\frac{\Obj_*}{b(\theta^*)^2}\nabla b\,(\theta^*)+O(\eb^2)\,.
\end{gathered}
\label{e:res-facts}
\end{equation}
By \eqref{e:Fdecomp},  with $R^*_k=f_1(\theta^*,\Phi_k)$ and $r^*_k=r_1(\theta^*,\Phi_k)$,  both bounded by $C\eb$,
\begin{equation}
F(x^*,\Phi_k)=\begin{pmatrix}-(\res_*/\eb)\,\qsaprobe_k+R^*_k\\[.2em] \res_*+\eb\,r^*_k\end{pmatrix}.
\label{e:Fstar}
\end{equation}

\whamrm{(i).}   The $\theta$-component of \eqref{e:Fstar} has the form of \eqref{e:root-noise} with $\res_*/\eb$ in place of $\chi_*$,  and it has zero mean under $\uppi$ because $\barF(x^*)=0$.     The proof of \Cref{t:twoterms}(i) gives $\|\Sigma^\theta_{\Delta^*}-(\res_*/\eb)^2\Sxi\|\le C(|\res_*|+\eb^2)$,  and $|\res_*|\le C\eb^2$.

\whamrm{(ii).}   The dominant term of $F-\barF$ is $-(\res(x)/\eb)(\qsaprobe;0)$,  and the remainder is $(f_1-\barf;\,\eb(r_1-\bar r_1))$ with $\bar r_1(\theta)=\Expect_\uppi[r_1(\theta,\Phi)]$.     As in \Cref{t:poisson-gen},
\[
\partial_x\hat F(x^*,\phi)=-\frac1{\eb}\begin{pmatrix}\hat\qsaprobe(\phi)\\0\end{pmatrix}\begin{pmatrix}g_*\\-1\end{pmatrix}^{\!\transpose}
+\begin{pmatrix}\partial_\theta\haf_1(\theta^*,\phi)&0\\[.2em] \eb\,\partial_\theta\hat r_1(\theta^*,\phi)&0\end{pmatrix},
\]
in which $\partial_\theta\haf_1$ and $\partial_\theta\hat r_1$ are bounded by $C$:   the gradient $\nabla_\theta r_1$ is bounded,  by (A2) and (A5).     The $\theta$-component of \eqref{e:Fstar} is bounded by $C\eb$,  so the second matrix contributes $O(\eb)$ to $\barOops^*_\theta$ and $O(\eb^2)$ to the last component;   the first matrix does not contribute to the last component.     For the first matrix,  $(g_*;-1)^\transpose F(x^*,\Phi_0)=-(\res_*/\eb)\,g_*^\transpose\qsaprobe_0+g_*^\transpose R^*_0-\res_*-\eb\,r^*_0$,  and $\Expect_\uppi[\hat\qsaprobe(\Phi_1)]=0$,  so that
\[
\barOops^*_\theta=\Bigl[-\frac{\res_*}{\eb^2}\,R_++\frac1{\eb}\,\Expect_\uppi\bigl[\hat\qsaprobe(\Phi_1)(R^*_0)^\transpose\bigr]\Bigr]g_*+O(\eb)\,.
\]
A Taylor expansion of \eqref{e:f_decomp} at $\theta^*$,  with $\|\nabla\Obj\,(\theta^*)\|\le C\eb^2$,  gives $R^*_0=-\half\upepsilon_*\,\qsaprobe_0\,(\qsaprobe_0^\transpose H\qsaprobe_0)+O(\eb^2)$,  and $\Expect_\uppi[\hat\qsaprobe(\Phi_1)\,\psi(\Phi_0)]=\sum_{k\ge1}\Expect_\uppi[\qsaprobe_k\,\psi(\Phi_0)]$ for bounded $\psi$.     With $\upepsilon_*=\eb\,b(\theta^*)$ and \eqref{e:res-facts},  the matrix in brackets is $\half b(\theta^*)M_\qsaprobe(H)+O(\eb)$,  and then \eqref{e:res-facts} for $g_*$ gives \eqref{e:Oops-tamed-gen}.

\whamrm{(iii).}   The assumptions of \cite{laukonmey25a} hold for the pair $(F,\bfPhi)$,  by the argument of \Cref{t:JMLRcheck}(i):   the chain is unchanged;   $F(\cdot,\phi)$ is Lipschitz with constant $C/\eb$  (\Cref{t:tamed-lip}),  and $\partial_xF(\cdot,\phi)$ is bounded and Lipschitz,  because the Hessian of $\nobs(\cdot,\phi)$ is bounded by $C/b(\theta)$ under (A2) and (A5)(ii);   the mean flow is exponentially asymptotically stable,  and the Jacobian of $\barF$ at $x^*$ is block triangular with diagonal blocks $A^*$ and $-1$,  hence Hurwitz;   and the Lyapunov function required for stability at infinity is $\sqrt{U^x}$,  with $U^x$ in \eqref{e:Ux-drift}.     The conclusion is \cite[Thm.~2.1]{laukonmey25a}.
\end{proof}

For zig-zag probes in dimension one,  with $W_n$ uniform on $[-1,1]$ and $\zsigma=1/\sqrt2$,  $M_\qsaprobe(H)=\tfrac{7}{90}H$:   the asymptotic bias with the filter does not vanish unless $\Obj_*=0$ or $\nabla b\,(\theta^*)=0$,  but it no longer grows as $\eb\downarrow0$.

\section{Proofs for the Tamed Washout Filter}
\label{s:AppTamed}

This appendix proves \Cref{t:tamedthm} and \Cref{t:budget-tamed}.     Throughout,  the exploration sequence is i.i.d.,  $\qsaprobe_k=W_k$,  with $x_k=(\theta_k;\wf_k)$,  $\clF_k=\sigma(x_0,W_1,\dots,W_k)$,  and $\iota^x_p\eqdef1+\|x_0-x^*\|_p$,  so that $\iota^x=\iota^x_8$ in \Cref{t:tamedthm}.     The recursion \eqref{e:tamed} is
\begin{equation}
\begin{gathered}
x_{k+1}=x_k+\alpha_{k+1}\bigl[\barF(x_k)+\Delta^x_{k+1}\bigr],
\\
\Delta^x_{k+1}\eqdef F(x_k,W_{k+1})-\barF(x_k)\,,
\end{gathered}
\label{e:tamed-SA}
\end{equation}
and $\{\Delta^x_{k+1}\}$ is a martingale difference sequence,  because $W_{k+1}$ is independent of $\clF_k$.     No corrected iterate is required:   the proofs of parts (i),  (ii) and (v) are those of \Cref{s:AppMoments} with $x_k$ in place of $Y_k$,  once Lyapunov functions for the mean flow of the pair are available.

\subsection{Lyapunov functions for the pair}

Recall $U$ from \eqref{e:Udef} and $V_1$ from \Cref{t:pr-lyap}.

\begin{lemma}[Lyapunov functions for the pair]
\label[lemma]{t:tamed-lyap}
Assume (A2),  (A3) and (A5),  with $0<\eb\le\ebar$.     There are positive constants $\lambda_U,\lambda_V,\varrho_U,\varrho_V,b_x,C$,  independent of $\eb$,  such that:
\begin{romannum}
\item  \textup{(exterior drift; (A4) not required)}   The function $U^x(x)\eqdef U(\theta)+\lambda_U\wf^2$ satisfies
\begin{equation}
\nabla U^x(x)^\transpose\barF(x)\le-\varrho_U\,U^x(x)\qquad\textit{whenever } U^x(x)\ge b_x\,.
\label{e:Ux-drift}
\end{equation}

\item  \textup{(drift about the root)}   If (A4) holds,  then $V(x)\eqdef V_1(\theta)+\lambda_V(\wf-\wf^*)^2$ satisfies
\begin{equation}
\nabla V(x)^\transpose\barF(x)\le-\varrho_V\,V(x)\qquad(x\in\Re^{d+1})\,,
\label{e:Vx-drift}
\end{equation}
together with $C^{-1}\|x-x^*\|^2\le V(x)\le C\|x-x^*\|^2$,  $\|\nabla V(x)\|\le C\|x-x^*\|$ and $\|\nabla^2V(x)\|\le C$.

\item  \textup{(size of the update)}   $\|F(x,\phi)\|\le (C/\eb)(1+\|x\|)$,  and if (A4) holds,
\begin{equation}
\|F(x,\phi)\|\le\frac{C}{\eb}\|x-x^*\|+C\eb\qquad(x\in\Re^{d+1},\ \phi\in\state)\,.
\label{e:Fstar-size}
\end{equation}
\end{romannum}
\end{lemma}

\begin{proof}
\whamrm{(i).}   The mean vector field $\barf$ has linear growth,  uniformly in $\eb$,  so $\nabla U^\transpose\barf\le CU$ by \eqref{e:Ubounds};   with \eqref{e:exterior-drift-ODE} this gives $\nabla U(\theta)^\transpose\barf(\theta)\le-c_UU(\theta)+C_1$ for all $\theta$.     The proof of \Cref{t:tamed-lip} shows $|\nobs(\theta,\phi)|\le Cb(\theta)$,  so $\barnobs(\theta)^2\le C_2U(\theta)$ by (A5)(i) and \eqref{e:Ubounds}.     By \eqref{e:barFtamed} and $2\wf\,\barnobs(\theta)\le\wf^2+\barnobs(\theta)^2$,
\[
\begin{aligned}
\nabla U^x(x)^\transpose\barF(x)&=\nabla U(\theta)^\transpose\barf(\theta)+2\lambda_U\wf\,\bigl[\barnobs(\theta)-\wf\bigr]
\\
&\le-(c_U-\lambda_UC_2)\,U(\theta)-\lambda_U\wf^2+C_1\,.
\end{aligned}
\]
With $\lambda_U=c_U/(2C_2)$ the right-hand side is at most $-2\varrho_UU^x(x)+C_1$,  where $2\varrho_U=\min\{c_U/2,1\}$,  and \eqref{e:Ux-drift} holds with $b_x=C_1/\varrho_U$.

\whamrm{(ii).}   Let $L_b$ be a Lipschitz constant for $\barnobs$  (\Cref{t:tamed-lip}(i)),  and $\varrho_1$ the constant $c$ in \eqref{e:V1drift}.    Since $\barnobs(\theta)-\wf=[\barnobs(\theta)-\barnobs(\theta^*)]-(\wf-\wf^*)$,
\[
\begin{aligned}
\nabla V(x)^\transpose\barF(x)&\le-\varrho_1V_1(\theta)+2\lambda_VL_b|\wf-\wf^*|\,\|\theta-\theta^*\|
\\
&\qquad-2\lambda_V(\wf-\wf^*)^2
\\
&\le-\bigl(\varrho_1-\lambda_VL_b^2/c_V\bigr)V_1(\theta)-\lambda_V(\wf-\wf^*)^2\,,
\end{aligned}
\]
using \eqref{e:V1bounds}.     With $\lambda_V=\varrho_1c_V/(2L_b^2)$ this is \eqref{e:Vx-drift},  with $\varrho_V=\min\{\varrho_1/2,1\}$.     The bounds on $V$ and its derivatives follow from \eqref{e:V1bounds} and $\nabla^2V_1=\nabla^2\Obj$.

\whamrm{(iii).}   The first bound follows from \Cref{t:tamed-lip}(i) and $\|F(0,\phi)\|\le C/\eb$.     For the second,  evaluate \eqref{e:Fdecomp} at $x^*$:   $|\res_*|\le C\eb^2$ by \eqref{e:cstar},  and $\|\nabla\Obj\,(\theta^*+t\upepsilon_*\xi)\|\le C\eb$ for bounded $\xi$,  by \eqref{e:root} and $\nabla\Obj\,(\theta^\opt)=0$,  so that $\|f_1(\theta^*,\phi)\|+|r_1(\theta^*,\phi)|\le C\eb$.    Hence $\|F(x^*,\phi)\|\le C\eb$,  and \eqref{e:Fstar-size} follows from \Cref{t:tamed-lip}(i).
\end{proof}

\subsection{Proof of parts (i),  (ii) and (v)}

\whamrm{Drift about the root.}   Assume (A4).     For each integer $p\ge1$ there are $c_*,c_p,C_p$,  independent of $\eb$ and of the step-sizes,  such that if $a=\alpha_{k+1}\le c_*\eb^2$,  then
\begin{equation}
\Expect\bigl[V^p(x_{k+1})\mid\clF_k\bigr]\le(1-c_pa)\,V^p(x_k)+C_p\,a\,(a\eb^2)^p\,.
\label{e:tamed-drift}
\end{equation}
This is the proof of \Cref{t:pr-drift},  with $Y_k=x_k$,  $R_{k+1}=0$,  $V$ in place of $V_1$,  and $(\ell,\nu,\omega)=(\eb^{-1},\eb,0)$:   by \eqref{e:Fstar-size} the increment $z=x_{k+1}-x_k=aF(x_k,W_{k+1})$ satisfies $\|z\|\le Ca(\ell u+\nu)$ with $u=\|x_k-x^*\|$,  its conditional mean is $a\barF(x_k)$,  and $V$ has the properties of $V_1$ used there,  by \Cref{t:tamed-lyap}(ii).     Steps~2 and~3 of that proof give $\Expect[V^p(x_{k+1})-V^p(x_k)\mid\clF_k]\le-\half a\lambda_pu^{2p}+Ca(a\nu^2)^p$,  which is \eqref{e:tamed-drift}.

\whamrm{Part (v).}   Let $c_\alpha=c_*$ for $p=2$.     If $\alpha_0\le c_\alpha\eb^2$,  then \eqref{e:tamed-drift} holds for every $k\ge0$,  and iteration gives
\[
\begin{aligned}
\Expect[V^2(x_k)]&\le e^{-c_2\SAtime_k}\Expect[V^2(x_0)]+C\eb^4\sum_{j=1}^ke^{-c_2(\SAtime_k-\SAtime_j)}\alpha_j^3
\\
&\le e^{-c_2\SAtime_k}\Expect[V^2(x_0)]+C\eb^4\alpha_k^2\,,
\end{aligned}
\]
by \eqref{e:conv},  whose constant does not depend on $\alpha_0$ and which includes $\rho=0$.     Taking fourth roots and using the quadratic bounds on $V$ gives \eqref{e:tamed-uniform} with $\varrho=c_2/4$.

\whamrm{Part (ii).}   Fix $\eb$ and $p\in\{1,2,4\}$.     There is a deterministic $K$ with $\alpha_k\le c_*\eb^2$ for $k\ge K$,  and \Cref{t:tamed-lip}(i) gives $1+\|x_{k+1}-x^*\|\le(1+C\alpha_{k+1}/\eb)(1+\|x_k-x^*\|)$,  so that $\Expect[V^p(x_K)]^{1/(2p)}\le C_{\eb}\,\iota^x_{2p}$.     Iterating \eqref{e:tamed-drift} from $K$,  exactly as in \Cref{s:AppMomProof},  gives $\|x_k-x^*\|_{2p}\le C_{\eb}\,\iota^x_{2p}\sqrt{\alpha_k}$.     The argument applies to every integer $p$,  and the Borel--Cantelli lemma gives almost sure convergence,  as in \Cref{s:AppMomProof}.

\whamrm{Part (i).}   The proof in \Cref{s:AppBounded} applies with $Y_k=x_k$,  $R_{k+1}=0$,  and $U^x$ in place of $U$.     Its Step~1 is \eqref{e:Ux-drift}.     For Step~2,  $\|x_{k+1}-x_k\|\le C(a/\eb)(1+\|x_k\|)\le C(a/\eb)\sqrt{U^x(x_k)}$ by \Cref{t:tamed-lyap}(iii),  the conditional mean of the increment is $a\barF(x_k)$,  and the Hessian of $U^x$ is bounded.    Steps~2 and~3 then give $\limsup_k\|x_k\|_p\le\clB_p$,  and $\limsup_k\|x_k\|\le B$ almost surely,  with $B$ determined by $b_x$.     Assumption (A4) is not used.   \qed

\subsection{Proof of part (iii)}

Let $F^\theta$ denote the first $d$ components of $F$.     Since the first $d$ components of $\barF$ are $\barf$,  the $\theta$-rows of \eqref{e:tamed-SA} are
\begin{equation}
\begin{gathered}
\theta_{k+1}=\theta_k+\alpha_{k+1}\bigl[\barf(\theta_k)+\Delta^\theta_{k+1}\bigr],
\\
\Delta^\theta_{k+1}\eqdef F^\theta(x_k,W_{k+1})-\barf(\theta_k)\,.
\end{gathered}
\label{e:theta-rows}
\end{equation}
This is the 1SPSA recursion with a different disturbance.     The mean vector field is the same,  so the matrices $A^*$,  $G^*$ and the remainder $q$ in $\barf(\theta)=A^*(\theta-\theta^*)+q(\theta-\theta^*)$ are those of \Cref{t:A*}.     The disturbance is a martingale difference sequence;   it is frozen at the root as $\Delta^{\theta*}_{k+1}\eqdef F^\theta(x^*,W_{k+1})$,  an i.i.d.\ sequence with zero mean,  bounded by $C\eb$;   and by \Cref{t:tamed-lip}(i),
\begin{equation}
\bigl\|\Delta^\theta_{k+1}-\Delta^{\theta*}_{k+1}\bigr\|\le\frac{C}{\eb}\|x_k-x^*\|\,.
\label{e:tamed-Dlip}
\end{equation}
These are the properties of 1SPSA with i.i.d.\ exploration on which the averaging estimates of \Cref{s:AppAveraging} rest:   the window identity \eqref{e:transfer} is obtained by averaging \eqref{e:theta-rows};   the bounds of \Cref{t:pr-window,t:pr-linear,t:pr-qbar,t:pr-cov} for i.i.d.\ exploration use the algorithm only through the martingale property,  the Lipschitz bound \eqref{e:D-lip},  whose role is played by \eqref{e:tamed-Dlip},  and the moment bound \eqref{e:mom}.     For the pair,  part (ii) gives $\|\theta_k-\theta^*\|_{2p}\le\|x_k-x^*\|_{2p}\le C_{\eb}\,\iota^x_{2p}\sqrt{\alpha_k}$ for $p\in\{1,2,4\}$,  and the comparison run of \Cref{t:pr-linear} is the run started at $x_0=x^*$.     With these substitutions,  and $\iota^x$ in place of $\iota$,  the proofs of \Cref{t:accel}(i)--(ii) give the three bounds of part (iii),  with $\SigmaPR=G^*\Cov(\Delta^{\theta*}_1)G^{*\transpose}$.   \qed

\subsection{Proof of part (iv)}

By \eqref{e:Fdecomp},  $\Delta^{\theta*}_k=-(\res_*/\eb)\,\qsaprobe_k+f_1(\theta^*,W_k)$ with $\qsaprobe_k=W_k$.     A Taylor expansion of $f_1$ in \eqref{e:f_decomp},  with $\|\nabla\Obj\,(\theta^*)\|\le C\eb^2$ and the Lipschitz Hessian,  gives $f_1(\theta^*,W_k)=-\half\upepsilon_*\,\qsaprobe_k\,\qsaprobe_k^\transpose H\qsaprobe_k+O(\eb^2)$,  and \eqref{e:cstar} gives $-\res_*/\eb=\half\upepsilon_*\trace(H\Sigmaqsa)+O(\eb^2)$.    Hence
\[
\Delta^{\theta*}_k=-\half\upepsilon_*\,\qsaprobe_k\bigl[\qsaprobe_k^\transpose H\qsaprobe_k-\trace(H\Sigmaqsa)\bigr]+O(\eb^2)\,.
\]
The sequence is i.i.d.\ with zero mean,  so $\Sigma^\theta_{\Delta^*}=\Expect[\Delta^{\theta*}_1(\Delta^{\theta*}_1)^\transpose]$;   the leading term is of order $\eb$,  so the product is the matrix in \eqref{e:SigIID} up to $O(\eb^3)$,  and $\|G^*\|\le C$.
\qed

\subsection{Proof of part (vi)}

Let $\alpha_k\equiv\alpha\le c_\alpha\eb^2$.     The disturbance in \eqref{e:theta-rows} is a martingale difference sequence,  so summing \eqref{e:theta-rows} over $0\le k<n$,  taking expectations,  and writing $\barf(\theta)=A^*(\theta-\theta^*)+q(\theta-\theta^*)$ as in \Cref{t:A*},  gives
\[
\frac{1}{\alpha n}\Expect[\theta_n-\theta_0]=A^*\bigl(\Expect[\thetaPR_{0,n}]-\theta^*\bigr)+\frac1n\sum_{k=0}^{n-1}\Expect\bigl[q(\theta_k-\theta^*)\bigr]\,.
\]
The left-hand side vanishes as $n\to\infty$,  since $\sup_k\|\theta_k\|_4<\infty$ by \eqref{e:tamed-uniform}.     For the last term,  \eqref{e:qbounds} and \eqref{e:tamed-uniform} with $\SAtime_k=\alpha k$ give
\[
\begin{aligned}
\bigl\|\Expect[q(\theta_k-\theta^*)]\bigr\|&\le C\|x_k-x^*\|_4^2
\\
&\le C\bigl(e^{-2\varrho\alpha k}\|x_0-x^*\|_4^2+\eb^2\alpha\bigr)\,,
\end{aligned}
\]
whose average over $0\le k<n$ has limit supremum at most $C\eb^2\alpha$.     Since $G^*=-[A^*]^{-1}$ and $\|G^*\|\le C$,  this is \eqref{e:tamed-bias}.     The vector $\barOops^*$ of the pair,  defined as in \eqref{e:barOopsDef} with $F$ in place of $f$,  is zero,  as for 1SPSA with i.i.d.\ exploration:   there is no memory term,  and the bound just obtained is a bound on the curvature term.   \qed

\section{Proofs for the Examples}
\label{s:AppExamples}

\subsection{Proof of the claims in \texorpdfstring{\Cref{t:pr-ternary}}{the ternary example}}
\label{s:AppTernary}

Since $\Expect[W_k^2]=2/3$, $\Expect[W_k]=\Expect[W_k^3]=0$ and $W_k^3=W_k$, we have $\Sigmaqsa=2/3$ in both exploration models (with $\zsigma=1/\sqrt2$). For the quadratic objective the expansion of $\barf$ is exact:   expanding $\Obj(\theta+\upepsilon_\theta\xi)=\Obj(\theta)+\upepsilon_\theta\xi\,\theta+\half\upepsilon_\theta^2\xi^2$ and using the vanishing odd moments of \Cref{t:probe-moments},  $\barf(\theta)=-\Sigmaqsa\theta=-\tfrac23\theta$,  so $\theta^*=\theta^{\opt}=0$ and $G^*=3/2$. At the root, as in \Cref{t:pr-binary}, $\Delta^*_k=-(\Obj_0/\eb)\qsaprobe_k-(\eb/2)\qsaprobe_k^3$.

For i.i.d.\ probes $\qsaprobe_k^3=\qsaprobe_k$, and independence across $k$ gives
$\SigmaPR_{L,\mathrm{iid}}=\tfrac94\cdot\tfrac23\cdot L^{-1}(\Obj_0/\eb+\eb/2)^2$, the first formula in \eqref{e:ternary-quadratic}.

For zig-zag probes write $\qsaprobe_k=(W_k-W_{k-1})/\sqrt2$. Then
\begin{equation}
 \begin{gathered}
 \qsaprobe_k^3=\tfrac32\qsaprobe_k+J_k,\qquad \Expect[J_k^2]=\tfrac13,
 \\
 \Expect[J_k\mid W_{k-1}]=\Expect[J_k\mid W_k]=0 .
 \end{gathered}
 \label{e:Jdef}
\end{equation}
Indeed, $\Expect[(W_k-W_{k-1})^3\mid W_k]=W_k^3+3W_k\Expect[W_{k-1}^2]=3W_k$, so $\Expect[\qsaprobe_k^3\mid W_k]=3W_k/(2\sqrt2)=\tfrac32\Expect[\qsaprobe_k\mid W_k]$, and exchanging the roles of $W_k$ and $W_{k-1}$ gives the other conditional mean. With $x=W_k-W_{k-1}$, $J_k=(x^3-3x)/(2\sqrt2)$ equals $0$ if $x=0$ and $\pm1/\sqrt2$ otherwise, so $J_k^2=\tfrac12$ with probability $\tfrac23$.

By \eqref{e:Jdef}, $J_k$ is uncorrelated with $W_{k-1},W_k$ and independent of the other innovations; adjacent $J_k,J_{k+1}$ are conditionally independent given $W_k$ with conditional mean zero, hence uncorrelated; and larger lags use disjoint innovations. Therefore
$\Delta^*_k=-(\Obj_0/\eb+3\eb/4)\qsaprobe_k-(\eb/2)J_k$, the window sum of $J_{k+1}$ has variance $L/3$ and is uncorrelated with the telescoping sum $\sum_k\qsaprobe_{k+1}=(W_n-W_m)/\sqrt2$ of \eqref{e:zz-telescope}, which has variance $\tfrac12\cdot2\cdot\tfrac23=\tfrac23$. So
$\Var(\bar\Delta^*_{m,n})=L^{-2}\bigl[\tfrac23(\Obj_0/\eb+3\eb/4)^2+L\eb^2/12\bigr]$, and multiplying by $(G^*)^2=9/4$ gives the second formula in \eqref{e:ternary-quadratic}. \qed

\subsection{Proof of \texorpdfstring{\Cref{t:pr-bias}}{the sharpness example}}
\label{s:AppSharp}

\whamrm{(i).} Expanding $\Obj(\theta+\upepsilon_\theta\qsaprobe)$ to fourth order in the definition of $\barf$ and taking expectations, the odd probe moments vanish by \Cref{t:probe-moments} and
\begin{equation}
 \barf(\theta)=-\mathsf m_2\,\Obj'(\theta)-\tfrac16\mathsf m_4\,\upepsilon(\theta)^2\,\Obj'''(\theta)+O\bigl(\upepsilon(\theta)^4\bigr),
 \label{e:example-mean}
\end{equation}
since $\Obj$ has a bounded fifth derivative near zero and the probes are bounded. With $\theta^*=O(\eb^2)$ by \eqref{e:root}, $\Obj'(\theta^*)=\theta^*+O(\eb^4)$ and $\Obj'''(\theta^*)=-\kappa+O(\eb^4)$, so $\barf(\theta^*)=0$ and $\mathsf m_2=1$ give $\theta^*=\tfrac16\kappa\,\mathsf m_4\,\eb^2+O(\eb^4)$.

\whamrm{(ii).} Take i.i.d.\ probes and a small fixed $\eb$. Here $C_0=\Expect[(\Delta^*_k)^2]>0$ since $\Obj\ge\Obj_0>0$ and the probes are nonzero. With $T_t(\theta)\eqdef\theta+t\upepsilon(\theta)\xi$, the integral identity \eqref{e:f_decomp} gives $\barf(\theta)=-\Expect\bigl[\xi^2\int_0^1\Obj'(T_t(\theta))\,dt\bigr]$; on a neighborhood of zero, $T_t$ tends to the identity in $C^2$ as $\eb\downarrow0$, uniformly in $t$ and the probe. Differentiating twice and using \eqref{e:root} gives $\barf''(\theta^*)\to-\mathsf m_2\,\Obj'''(0)=\kappa\ne0$, so $\barf''(\theta^*)\ne0$ for small $\eb$.

Let $\upsilon_k=\Expect[X_k^2]/\alpha_k$ and $\hat\upbeta_k=\upbeta_k/\alpha_k$,  the bias $\upbeta_k=\Expect[\tiltheta_k]$ scaled by the inverse step-size. In \eqref{e:Xlinear}, $\Delta^*_{k+1}$ is independent of $X_k$ with mean zero, so
\begin{equation}
 \upsilon_{k+1}=\frac{\alpha_k}{\alpha_{k+1}}(1+\alpha_{k+1}A^*)^2\upsilon_k+\alpha_{k+1}C_0 .
 \label{e:example-s}
\end{equation}
The multiplier is $1+2A^*\alpha_{k+1}+o(\alpha_{k+1})$, because $\alpha_k/\alpha_{k+1}-1\le\rho/k=o(\alpha_{k+1})$ by \Cref{t:pr-steps}(i); since $A^*<0$ and $\sum\alpha_k=\infty$, $\upsilon_k\to C_0/(-2A^*)$ (subtract the limit in \eqref{e:example-s} and iterate the resulting contraction). By \eqref{e:point-linear} and \eqref{e:mom}, $|\Expect[\tiltheta_k^2]-\Expect[X_k^2]|\le C_{\eb}\alpha_k^{3/2}$, so $\Expect[\tiltheta_k^2]/\alpha_k\to C_0/(-2A^*)$. For i.i.d.\ probes $\Expect[f(\theta_k,\Phi_{k+1})\mid\clF_k]=\barf(\theta_k)$ and $q(x)=\tfrac12\barf''(\theta^*)x^2+O_{\eb}(|x|^3)$, so, taking expectations in \eqref{e:1SPSA} and dividing by $\alpha_{k+1}$,
\begin{equation}
 \hat\upbeta_{k+1}=\frac{\alpha_k}{\alpha_{k+1}}(1+\alpha_{k+1}A^*)\hat\upbeta_k+\tfrac12\barf''(\theta^*)\,\Expect[\tiltheta_k^2]+O_{\eb}(\alpha_k^{3/2}).
 \label{e:example-b}
\end{equation}
The multiplier is $1+A^*\alpha_{k+1}+o(\alpha_{k+1})$ and the forcing divided by $\alpha_{k+1}$ tends to $-\barf''(\theta^*)C_0/(4A^*)$; the same contraction argument gives $\hat\upbeta_k\to\barf''(\theta^*)C_0/(4(A^*)^2)\ne0$, which is \eqref{e:example-b-limit}. The ratio of $\Expect[\thetaPR_{m,n}-\theta^*]$ to $L^{-1}\sum_{k=m}^{n-1}\alpha_k$ is a weighted average of $\hat\upbeta_k$ over the window; a fixed finite set of early indices has vanishing weight since $\sum_{k=m}^{n-1}\alpha_k\ge L\alpha_n\to\infty$ for $m\le\mu n$. Hence the ratio has the same limit; as the average step-size over the window is of order $\alpha_n$, the bias $\norm{\Expect[\thetaPR_{m,n}]-\theta^*}$ is of exact order $\alpha_n$, and $n\,\Expect\norm{\thetaPR_{m,n}-\theta^*}^2\ge n\,\norm{\Expect[\thetaPR_{m,n}]-\theta^*}^2\to\infty$ when $0<\rho<1/2$.

\whamrm{(iii).} For $\alpha_k\equiv\alpha$ small, iterating the drift inequality \eqref{e:moment-drift} as in \eqref{e:moment-iterate}, with $v$ as in \eqref{e:vdef}, gives $\limsup_k\norm{\tiltheta_k}_{2p}\le C_{\eb}\sqrt\alpha$ for $p\in\{1,2,4\}$ uniformly in small $\alpha$. In \eqref{e:point-recursion} the limiting $L_4$ sizes of $\clQ_{k+1}$ and $\clM_{k+1}$ are $C_{\eb}\alpha^2$ and $C_{\eb}\alpha^{3/2}$, by \eqref{e:point-forcing}; summing the geometric weights $(1+\alpha A^*)^{k-j}$ for the $\clQ_j$ and the squared weights for the martingale terms $\clM_j$ gives $\limsup_k\norm{\tiltheta_k-X_k}_4\le C_{\eb}\alpha$. In \eqref{e:example-s} the multiplier is $(1+\alpha A^*)^2$, so $\Expect[X_k^2]\to\alpha C_0/(-2A^*-\alpha(A^*)^2)$. Summing the mean recursion over the window and dividing by $L\alpha$,
\[
 \frac{\Expect[\tiltheta_n]-\Expect[\tiltheta_m]}{L\alpha}=A^*\,\Expect[\thetaPR_{m,n}-\theta^*]+\frac1L\sum_{k=m}^{n-1}\Expect[q(\tiltheta_k)].
\]
The left side tends to $0$ as $L\to\infty$ at fixed $\alpha$, and the window average of $\Expect[\tiltheta_k^2]$ differs from the linear second-moment limit by at most $C_{\eb}\alpha^{3/2}$ (in the limit superior). Using $q(x)=\tfrac12\barf''(\theta^*)x^2+O_{\eb}(|x|^3)$ gives the limit in \Cref{t:pr-bias}(iii). The coefficient of $\alpha$ is nonzero, and with \eqref{e:constant} the mean-square error about $\theta^*$ is of order $\alpha^2$. \qed

\bibliographystyle{IEEEtran}
\bibliography{strings,markov,q,QSA,SimAnnealing,SPSA_local}
\end{document}